\documentclass[10pt,a4paper]{amsart}
\usepackage[utf8]{inputenc}
\usepackage{amssymb,mathtools}
\usepackage{tikz}
\usepackage[margin=1in]{geometry}
\usepackage[hidelinks]{hyperref}
\usepackage{doi}

\makeatletter
\@ifundefined{subjclassname@2020}{%
  \@namedef{subjclassname@2020}{\textup{2020} Mathematics Subject Classification}%
}{}
\makeatother

\newtheorem{theorem}{Theorem}[section]
\newtheorem{proposition}[theorem]{Proposition}
\newtheorem{lemma}[theorem]{Lemma}
\newtheorem{corollary}[theorem]{Corollary}
\theoremstyle{remark}
\newtheorem{remark}[theorem]{Remark}

\numberwithin{equation}{section}
\newcommand{\R}{\mathbb{R}}
\newcommand{\C}{\mathbb{C}}
\newcommand{\E}{\mathbb{E}}
\newcommand{\PP}{\mathbb{P}}
\newcommand{\Var}{\operatorname{Var}}
\newcommand{\re}{\operatorname{Re}}
\newcommand{\im}{\operatorname{Im}}
\newcommand{\del}{\partial}
\newcommand{\eps}{\varepsilon}
\newcommand{\sig}{\sigma}
\newcommand{\lam}{\lambda}
\newcommand{\bet}{\beta}
\newcommand{\al}{\alpha}
\newcommand{\gam}{\gamma}
\newcommand{\om}{\omega}
\newcommand{\Del}{\Delta}
\newcommand{\ol}{\overline}
\newcommand{\wt}{\widetilde}
\newcommand{\wh}{\widehat}
\newcommand{\cN}{\mathcal{N}}
\newcommand{\cS}{\mathcal{S}}
\newcommand{\cT}{\mathcal{T}}
\newcommand{\cC}{\mathcal{C}}
\newcommand{\cD}{\mathcal{D}}
\newcommand{\cE}{\mathcal{E}}
\newcommand{\cA}{\mathcal{A}}
\newcommand{\cI}{\mathcal{I}}
\newcommand{\cQ}{\mathcal{Q}}
\newcommand{\cP}{\mathcal{P}}
\newcommand{\cG}{\mathcal{G}}
\newcommand{\ind}{\mathbf{1}}
\newcommand{\sub}{\subset}
\newcommand{\dd}{\mathrm{d}}
\newcommand{\pe}{p_{\mathrm{e}}}
\newcommand{\po}{p_{\mathrm{o}}}

\title[Zeros, Chaos Expansion and Density of States of Mean-Field Spin Glasses]{Zeros, Chaos Expansion and Density of States of Mean-Field\\
Spin Glasses up to the Static Transition}

\author{Anton Klimovsky}
\address{Julius-Maximilians-Universit\"at W\"urzburg, Institut f\"ur Mathematik, Emil-Fischer-Str.~40, 97074 W\"urzburg, Germany}
\email{anton.klimovsky@mathematik.uni-wuerzburg.de}
\urladdr{https://www.aklimovsky.net/}
\thanks{This work was partly funded by the Deutsche Forschungsgemeinschaft (DFG, German Research Foundation), Project-ID 443891315, within SPP 2265.}

\date{}


\begin{document}

\begin{abstract}
We study mixed $p$-spin Sherrington--Kirkpatrick models with spherical or Ising spins and arbitrary finite mixtures of degrees $p \ge 2$ at complex inverse temperature $\bet$, up to the static threshold $a_s$, the largest real $\bet$ at which the quenched and annealed free energies agree. We construct an explicit open neighbourhood of $(-a_s, a_s)$ in $\C$ on every compact subset of which the partition function $Z_N(\bet)$ is zero-free with probability tending to one. The interval is sharp: zeros accumulate almost surely at $\pm a_s$. The zero-free region also contains the second-moment disc, where zero-freeness was known, and, if $2c_2a_s^2 < 1$, where $c_2$ is the $2$-spin coefficient, cones at $\pm a_s$ of explicit opening angle. On this region, $Z_N/\E[Z_N]$ is approximated by its finite-degree Wiener chaos truncation, even where its second moment is exponentially large. If $c_2 = 0$, then $Z_N/\E[Z_N] = 1 + O(N^{-1/2+\eta})$ for every $\eta > 0$, with a central limit theorem; if $c_2 > 0$, then $Z_N/\E[Z_N]$ is of order one and asymptotically given by the $2$-spin component. We deduce the density of states on exponentially small scales. For every $0 < a_1 < a_s$ there is $c > 0$ such that, with probability tending to one, for all intervals $I \sub [-a_1N/2, a_1N/2]$ of length at least $e^{-cN}$, the fraction of the configuration space with energy in $I$, divided by its Gaussian mean, is $1 + O(N^{-1/2+\eta})$ if $c_2 = 0$, with a central limit theorem on short intervals; if $c_2 > 0$, it is bounded away from $0$ and $\infty$ in probability, varying only on the scale $N$. Under the Gibbs measure, the energy obeys a local limit theorem on these scales. For $c_2 = 0$, we also obtain exact asymptotics of the total variation distance between planted and unplanted models and limits of energy cumulants. The proofs combine truncation on the real axis with two-replica planting.
\end{abstract}

\maketitle

\section{Introduction}\label{sec:intro}

The partition function of a spin glass with $N$ spins is positive at real temperature and extends to an entire function of the inverse temperature. A phase transition on the real axis can only arise from complex zeros of this function, the \emph{Fisher zeros}, that approach the real axis as $N \to \infty$~\cite{YangLee1952}.

In this paper, we use complex temperatures for a further purpose: to resolve the distribution of energies of a mean-field spin glass on exponentially small scales. Along a vertical line in the complex plane, the partition function is the Fourier transform of the distribution of energies under the a priori measure, weighted by the Boltzmann factor. Control of the partition function on such lines therefore gives access to energy windows that the free energy at real temperature cannot resolve. For systems without disorder, deducing limit theorems from the location of zeros is classical~\cite{IagolnitzerSouillard1979,LebowitzPittelRuelleSpeer2016}; to our knowledge, this approach has not been used before for the energy distribution of mean-field spin glasses.

The main difficulty is to control the partition function at low enough temperatures. The second moment of the partition function, normalised by its mean, is bounded in $N$ only on a disc around the origin, and this disc was shown to be asymptotically free of zeros by Bencs et al.~\cite{BencsHuang2025}. For many models, the disc is strictly smaller than the real high-temperature interval, which ends at the static replica-symmetry-breaking threshold, where the quenched and annealed free energies cease to agree. For these models, the second moment grows exponentially in $N$ between the disc and the static threshold. This growth is caused by rare realisations of the couplings, and methods based on the second moment or on hypergraph and cluster expansions~\cite{BovierKurkovaLowe2002,DeyWu2026,Wu2026} stop before the static threshold. For pure $p$-spin models, the Gibbs measure is moreover known to shatter in part of the high-temperature interval, that is, to split into exponentially many well-separated clusters, each of exponentially small mass~\cite{BenArousJagannath2024,ElAlaouiMontanariSellke2025,GamarnikJagannathKizildag2025,ElAlaoui2024}.

We treat mixed $p$-spin Sherrington--Kirkpatrick models with spherical or Ising spins; for textbook accounts of the statistical mechanics of disordered systems and of these models, see~\cite{Bovier2006,Talagrand2011,Panchenko2013,DominguezMourrat2024}. We locate a zero-free region that contains the whole real high-temperature interval, determine the size and the fluctuations of the partition function on this region, and deduce the distribution of energies in windows of exponentially small length.

\subsection{The model and its thresholds}\label{subsec:model}

We consider two choices of the configuration space $(\Omega_N, \nu_N)$:
\begin{itemize}
\item \emph{Spherical spins:} $\Omega_N = \cS_N := \{\sig \in \R^N : \|\sig\|_2^2 = N\}$ equipped with the uniform probability measure $\nu_N = \lam_N$.
\item \emph{Ising spins:} $\Omega_N = \Sigma_N := \{-1, +1\}^N$ equipped with the uniform probability measure $\nu_N = \mu_N$.
\end{itemize}
In both settings, we allow an arbitrary finite mixture of degrees $p \ge 2$ (both even and odd),
\begin{equation}\label{eq:xi}
\xi(t) := \sum_{p=2}^{P} c_p\,t^p, \qquad c_p \ge 0, \qquad \xi(1) = \tfrac{1}{2},
\end{equation}
and define the mixed $p$-spin Sherrington--Kirkpatrick Hamiltonian with mixture $\xi$ as the centred Gaussian field
\begin{equation}\label{eq:H}
H_N(\sig) := \sum_{p=2}^{P} \frac{\sqrt{c_p}}{N^{(p-1)/2}} \sum_{i_1,\dots,i_p=1}^{N} J^{(p)}_{i_1\dots i_p}\,\sig_{i_1}\cdots\sig_{i_p}, \qquad
\E\bigl[H_N(\sig)H_N(\tau)\bigr] = N\xi\bigl(R(\sig,\tau)\bigr),
\end{equation}
where the couplings $J^{(p)}_{i_1\dots i_p}$ are i.i.d.\ standard normal random variables and $R(\sig,\tau) := \frac{1}{N}\langle\sig,\tau\rangle \in [-1,1]$ is the overlap. Thus the energy $H_N(\sig)$ of a fixed configuration has the law $\cN(0, \frac{N}{2})$. The Hamiltonians for different $N$ are defined on one probability space with arbitrary joint law.

The \emph{partition function} at inverse temperature $\bet = a + ib \in \C$, its mean, and the normalised partition function are
\begin{equation}
Z_N(\bet) := \int_{\Omega_N} e^{\bet H_N(\sig)}\,\nu_N(\dd\sig), \qquad
\E[Z_N(\bet)] = e^{N\bet^2/4}, \qquad
f_N(\bet) := \frac{Z_N(\bet)}{\E[Z_N(\bet)]}.
\end{equation}
Here $\int_{\Omega_N} g(\sig)\,\nu_N(\dd\sig)$ is the integral of $g$ with respect to the uniform measure $\nu_N$; for Ising spins it is the average $2^{-N}\sum_{\sig \in \Sigma_N} g(\sig)$. The function $Z_N$ is entire, and its zeros, which are those of $f_N$, are the Fisher zeros of the model. For an interval $I \sub \R$, $\nu_N(H_N \in I)$ denotes the probability that a configuration drawn from the a priori measure $\nu_N$ has energy in $I$; for Ising spins, this is the proportion of configurations with energy in $I$. Its mean is the Gaussian mass $\cN(0, \frac{N}{2})(I)$.

For real $a$, the \emph{Gibbs measure} $\mu_{H_N,a}$ is the random probability measure on $\Omega_N$ with density $e^{aH_N(\sig)}/Z_N(a)$ with respect to $\nu_N$. The \emph{energy cumulants} are the cumulants of $H_N(\sig)$ when $\sig$ is drawn from $\mu_{H_N,a}$, that is, the derivatives $\del_a^k\log Z_N(a)$, $k \ge 1$; the first two are the mean and the variance of the energy.

The $2$-spin interaction plays a special role, since it produces fluctuations of order one in $f_N$. Let $H_N^{(2)}$ denote the $p = 2$ summand in \eqref{eq:H}, and let
\begin{equation}\label{eq:f2}
f_N^{(2)}(\bet) := e^{-Nc_2\bet^2/2}\int_{\Omega_N} e^{\bet H_N^{(2)}(\sig)}\,\nu_N(\dd\sig)
\end{equation}
be the normalised partition function of this summand alone. If $c_2 = 0$, then $f_N^{(2)} \equiv 1$.

We now define the two thresholds. For real $a$, the \emph{quenched} free energy $\frac{1}{N}\E[\log Z_N(a)]$ describes typical couplings, while in the \emph{annealed} free energy $\frac{1}{N}\log\E[Z_N(a)] = \frac{a^2}{4}$ the couplings are averaged first. By Jensen's inequality, $F(a) := \lim_{N\to\infty}\frac{1}{N}\E[\log Z_N(a)] \le \frac{a^2}{4}$. The \emph{static replica-symmetry-breaking threshold} $a_s > 0$ is the largest $a$ for which $F(a) = \frac{a^2}{4}$. The \emph{second-moment threshold} $\bet_{\mathrm{2nd}} > 0$ is the threshold for boundedness in $N$ of $\E[|f_N(\bet)|^2]$, which depends on $\bet$ only through $|\bet|$~\cite{BencsHuang2025}. In both models, $0 < \bet_{\mathrm{2nd}} \le a_s \le (2c_2)^{-1/2}$ (with $(2c_2)^{-1/2} := +\infty$ if $c_2 = 0$), with strict inequality $\bet_{\mathrm{2nd}} < a_s$ whenever $2c_2 a_s^2 < 1$ (in particular whenever $c_2 = 0$). In our normalisation $\xi(1) = \frac{1}{2}$, the pure $2$-spin model (spherical or Sherrington--Kirkpatrick) has $\xi(t) = \frac{1}{2}t^2$ and $\bet_{\mathrm{2nd}} = a_s = 1$, while for the pure Ising $p$-spin model $a_s \to 2\sqrt{\log 2}$ as $p \to \infty$, the critical point of the random energy model (REM).

Explicit variational formulas for both thresholds, in terms of the $1$-RSB directional derivative $\Phi(a, q)$ ($\Phi_{\mathrm{sph}}$ or $\Phi_{\mathrm{Is}}$), are given in \eqref{eq:thresholds_sph} (Section~\ref{sec:sph_planted}) and \eqref{eq:Phi_is}--\eqref{eq:thresholds_is} (Section~\ref{sec:is_planted}); see Subsection~\ref{subsec:literature} for references. Our proofs work directly with these variational values, and Theorem~\ref{thm:sharp} and Lemma~\ref{lem:disc} confirm their identification with the free-energy and second-moment thresholds.

\subsection{Main results}\label{subsec:main}

We extend zero-freeness from the second-moment disc to a neighbourhood of the whole interval $(-a_s, a_s)$. For Ising spins without external field and without a $2$-spin part, central limit theorems for $\log Z_N(a)$ were known at real temperature for $a < \bet_{\mathrm{2nd}}$~\cite{DeyWu2026} and, for pure $p$-spin models, up to other explicit thresholds~\cite{BovierKurkovaLowe2002,BovierSchertzer2024}, the one in~\cite{BovierSchertzer2024} being larger than $\bet_{\mathrm{2nd}}$. We obtain the limit law up to $a_s$, at complex temperatures and for both types of spins. To our knowledge, the asymptotics of the density of states at extensive energies and the local limit theorem under the Gibbs measure, on windows of exponentially small length, are new for these models at every temperature. Subsection~\ref{subsec:literature} contains a detailed comparison.

\noindent\textbf{Results at a glance.} All results hold for both spherical and Ising spins and for every mixture \eqref{eq:xi}.
\begin{itemize}
\item \emph{Zeros.} With probability tending to one, $Z_N$ has no zeros in any given compact subset of an explicit open neighbourhood $\cT \sub \C$ of $(-a_s, a_s)$ (Theorem~\ref{thm:tube}) and, if $2c_2a_s^2 < 1$, of explicit cones at $\pm a_s$ (Theorem~\ref{thm:cone}). Almost surely, zeros accumulate at $\pm a_s$ (Theorem~\ref{thm:sharp}).

\item \emph{Size and fluctuations of $f_N$.} Let $\cD$ be the union of $\cT$, the disc $\{|\bet| < \bet_{\mathrm{2nd}}\}$ and, if $2c_2a_s^2 < 1$, the cones of Theorem~\ref{thm:cone}. Uniformly on compact subsets of $\cD$, $f_N$ is approximated by its Taylor polynomials at $\bet = 0$ of finite degree $D$, which are the truncations of its Wiener chaos expansion in the couplings, even where $\E[|f_N|^2]$ is exponentially large (Theorem~\ref{thm:chaos}). If $c_2 = 0$, then $f_N = 1 + O(N^{-\al/4 + \eta})$ for every $\eta > 0$, with the explicit exponent $\al \ge 2$ in \eqref{eq:alpha}, and $N^{\al/4}(f_N - 1)$ has a Gaussian limit (Corollary~\ref{cor:clt}). If $c_2 > 0$, then $f_N = f_N^{(2)} + o(1)$ in probability, and $f_N^{(2)}$ is of order one.

\item \emph{Density of states.} Let $0 < a_1 < a_s$. Then there is $c' > 0$ such that the following holds simultaneously for all intervals $I \sub [-\frac{a_1N}{2}, \frac{a_1N}{2}]$ of length at least $e^{-c'N}$ (Theorem~\ref{thm:dos} and Corollary~\ref{cor:dos}). If $c_2 = 0$, then for every $\eta > 0$, with probability tending to one,
\begin{equation}\label{eq:dos_intro}
\nu_N(H_N \in I) = \bigl(1 + O(N^{-\al/4 + \eta})\bigr)\,\cN\bigl(0, \tfrac{N}{2}\bigr)(I) .
\end{equation}
If $c_2 > 0$, then the ratio $\nu_N(H_N \in I)/\cN(0, \frac{N}{2})(I)$ is random and of order one: for windows with $|I| \le 1$ around $E$ it equals $f_N^{(2)}(\frac{2E}{N}) + o(1)$ in probability. The ratio is bounded away from $0$ and $\infty$ in probability, uniformly in $I$, and it is the same up to $1 + o(1)$ for any two windows contained in a common interval of length $o(N)$. Hence the $2$-spin interaction changes the Gaussian density only by a prefactor that varies on the macroscopic energy scale $N$. Under the Gibbs measure $\mu_{H_N,a}$, $|a| < a_1$, this prefactor cancels near the typical energy: for every mixture, the energy satisfies a local limit theorem with the Gaussian law $\cN(\frac{Na}{2}, \frac{N}{2})$, on windows as short as $e^{-c'N}$ (Corollary~\ref{cor:gibbs}).
\end{itemize}

The common ingredient is a truncation on the real axis combined with planting of at most two replicas. For $\bet = a + ib$, we restrict the integral $Z_N(\bet)$ to configurations $\sig$ for which the set $\{\tau : |R(\sig,\tau)| > \delta\}$, with a small fixed $\delta > 0$, contributes at most an exponentially small fraction of $\E[Z_N(a)]$ to $Z_N(a)$. This removes the rare disorder events that cause $\E[|f_N|^2]$ to grow exponentially. The first two moments of the truncated integral are governed by upper bounds on the free energies of overlap slices, which we obtain from the replica-symmetric Parisi functional on the sphere and from uniform Guerra bounds with single-site convexity on the hypercube.

Our first main result establishes an explicit open, connected, symmetric zero-free neighbourhood $\cT \sub D_* := \{2c_2|\bet|^2 < 1\}$ containing the entire real interval $(-a_s, a_s)$ (defined explicitly in \eqref{eq:tube_sph} and \eqref{eq:tube_is} in Subsection~\ref{subsec:good}).

\begin{theorem}[Zero-free neighbourhood of $(-a_s, a_s)$]\label{thm:tube}
For both spherical and Ising mixed $p$-spin models \eqref{eq:xi}, let $\cT$ be the explicit open complex neighbourhood of $(-a_s, a_s)$ defined in \eqref{eq:tube_sph} and \eqref{eq:tube_is}. For every compact $K \sub \cT$ and every $\eps > 0$:
\begin{enumerate}
\item[\textup{(i)}] If $c_2 = 0$, then
\begin{equation}\label{eq:tube_prob}
\PP\Bigl(\sup_{\bet \in K}|f_N(\bet) - 1| > \eps\Bigr) = O(N^{-A}) \qquad \text{for every } A > 0.
\end{equation}
Consequently, almost surely, $f_N \to 1$ uniformly on $K$, and $Z_N$ has no zeros in $K$ for all sufficiently large $N$.
\item[\textup{(ii)}] If $c_2 > 0$, then, as $N \to \infty$,
\begin{equation}
\PP\Bigl(\sup_{\bet \in K}\bigl|f_N(\bet) - f_N^{(2)}(\bet)\bigr| > \eps\Bigr) \to 0
\qquad\text{and}\qquad
\PP\bigl(Z_N \text{ has no zeros in } K\bigr) \to 1.
\end{equation}
\end{enumerate}
\end{theorem}

\noindent\emph{Proof:} Section~\ref{sec:chaos} for part~\textup{(i)} and Subsection~\ref{subsec:two} for part~\textup{(ii)}.

For $c_2 > 0$, $f_N(\bet)$ does not converge to $1$ in probability for any $\bet \in \cT \setminus \{0\}$: since $NR(\sig,\tau)^2$ is of order $1$, $\E[|f_N^{(2)}(\bet)|^2]$ stays bounded away from $1$ on every compact subset of $D_* \setminus \{0\}$, and for each $\bet \in D_*$ the variables $|f_N^{(2)}(\bet)|^2$ are uniformly integrable, because $f_N^{(2)}(\bet)$ is bounded in $L^p$ for some $p > 2$ by hypercontractivity~\cite[Theorem~5.10]{Janson1997}. Part~\textup{(ii)} shows that the higher-degree interactions ($p \ge 3$) do not affect the limiting complex fluctuations throughout $\cT$, including beyond the second-moment disc $\{|\bet| < \bet_{\mathrm{2nd}}\}$. (On the union $\{|\bet| < \bet_{\mathrm{2nd}}\} \cup \cT$, the same statements hold for every mixture, by the same proofs.)

Whenever $2c_2 a_s^2 < 1$ (in particular whenever $c_2 = 0$), the zero set $\cQ_* := \{q \in (0,1) : \Phi(a_s, q) = 0\}$ is nonempty and compact in $(0,1)$ (in the spherical case this is the set of minimisers of $(-q - \log(1-q))/\xi(q)$ in \eqref{eq:thresholds_sph}; in the Ising case see Proposition~\ref{prop:Phi}\textup{(iv)}). Put $q_* := \min\cQ_* \in (0,1)$. Near $\pm a_s$, the zero-free region extends to symmetric cones forming any angle strictly smaller than $\arctan\sqrt{\xi(q_*)}$ with the real axis, uniting with the second-moment disc and $\cT$ as shown in Figure~\ref{fig:tubes}.

\begin{theorem}[Zero-free cones at $\pm a_s$]\label{thm:cone}
Assume $2c_2 a_s^2 < 1$, and let $0 < s < \sqrt{\xi(q_*)}$. There exists $\eps_0 \in (0, a_s)$ such that, setting
\begin{equation}
\cC_s := \bigl\{a + ib \in \C : a_s - \eps_0 < |a| < a_s,\ |b| < s\,(a_s - |a|)\bigr\},
\qquad
\cD_s := \{|\bet| < \bet_{\mathrm{2nd}}\} \cup \cT \cup \cC_s,
\end{equation}
for every compact $K \sub \cD_s$ and every $\eps > 0$, as $N \to \infty$,
\begin{equation}
\PP\Bigl(\sup_{\bet \in K}\bigl|f_N(\bet) - f_N^{(2)}(\bet)\bigr| > \eps\Bigr) \to 0
\qquad\text{and}\qquad
\PP\bigl(Z_N \text{ has no zeros in } K\bigr) \to 1.
\end{equation}
Moreover, if $c_2 = 0$, then $\PP(\sup_{\bet \in K}|f_N(\bet) - 1| > \eps) = O(N^{-A})$ for every $A > 0$, and almost surely $f_N \to 1$ uniformly on $K$ and $Z_N$ has no zeros in $K$ for all sufficiently large $N$.
\end{theorem}

\noindent\emph{Proof:} Subsection~\ref{subsec:proof_cone}, and Section~\ref{sec:chaos} for the last statement.

If $2c_2 a_s^2 = 1$, the threshold is determined at $q = 0$, and $D_* = \{|\bet| < a_s\}$. If also $\bet_{\mathrm{2nd}} = a_s$, the second-moment disc is all of $D_*$. Otherwise (for example when $2c_2 a_s^2 = 1$ and $c_3 > 0$, which occurs in the spherical model for $\xi(t) = c_2 t^2 + c_3 t^3$ with $0 < c_3 \le \frac{2}{3}c_2$, since then $f_{\mathrm{RS}}(q) := -q - \log(1-q) > \frac{q^2}{2} + \frac{q^3}{3} \ge \frac{\xi(q)}{2c_2}$ on $(0,1)$), Theorem~\ref{thm:tube} still gives a zero-free neighbourhood of $(-a_s, a_s)$ extending beyond the second-moment disc.

\begin{remark}[Opening angles and the expectation phase]\label{rem:angles}
See Figure~\ref{fig:tubes} for the geometry and representative numerical values. For the pure spherical $p$-spin model, $\xi(q_*) = \frac{1}{2}q_*^p$, so the angle $\arctan\sqrt{\xi(q_*)}$ with the real axis is approximately $20.1^\circ$ at $p = 3$ and $24.6^\circ$ at $p = 4$, tending to $\arctan\frac{1}{\sqrt 2} \approx 35.3^\circ$ as $p \to \infty$. For the pure Ising $p$-spin model, $\arctan\sqrt{\xi(q_*)}$ is approximately $27.4^\circ$ at $p = 3$ and $32.4^\circ$ at $p = 4$, again tending to $\arctan\frac{1}{\sqrt 2} \approx 35.3^\circ$ as $p \to \infty$. 

The \emph{expectation phase} $\cE \sub \C$ is the interior of the set of all $\bet$ for which
\begin{equation}\label{eq:exp_phase}
\frac{1}{N}\log|Z_N(\bet)| \longrightarrow \frac{\re(\bet^2)}{4} = \frac{1}{N}\log|\E[Z_N(\bet)]| \qquad \text{in probability,}
\end{equation}
that is, for which $Z_N(\bet)$ has the same exponential order as its expectation; the terminology follows~\cite{KabluchkoKlimovsky2014grem}. By Proposition~\ref{prop:limit}, $\cE$ contains our zero-free region $\cD_s = \{|\bet| < \bet_{\mathrm{2nd}}\} \cup \cT \cup \cC_s$, and by Theorem~\ref{thm:sharp}, $\cE \cap \R = (-a_s, a_s)$. The limit in \eqref{eq:exp_phase} is harmonic in $\bet$, so the number of zeros in compact subsets of $\cE$ is $o(N)$ in probability. Replica computations predict that there are none~\cite{Takahashi2011,TakahashiObuchi2013}. Off the real axis, $\cD_s$ is not expected to exhaust $\cE$. For spherical pure $p$-spin models the replica equations of Obuchi and Takahashi~\cite{ObuchiTakahashi2012} predict that $\cE$ extends out to a boundary curve joining a triple point $\bet_\triangle$ on $\{|\bet| = \bet_{\mathrm{2nd}}\}$ to $a_s$; computing its tangent at $a_s$ from these equations gives a $45^\circ$ line (dashed curve and dotted tangent in Figure~\ref{fig:tubes}). In the $p \to \infty$ Ising limit (the REM), this $45^\circ$ angle with the real axis at $a_s = 2\sqrt{\log 2}$ is known rigorously~\cite{KabluchkoKlimovsky2014}; the boundary of $\cE$ is the straight segment $|\im\bet| = 2\sqrt{\log 2} - |\re\bet|$ joining the triple point $\sqrt{\log 2}(1 + i)$ to $a_s$. Measured by the cone slope $s = |b|/(a_s - |a|)$, our proved bound is $\sqrt{\xi(q_*)}$, whereas the predicted value is $1$. The value $\sqrt{\xi(q_*)}$ comes from our truncation, which controls each overlap slice through the variance $\xi(q_*)$ of its real-temperature free energy; we do not expect it to be optimal.
\end{remark}

\begin{figure}[t]
\centering
\begin{minipage}[c]{0.45\textwidth}
\centering
\begin{tikzpicture}[scale=1.75]
	\fill[blue!6] (1.5670,0) arc (0:32.70:1.5670)
		-- plot[smooth] coordinates {(1.3187,0.8465) (1.3811,0.7499) (1.4436,0.6556) (1.5052,0.5658) (1.5652,0.4825) (1.6230,0.4063) (1.6785,0.3369) (1.7322,0.2730) (1.7846,0.2135) (1.8360,0.1571) (1.8869,0.1032) (1.9375,0.0510) (1.9879,0.0000)}
		-- cycle;
	\fill[blue!15] (0,0) -- (1.5670,0) arc (0:90:1.5670) -- cycle;
	\fill[orange!55] (0,0) -- (0,0.25) .. controls (0.6,0.19) and (1.2,0.125) .. (1.715,0.125) -- (1.9879,0) -- cycle;
	\fill[red!55] (1.9879,0) -- (1.715,0.125) -- (1.715,0) -- cycle;
	\draw[thick] (1.5670,0) arc (0:90:1.5670);
	\draw[blue!60!black,thick,densely dashed] plot[smooth] coordinates {(1.3187,0.8465) (1.3811,0.7499) (1.4436,0.6556) (1.5052,0.5658) (1.5652,0.4825) (1.6230,0.4063) (1.6785,0.3369) (1.7322,0.2730) (1.7846,0.2135) (1.8360,0.1571) (1.8869,0.1032) (1.9375,0.0510) (1.9879,0.0000)};
	\draw[black!70,thin,densely dotted] (1.9879,0.0000) -- (1.4879,0.5000);
	\draw[thin] (1.84,0.065) -- (2.06,0.18) node[right,inner sep=1.5pt] {$\cC_s$};
	\draw[black!70,thin] (1.67,0.318) -- (2.02,0.47) node[right,inner sep=1.5pt] {\scriptsize $45^\circ$ tangent};
	\draw[blue!60!black,thin] (1.50,0.57) -- (1.76,0.82) node[right,inner sep=1.5pt] {\scriptsize predicted $\del\cE$};
	\draw[->] (0,0) -- (2.40,0) node[right] {$\re\bet$};
	\draw[->] (0,0) -- (0,1.88) node[left] {$\im\bet$};
	\fill (1.9879,0) circle (0.028);
	\fill[blue!60!black] (1.3187,0.8465) circle (0.025);
	\node[above right,blue!60!black,inner sep=1.5pt] at (1.33,0.90) {\scriptsize $\bet_\triangle$};
	\node[below] at (1.567,-0.02) {$\bet_{\mathrm{2nd}}$};
	\node[below] at (2.00,-0.02) {$a_s$};
	\node[left] at (0,1.567) {$\bet_{\mathrm{2nd}}$};
	\node at (0.36,0.12) {$\cT$};
	\node at (0.72,0.88) {\small $\{|\bet| < \bet_{\mathrm{2nd}}\}$};
\end{tikzpicture}
\end{minipage}\hfill
\begin{minipage}[c]{0.52\textwidth}
\centering
\small
\renewcommand{\arraystretch}{1.15}
\begin{tabular}{@{}lccc@{}}
\hline
\rule{0pt}{2.8ex}Model ($\xi(t) = \frac{1}{2}t^p$) & $\bet_{\mathrm{2nd}}$ & $a_s$ & $\arctan\sqrt{\xi(q_*)}$ \rule[-1.1ex]{0pt}{0pt} \\
\hline
\rule{0pt}{2.3ex}Spherical, $p = 3$ & $1.399$ & $1.706$ & $20.1^\circ$ \\
Spherical, $p = 4$ & $1.567$ & $1.988$ & $24.6^\circ$ \\
Ising, $p = 3$ & $1.159$ & $1.535$ & $27.4^\circ$ \\
Ising, $p = 4$ & $1.174$ & $1.621$ & $32.4^\circ$ \\
Ising, $p \to \infty$ (REM) & $1.177$ & $1.665$ & $35.3^\circ$ \\
\hline
\end{tabular}
\end{minipage}
\caption{Left: first-quadrant geometry of our proved zero-free region $\cD_s = \{|\bet| < \bet_{\mathrm{2nd}}\} \cup \cT \cup \cC_s$ compared with the predicted expectation phase $\cE$ \eqref{eq:exp_phase} for the spherical pure $4$-spin model: the second-moment disc $\{|\bet| < \bet_{\mathrm{2nd}}\}$~\cite{BencsHuang2025} (medium blue), the zero-free neighbourhood $\cT$ (orange, Theorem~\ref{thm:tube}), and the cone $\cC_s$ (red, Theorem~\ref{thm:cone}), which meets the real axis at $a_s$ at an angle below $\arctan\sqrt{\xi(q_*)}$. Zeros accumulate almost surely at $a_s$ (Theorem~\ref{thm:sharp}). The dashed curve and pale-blue shading depict the boundary $\del\cE$ joining the triple point $\bet_\triangle$ to $a_s$, computed from the replica equations of~\cite{ObuchiTakahashi2012}, with its $45^\circ$ tangent line at $a_s$ shown dotted; off the real axis, the predicted $\cE$ is strictly larger than $\cD_s$. The diagram is drawn to scale for the spherical pure $4$-spin model, except that the width of $\cT$ and the length of $\cC_s$ are schematic and exaggerated for visibility. Right: representative numerical values for pure $p$-spin models (for illustration only; in the REM limit $p \to \infty$, $\bet_{\mathrm{2nd}} \to \sqrt{2\log 2}$, $a_s \to 2\sqrt{\log 2}$, and $\arctan\sqrt{\xi(q_*)} \to \arctan\frac{1}{\sqrt 2}$). Cf.~Remark~\ref{rem:angles}.}
\label{fig:tubes}
\end{figure}

The next theorem shows that the real interval $(-a_s, a_s)$ is sharp.

\begin{theorem}[Zeros accumulate at $\pm a_s$]\label{thm:sharp}
For both spherical and Ising mixed $p$-spin models \eqref{eq:xi}, with $a_s$ given by \eqref{eq:thresholds_sph} and \eqref{eq:thresholds_is}, almost surely $\frac{1}{N}\log Z_N(a) \to \frac{a^2}{4}$ for every real $a$ with $|a| \le a_s$ and $\limsup_{N\to\infty}\frac{1}{N}\log Z_N(a) < \frac{a^2}{4}$ for every real $a$ with $|a| > a_s$. Consequently, almost surely, for every $r > 0$ the function $Z_N$ has zeros in both discs $\{|\bet \mp a_s| < r\}$ for all sufficiently large $N$.
\end{theorem}

\noindent\emph{Proof:} Section~\ref{sec:sharp}.

\subsection{The chaos expansion}

For $k \ge 0$ let ${:}x^k{:}$ be the Wick powers with respect to variance $\frac{N}{2}$, defined by $e^{\bet x - N\bet^2/4} = \sum_{k \ge 0}\frac{\bet^k}{k!}\,{:}x^k{:}$, that is,
\begin{equation}\label{eq:hermite}
\frac{{:}x^k{:}}{k!} = \sum_{0 \le j \le k/2}\frac{(-N/4)^j}{j!}\,\frac{x^{k-2j}}{(k-2j)!} .
\end{equation}
Put
\begin{equation}\label{eq:gk}
g_k := \frac{1}{k!}\int_{\Omega_N}{:}H_N(\sig)^k{:}\;\nu_N(\dd\sig), \qquad P_Df_N(\bet) := \sum_{k=0}^{D}\bet^kg_k \qquad (D \ge 0).
\end{equation}
Then $g_0 = 1$, the variable $g_k$ is a polynomial of degree at most $k$ in the couplings and lies in their $k$-th Wiener chaos, and $f_N(\bet) = \sum_{k \ge 0}\bet^kg_k$ in $L^2(\PP)$ for fixed $N$. This series is dominated by rare disorder for $|\bet| > \bet_{\mathrm{2nd}}$, where $\E[|f_N|^2]$ grows exponentially. Its truncations nevertheless approximate $f_N$ on the whole region $\cD$ of the next theorem. Let $p_{\min}$ be the smallest $p$ with $c_p > 0$, and put $\kappa := \frac{p_{\min}}{2} - 1$, so $\kappa \ge \frac{1}{2}$ if $c_2 = 0$.

\begin{theorem}[Approximation by finitely many chaos components]\label{thm:chaos}
Let $\cD := \{|\bet| < \bet_{\mathrm{2nd}}\} \cup \cT$, or $\cD := \cD_s$ as in Theorem~\ref{thm:cone} if $2c_2a_s^2 < 1$, and let $K \sub \cD$ be compact. There are $C, c, c_* > 0$, $\varrho > 1$ and $N_0$ such that for all $N \ge N_0$, all integers $0 \le D \le c_*N/\log N$ and all $t > 0$,
\begin{equation}\label{eq:A1}
\PP\Bigl(\sup_{K}|f_N - P_Df_N| > t\Bigr) \le C\,t^{-2}\varrho^{-(D+1)} + C\,(t^{-2} + t^{-1})\,e^{-cN} .
\end{equation}
If $c_2 = 0$, then for every fixed integer $D \ge 0$ there is $C_D$ such that for all $N \ge N_0(D)$ and $t > 0$,
\begin{equation}\label{eq:A2}
\PP\Bigl(\sup_{K}|f_N - P_Df_N| > t\Bigr) \le C_D\,t^{-2}N^{-(D+1)\kappa} + C_D\,(t^{-2} + t^{-1})\,e^{-cN} .
\end{equation}
\end{theorem}

\noindent\emph{Proof:} Section~\ref{sec:chaos}.

When $c_2 = 0$, let $\pe \ge 4$ and $\po \ge 3$ be the smallest even and smallest odd $p$ with $c_p > 0$ (with $\inf\emptyset = \infty$), and set
\begin{equation}\label{eq:alpha}
\al := \min\{\pe - 2,\; 2\po - 4\} \ge 2,
\end{equation}
\begin{equation}\label{eq:V12}
V_1 := \begin{cases} c_{\pe}\,(\pe - 1)!! & \text{if } \al = \pe - 2, \\ 0 & \text{otherwise}, \end{cases}
\qquad
V_2 := \begin{cases} \tfrac{1}{2}\,c_{\po}^2\,(2\po - 1)!! & \text{if } \al = 2\po - 4, \\ 0 & \text{otherwise}. \end{cases}
\end{equation}
The leading fluctuations come from $g_1$ and $g_2$, whose variances are asymptotic to $V_1N^{-\al/2}$ and $V_2N^{-\al/2}$ (or of smaller order if $V_1 = 0$ or $V_2 = 0$).

\begin{corollary}[Convergence rate and central limit theorem for $f_N$]\label{cor:clt}
Let $c_2 = 0$, and let $\cD$ and $K$ be as in Theorem~\ref{thm:chaos}.
\begin{enumerate}
\item[\textup{(i)}] For all $A, \eta > 0$,
\begin{equation}\label{eq:rate}
\PP\Bigl(\sup_{K}|f_N - 1| > N^{-\al/4 + \eta}\Bigr) = O(N^{-A}) .
\end{equation}
\item[\textup{(ii)}] Let $X_1 \sim \cN(0, V_1)$ and $X_2 \sim \cN(0, V_2)$ be independent real Gaussians and $G(\bet) := \bet X_1 + \bet^2X_2$. Then $N^{\al/4}(f_N - 1) \Rightarrow G$ and $N^{\al/4}\log f_N \Rightarrow G$ (taking the principal branch of the logarithm on compact subsets of $\cD$, defined with probability tending to one by~\textup{(i)}), in the topology of uniform convergence on compact subsets of $\cD$.
\end{enumerate}
\end{corollary}

For pure even $p$ we have $\al = p - 2$, $V_1 = \frac{1}{2}(p-1)!!$ and $V_2 = 0$; for pure odd $p$, $\al = 2p - 4$, $V_1 = 0$ and $V_2 = \frac{1}{8}(2p-1)!!$. Both terms are present exactly when $\pe = 2\po - 2$, for example for $\xi(t) = c_3t^3 + c_4t^4$. The term $g_1 = \int_{\Omega_N} H_N(\sig)\,\nu_N(\dd\sig)$ is a random constant shift of the energy, produced by the entries of the coupling tensors whose indices pair up.

\noindent\emph{Proof:} Section~\ref{sec:chaos}.

\begin{remark}[Algorithms for approximating $Z_N$]\label{rem:algo}
The polynomial $P_Df_N$ is computed from the couplings in $N^{O(D)}$ arithmetic operations (for fixed $\xi$): expand the moments of $H_N$ into monomials and integrate each of them, by parity on $\Sigma_N$ and by the explicit formula of~\cite[full version, Lemma~6.3]{BencsHuang2025} on $\cS_N$. If $c_2 = 0$, then \eqref{eq:A2} and \eqref{eq:rate} show that for all $A, B > 0$ there is a fixed degree $D$ such that $\frac{N\bet^2}{4} + \log P_Df_N(\bet)$ approximates $\log Z_N(\bet) := \frac{N\bet^2}{4} + \log f_N(\bet)$ to accuracy $N^{-B}$, uniformly in $\bet \in K$, with probability $1 - O(N^{-A})$, where $\log P_Df_N$ and $\log f_N$ are principal branches. This yields a deterministic polynomial-time approximation on both spin spaces and at complex temperatures. If $c_2 > 0$, then $\sup_K|f_N|^{-1}$ is bounded in probability, since every subsequential limit in law of $f_N$ is almost surely zero-free on $\cD$ (Proposition~\ref{prop:limit} and its proof). Hence \eqref{eq:A1} with $D = \lceil C\log N\rceil$ and $C = C(B, K)$ sufficiently large shows that $e^{N\bet^2/4}P_Df_N(\bet)$ approximates $Z_N(\bet)$ up to a factor $1 + O(N^{-B})$, uniformly in $\bet \in K$, with probability tending to one and in $N^{O(\log N)}$ operations. For every mixture, Theorem~\ref{thm:tube} also allows one to apply Barvinok's interpolation method~\cite{Barvinok2016} on $\cT$, as in~\cite{BencsHuang2025}.
\end{remark}

\subsection{The density of states}

Let $\mathfrak g_N := \cN(0, \frac{N}{2})$ be the law of $H_N(\sig)$ for fixed $\sig$. On the exponential scale, the distribution of energies under $\nu_N$ follows from the free energy: since $F(a) = \frac{a^2}{4}$ for $|a| \le a_s$, the G\"artner--Ellis theorem gives, for $|x| < \frac{a_s}{2}$,
\begin{equation}\label{eq:ldp}
\lim_{\eps \downarrow 0}\lim_{N\to\infty}\frac{1}{N}\log\nu_N\bigl(|H_N - xN| < \eps N\bigr) = -x^2 \qquad \text{in probability},
\end{equation}
as for the Gaussian law $\mathfrak g_N$. This determines $\nu_N(H_N \in I)$ for windows $I$ of length of order $N$ only up to a factor $e^{o(N)}$, and it says nothing about shorter windows. The next theorem compares $\nu_N(H_N \in I)$ with $\mathfrak g_N$ simultaneously on all windows of length at least $e^{-c'N}$.

\begin{theorem}[Density of states on exponentially small scales]\label{thm:dos}
Let $a_1 \in (0, a_s)$. There are $C, c' > 0$, a compact $K \sub \cT$ whose interior contains $[-a_1, a_1]$, and events $\cA_N$ with $\PP(\cA_N^c) \le Ce^{-c'N}$, such that on $\cA_N$, simultaneously for all intervals $I \sub [-\frac{a_1N}{2}, \frac{a_1N}{2}]$ with $|I| \ge e^{-c'N}$,
\begin{equation}\label{eq:dos}
\Bigl|\nu_N(H_N \in I) - \int_If_N\Bigl(\frac{2x}{N}\Bigr)\,\mathfrak g_N(\dd x)\Bigr| \le C\Bigl(N^{-1/2}\sup_K|f_N'| + e^{-c'N}\bigl(1 + \sup_K|f_N|\bigr)\Bigr)\,\mathfrak g_N(I) .
\end{equation}
\end{theorem}

Beyond the energies $\pm\frac{a_sN}{2}$, the Gaussian law $\mathfrak g_N$ no longer describes the density of states: for every $x > \frac{a_s}{2}$ there is $\eps > 0$ such that, almost surely for all sufficiently large $N$, $\nu_N(H_N \in I) \le e^{-\eps N}\,\mathfrak g_N(I)$ for all intervals $I \sub [xN, xN + 1]$ with $|I| \ge e^{-\eps N}$, and similarly for $x < -\frac{a_s}{2}$. Indeed, $\nu_N(H_N \ge xN) \le e^{-2x^2N}Z_N(2x)$, and since $2x > a_s$, the proof of Theorem~\ref{thm:sharp} bounds $\limsup_{N\to\infty}\frac{1}{N}\log Z_N(2x)$ almost surely by a deterministic constant smaller than $x^2$. Hence the right-hand side is at most $e^{-(x^2 + 3\eps)N}$ for some deterministic $\eps > 0$ and all large $N$, whereas $\mathfrak g_N(I) \ge |I|\,e^{-x^2N - O(\log N)}$.

\begin{corollary}[Energy windows: convergence rate and fluctuations]\label{cor:dos}
Let $a_1$ and $c'$ be as in Theorem~\ref{thm:dos}, and let $I_N$ be intervals with $e^{-c'N} \le |I_N| \le 1$ centred at $E_N$, where $\frac{2E_N}{N} \to a \in (-a_1, a_1)$.
\begin{enumerate}
\item[\textup{(i)}] If $c_2 = 0$, then for all $A, \eta > 0$, with probability $1 - O(N^{-A})$,
\begin{equation}\label{eq:dos_rate}
\Bigl|\frac{\nu_N(H_N \in I)}{\mathfrak g_N(I)} - 1\Bigr| \le N^{-\al/4 + \eta} \qquad \text{for all intervals } I \text{ as in Theorem~\ref{thm:dos}},
\end{equation}
and (with the logarithm well-defined on an event of probability $1 - O(N^{-A})$ by \eqref{eq:dos_rate})
\begin{equation}
N^{\al/4}\log\frac{\nu_N(H_N \in I_N)}{\mathfrak g_N(I_N)} \Rightarrow \cN\bigl(0,\, a^2V_1 + a^4V_2\bigr) .
\end{equation}
\item[\textup{(ii)}] If $c_2 > 0$, then
\begin{equation}
\frac{\nu_N(H_N \in I_N)}{\mathfrak g_N(I_N)} = f_N\Bigl(\frac{2E_N}{N}\Bigr) + O_\PP(N^{-1/2}) = f_N^{(2)}\Bigl(\frac{2E_N}{N}\Bigr) + o_\PP(1) .
\end{equation}
\end{enumerate}
\end{corollary}

The factor $f_N(\frac{2E_N}{N})$ in~\textup{(ii)} is bounded away from $0$ and $\infty$ in probability: since $f_N(0) = 1$ and $(\log f_N)'(a) = \del_a\log Z_N(a) - \frac{Na}{2}$ is $O_\PP(1)$ uniformly in $|a| \le a_1$ by Corollary~\ref{cor:consequences}\textup{(ii)} below, $\sup_{|a| \le a_1}|\log f_N(a)| = O_\PP(1)$. The same bound shows that $f_N(\frac{2E}{N})$ changes by a factor $1 + O_\PP(N^{-1}|E - E'|)$ when $E$ is replaced by $E'$ with $|E - E'| \le N$. In particular, $\nu_N(H_N \in I)/\nu_N(H_N \in I')$ equals $\mathfrak g_N(I)/\mathfrak g_N(I')$ up to a factor $1 + o_\PP(1)$, uniformly over windows $I, I'$ as in Theorem~\ref{thm:dos} that lie in a common interval of length $o(N)$.

The Gibbs measure $\mu_{H_N,a}$ reweights the energies by $e^{ax}$, and $e^{ax}\,\mathfrak g_N(\dd x) = e^{Na^2/4}\,\mathfrak g_{N,a}(\dd x)$ with $\mathfrak g_{N,a} := \cN(\frac{Na}{2}, \frac{N}{2})$. Theorem~\ref{thm:dos} therefore also describes the energy of a configuration drawn from the Gibbs measure.

\begin{corollary}[Local limit theorem under the Gibbs measure]\label{cor:gibbs}
Let $a_1$, $c'$, $K$ and $\cA_N$ be as in Theorem~\ref{thm:dos}, and call an interval $I$ \emph{admissible} if $I \sub [-\frac{a_1N}{2}, \frac{a_1N}{2}]$ and $|I| \ge e^{-c'N}$. Let $\Del_N := N^{-1/2}\sup_K|f_N'| + e^{-c'N}(1 + \sup_K|f_N|)$.
\begin{enumerate}
\item[\textup{(i)}] There is $C > 0$ such that on $\cA_N$, simultaneously for all $a \in [-a_1, a_1]$ and all admissible $I$,
\begin{equation}\label{eq:gibbs_dos}
\Bigl|\mu_{H_N,a}(H_N \in I) - \int_I\frac{f_N(2x/N)}{f_N(a)}\,\mathfrak g_{N,a}(\dd x)\Bigr| \le \frac{C\Del_N}{f_N(a)}\,\mathfrak g_{N,a}(I) .
\end{equation}
\item[\textup{(ii)}] Let $\ell_N \ge 1$ with $\ell_N/N \to 0$. For every mixture~\eqref{eq:xi},
\begin{equation}\label{eq:gibbs_llt}
\sup_{|a| \le a_1}\;\sup_I\;\Bigl|\frac{\mu_{H_N,a}(H_N \in I)}{\mathfrak g_{N,a}(I)} - 1\Bigr| = O_\PP\Bigl(N^{-1/2} + \frac{\ell_N}{N}\Bigr),
\end{equation}
where the second supremum is over all admissible $I \sub [\frac{Na}{2} - \ell_N, \frac{Na}{2} + \ell_N]$.
\item[\textup{(iii)}] If $c_2 = 0$, then for all $A, \eta > 0$, with probability $1 - O(N^{-A})$,
\begin{equation}
\Bigl|\frac{\mu_{H_N,a}(H_N \in I)}{\mathfrak g_{N,a}(I)} - 1\Bigr| \le N^{-\al/4 + \eta} \qquad \text{for all } a \in [-a_1, a_1] \text{ and all admissible } I .
\end{equation}
\end{enumerate}
\end{corollary}

For fixed $|a| < a_1$ and $\ell_N = N^{3/4}$, \eqref{eq:gibbs_llt} contains the central limit theorem: under $\mu_{H_N,a}$, the law of $(H_N - \frac{Na}{2})/\sqrt{N/2}$ converges weakly to $\cN(0,1)$, in probability with respect to the couplings. For pure $p$-spin models with large $p$, this includes temperatures at which the Gibbs measure is known to shatter~\cite{BenArousJagannath2024,ElAlaouiMontanariSellke2025,GamarnikJagannathKizildag2025,ElAlaoui2024}.

\noindent\emph{Proof of Theorem~\ref{thm:dos} and Corollaries~\ref{cor:dos} and~\ref{cor:gibbs}:} Section~\ref{sec:dos}.

\subsection{Planting and energy cumulants}

The chaos expansion also yields the exact total variation distance between the planted and unplanted models and the limits of the energy cumulants on the real axis. Recall the Gibbs measure $\mu_{H_N,a}$ from Subsection~\ref{subsec:model}. For $a \ge 0$, let $\PP_{\mathrm{null}, a}$ denote the joint law of $(\sig, H_N)$ with $H_N$ drawn from the unplanted disorder and $\sig \sim \mu_{H_N, a}$. Let $\PP_{\mathrm{pl}, a}$ denote the planted joint law in which a reference configuration $\sig^* \sim \nu_N$ is drawn first and $H_N \mid \sig^*$ has density $e^{aH_N(\sig^*) - Na^2/4}$ with respect to the unplanted law; equivalently, $H_N(\tau) \stackrel{d}{=} \wt H_N(\tau) + Na\xi(R(\tau, \sig^*))$ is an unplanted Hamiltonian shifted by a deterministic spike centred at $\sig^*$. Planting is called \emph{quiet} when $\PP_{\mathrm{pl}, a}$ and $\PP_{\mathrm{null}, a}$ are asymptotically indistinguishable in total variation, so that properties holding with high probability under the planted law transfer to typical Gibbs samples. For $k \ge 1$ and real $a$, let $\chi_k^{\mathrm{Gibbs}}(H_N; a) := \del_\bet^k \log Z_N(\bet)\big|_{\bet = a}$ be the $k$-th quenched cumulant of $H_N$ under $\mu_{H_N, a}$.

\begin{corollary}[Total variation distance to the planted model, and energy cumulants]\label{cor:consequences}
Let $a_1 \in (0, a_s)$.
\begin{enumerate}
\item[\textup{(i)}] \textup{(Total variation)} If $c_2 = 0$, then uniformly in $a \in [0, a_1]$,
\begin{equation}\label{eq:tv}
N^{\al/4}\,d_{\mathrm{TV}}\bigl(\PP_{\mathrm{pl}, a},\, \PP_{\mathrm{null}, a}\bigr) \longrightarrow \sqrt{\frac{a^2V_1 + a^4V_2}{2\pi}} .
\end{equation}
If $c_2 > 0$, then for every $a \in [0, a_1]$, $d_{\mathrm{TV}}(\PP_{\mathrm{pl}, a}, \PP_{\mathrm{null}, a}) = \frac{1}{2}\E[|f_N^{(2)}(a) - 1|] + o(1)$, the laws $\PP_{\mathrm{pl}, a}$ and $\PP_{\mathrm{null}, a}$ are mutually contiguous, and $\frac{1}{2}\E[|f_N^{(2)}(a) - 1|]$ stays bounded away from $1$, uniformly in $N$ and $a \in [0, a_1]$.
\item[\textup{(ii)}] \textup{(Cumulants)} Put $m_1(a) := \frac{N}{2}a$, $m_2(a) := \frac{N}{2}$, and $m_k(a) := 0$ for $k \ge 3$. If $c_2 = 0$, then, jointly as random functions in $C([-a_1, a_1])$,
\begin{equation}
N^{\al/4}\bigl(\chi_1^{\mathrm{Gibbs}} - m_1\bigr) \Rightarrow X_1 + 2aX_2, \qquad
N^{\al/4}\bigl(\chi_2^{\mathrm{Gibbs}} - m_2\bigr) \Rightarrow 2X_2,
\end{equation}
while $N^{\al/4}\sup_{|a| \le a_1}|\chi_k^{\mathrm{Gibbs}}(H_N; a)| \to 0$ in probability for $k \ge 3$. Moreover, for all $k \ge 1$ and $A, \eta > 0$,
\begin{equation}\label{eq:cumulant_dev}
\PP\Bigl(\sup_{|a| \le a_1}\bigl|\chi_k^{\mathrm{Gibbs}}(H_N; a) - m_k(a)\bigr| > N^{-\al/4 + \eta}\Bigr) = O(N^{-A}) .
\end{equation}
If $c_2 > 0$, then $\sup_{|a| \le a_1}|\chi_k^{\mathrm{Gibbs}}(H_N; a) - m_k(a)| = O_{\PP}(1)$ for every $k \ge 1$.
\end{enumerate}
\end{corollary}

\noindent\emph{Proof:} Section~\ref{sec:chaos}.

For pure even $p$, the distance in \eqref{eq:tv} is asymptotic to $a\sqrt{(p-1)!!/(4\pi)}\,N^{-(p-2)/4}$, and for pure odd $p$ to $a^2\sqrt{(2p-1)!!/(16\pi)}\,N^{-(p-2)/2}$, for fixed $a \in (0, a_s)$.

On the hypercube $\Sigma_N$, it is also customary in the fluctuation and cluster-expansion literature to omit repeated indices from \eqref{eq:H}, eliminating the constant energy shift $g_1$ and lower-degree diagonal terms. All of our results carry over to this model, with the $c_2 = 0$ fluctuations governed directly by $g_2$ at scale $N^{-(p_{\min} - 2)/2}$ for both even and odd $p_{\min} \ge 3$.

\begin{proposition}[Ising models with distinct indices]\label{prop:distinct}
On $(\Sigma_N, \mu_N)$, consider the distinct-indices Hamiltonian
\begin{equation}\label{eq:H_dist}
H_N^{\mathrm{dist}}(\sig) := \sum_{p=2}^{P}\sqrt{\frac{Nc_p}{\binom{N}{p}}}\sum_{1 \le i_1 < \dots < i_p \le N} J^{(p)}_{i_1\dots i_p}\,\sig_{i_1}\cdots\sig_{i_p} \qquad (N \ge P),
\end{equation}
with the same mixture \eqref{eq:xi}, thresholds $a_s$ and $\bet_{\mathrm{2nd}}$ in \eqref{eq:thresholds_is}, and regions $\cT, \cC_s, \cD_s$, and let $Z_N^{\mathrm{dist}}$, $f_N^{\mathrm{dist}}$ and $f_N^{(2),\mathrm{dist}}$ denote the corresponding partition functions. Then Theorems~\ref{thm:tube}, \ref{thm:cone}, \ref{thm:sharp}, \ref{thm:chaos}, \ref{thm:dos} and Corollaries~\ref{cor:clt}, \ref{cor:dos}, \ref{cor:gibbs}, \ref{cor:consequences} hold for $H_N^{\mathrm{dist}}$ with $(Z_N, f_N, f_N^{(2)})$ replaced by $(Z_N^{\mathrm{dist}}, f_N^{\mathrm{dist}}, f_N^{(2),\mathrm{dist}})$ and, when $c_2 = 0$, with $(\al, V_1, V_2)$ replaced by
\begin{equation}\label{eq:V_dist}
\al_{\mathrm{dist}} := 2p_{\min} - 4, \qquad V_1^{\mathrm{dist}} := 0, \qquad V_2^{\mathrm{dist}} := \tfrac{1}{2}\,c_{p_{\min}}^2\,p_{\min}!.
\end{equation}
\end{proposition}

\noindent\emph{Proof:} Subsection~\ref{subsec:distinct}.

\subsection{Related literature}\label{subsec:literature}

\emph{Complex temperatures.} Complex-temperature Fisher zeros of mean-field spin glasses were introduced in the random energy model (REM) by Derrida~\cite{Derrida1991} and investigated numerically by Moukarzel and Parga~\cite{MoukarzelParga1991}. For spherical models, Fisher zeros and complex-temperature phase diagrams were studied via the replica method by Obuchi and Takahashi~\cite{ObuchiTakahashi2012,TakahashiObuchi2013}; see also Kent-Dobias and Kurchan~\cite{KentDobiasKurchan2022} for analytic continuation over complex landscapes. Replica computations predict that the limiting density of zeros vanishes in the paramagnetic phase adjacent to the high-temperature part of the real axis, for the REM~\cite{Takahashi2011} and for spherical models~\cite{TakahashiObuchi2013}. Rigorous complex-temperature phase diagrams, fluctuations, and zero distributions have been established across a hierarchy of hierarchical and mean-field models: for the REM by Kabluchko and Klimovsky~\cite{KabluchkoKlimovsky2014}, for the generalised random energy model (GREM) by Kabluchko and Klimovsky~\cite{KabluchkoKlimovsky2014grem}, for the complex branching Brownian motion (BBM) energy model by Hartung and Klimovsky~\cite{HartungKlimovsky2015,HartungKlimovsky2018}, and for the complex continuous random energy model (CREM) on Galton--Watson trees in both the weak-correlation regime and beyond weak correlations by Fels, Hartung and Klimovsky~\cite{FelsHartungKlimovsky2023,FelsHartungKlimovsky2026}. For the spherical Sherrington--Kirkpatrick model, that is, the pure $2$-spin case $\xi(t) = \frac{1}{2}t^2$ on $\cS_N$, Klimovsky and Nguyen~\cite{KlimovskyNguyen} determined the full phase diagram and the limiting zero density. In our normalisation, with probability tending to one there are no zeros on compact subsets of the disc $\{|\bet| < 1\}$ and of the half-planes $\{|\re\bet| > 1\}$. In the remaining region $\{|\re\bet| < 1,\ |\bet| > 1\}$, the zeros have the constant limiting density $\frac{N}{2\pi}$. Outside spin glass theory, partition functions at complex temperature appear in quantum dynamics~\cite{HeylPolkovnikovKehrein2013,Heyl2018,WeiLiu2012,PengEtAl2015}, in interference phenomena in random media~\cite{DerridaEvansSpeer1993,DobrinevskiLeDoussalWiese2011}, in complex Gaussian multiplicative chaos~\cite{LacoinRhodesVargas2015,Lacoin2022}, and in probabilistic models of the Riemann zeta function~\cite{SaksmanWebb2020}, whose large values on short intervals are in turn studied with ideas from spin glasses and branching random walks~\cite{ArguinTai2019,ArguinEtAl2019}.

\emph{Zero-free regions.} Bencs, Huang, Lee, Liu and Regts~\cite{BencsHuang2025} proved that mean-field spin glasses of arbitrary degree $p \ge 2$ on both the sphere and the hypercube have no Fisher zeros, with probability tending to one, in the disc $\{|\bet| < (1-\eps)\bet_{\mathrm{2nd}}\}$. Because their proof uses the untruncated second moment, it stops at $\bet_{\mathrm{2nd}}$, which is strictly below $a_s$ whenever $2c_2 a_s^2 < 1$. For the spherical $2$-spin model, $\bet_{\mathrm{2nd}} = a_s = 1$, and the disc is optimal: by~\cite{KlimovskyNguyen}, zeros have positive density in every neighbourhood of each point of the circle $\{|\bet| = 1\}$. If $\bet_{\mathrm{2nd}} < a_s$, then Theorem~\ref{thm:tube} and, if $2c_2a_s^2 < 1$, Theorem~\ref{thm:cone} give zero-free regions that contain $(-a_s, a_s)$ and hence extend beyond the disc. To our knowledge, these are the first such results for spherical or Ising spins. Theorem~\ref{thm:cone} also bounds from below the angle at which zeros can approach $\pm a_s$. For the REM and the GREM, such angles can be read off from the complex phase diagrams~\cite{KabluchkoKlimovsky2014,KabluchkoKlimovsky2014grem}; for mixed $p$-spin models with $\bet_{\mathrm{2nd}} < a_s$ we are not aware of earlier rigorous bounds. For the quantum Sachdev--Ye--Kitaev model, Zlokapa~\cite{Zlokapa2026} proved zero-freeness in a disc at sufficiently high temperature. In parallel, Chen, Wang and Zhang~\cite{ChenWangZhang2026} (using a related planting-and-truncation strategy) and Bencs et al.~\cite{BencsHuang2026II} established zero-freeness on sparse random regular graphs up to the replica-symmetry-breaking and Kesten--Stigum thresholds.

\emph{The static threshold.} On the real axis, the threshold $a_s$ is rigorously characterised by the Parisi formula~\cite{CrisantiSommers1992,Guerra2003,Talagrand2006sph,Talagrand2006ising,Chen2013,Panchenko2014}: the quenched and annealed free energies agree at $a$ if and only if $\delta_0$ minimises the Parisi functional. For Ising spins this functional is convex in the distribution function $x$ of the order parameter. Panchenko~\cite{Panchenko2005} proved this along ordered pairs. Bovier and Klimovsky~\cite[\S6.2]{BovierKlimovsky2009} represented the solution of the Parisi PDE as the value of a stochastic control problem and deduced strict convexity for strictly convex increasing terminal conditions.\footnote{After the substitution $u = -(x\dot Q)^{1/2}w$ in~\cite[(6.13)]{BovierKlimovsky2009}, where $u$ is the control and $Q$ the overlap path there, the expression under the supremum is convex in $x$ for every convex terminal condition, so the monotonicity assumption is not needed for convexity, and the Ising case $\log\cosh$ is included.} Strict convexity in the Ising case was proved by Auffinger and Chen~\cite{AuffingerChen2015cmp,AuffingerChen2015ptrf} and, by stochastic control, by Jagannath and Tobasco~\cite{JagannathTobasco2016,JagannathTobasco2017}. Hence $\delta_0$ is a minimiser if and only if no transfer of mass from $0$ to a point $q$ lowers the functional to first order, that is, $\Phi_{\mathrm{Is}}(a, q) \le 0$ for all $q \in [0,1]$, which gives \eqref{eq:thresholds_is}. For pure Ising $p$-spin models, Chen~\cite{Chen2019} derived this characterisation of $a_s$ from the Parisi formula. Theorem~\ref{thm:sharp} contains a direct proof of the characterisation on both spaces, from the replica-symmetric and $1$-RSB upper bounds and the truncated second moment. On the sphere, for $a < a_s$, this is the argument of Huang and Sellke~\cite[Section~3.1]{HuangSellke2023}. For even Ising mixtures these upper bounds hold at every finite $N$ by elementary Guerra interpolation, whereas for odd degrees we invoke Talagrand's positivity principle~\cite[Theorem~2.16]{Panchenko2013} and the $1$-RSB upper bound of Panchenko~\cite{Panchenko2014}. Earlier real-axis fluctuation and pure-state results include~\cite{Talagrand2000,BaikLee2016,Subag2017}.

\emph{Other transitions on the real axis.} In the physics literature, the onset of shattering in pure $p$-spin models with $p \ge 3$ is identified with a dynamical transition at some $a_d < a_s$~\cite{KirkpatrickThirumalai1987,CrisantiHornerSommers1993}. Shattering was proved for spherical spins, for $p \ge 4$ and $a$ close to $a_s$~\cite{BenArousJagannath2024} and on a larger interval for $p$ sufficiently large~\cite{ElAlaouiMontanariSellke2025}, and for Ising spins for $p$ sufficiently large~\cite{GamarnikJagannathKizildag2025,ElAlaoui2024}. Above $a_s$, the Parisi measure of these models has one step of replica symmetry breaking for all $a > a_s$ in the spherical case~\cite{CrisantiSommers1992,Talagrand2006sph,Chen2013}. For pure Ising $p$-spin models with $p \ge 3$, this holds up to some $a_G \in (a_s, \infty)$, and there is full replica symmetry breaking for $a > a_G$, as predicted by Gardner~\cite{Gardner1985} and proved by Zhou~\cite{Zhou2024,Zhou2026}.

\emph{Fluctuations.} For pure Ising $p$-spin models, central limit theorems for $\log Z_N$ at real temperature were proved by Bovier, Kurkova and L\"owe~\cite{BovierKurkovaLowe2002} for even $p$, and for the model with distinct indices, on two successive scales and for all $p \ge 3$, by Bovier and Schertzer~\cite{BovierSchertzer2024}, up to a larger explicit threshold, which lies beyond $\bet_{\mathrm{2nd}}$. For Ising mixtures with distinct indices below $\bet_{\mathrm{2nd}}$ (at real temperature with zero or weak external field), Dey and Wu~\cite{DeyWu2026} expanded the partition function over hypergraphs, truncated to finite clusters, and established Gaussian fluctuations governed by $\pe$ and $\po$. For $c_2 > 0$, Aizenman, Lebowitz and Ruelle~\cite{AizenmanLebowitzRuelle1987} proved Gaussian fluctuations of $\log Z_N$ in the Sherrington--Kirkpatrick model without external field for all $a < 1$, and Banerjee and Belius~\cite{BanerjeeBelius2021} proved them for Ising mixtures at sufficiently high temperature, showing that they arise from cycle counts in the $2$-spin component. Theorems~\ref{thm:tube}\textup{(ii)} and~\ref{thm:cone} give the comparison with the $2$-spin component up to $a_s$, at complex temperatures and on both spaces. For $|\bet| < \bet_{\mathrm{2nd}}$, the chaos expansion of $f_N$ converges in $L^2$ uniformly in $N$. Beyond $\bet_{\mathrm{2nd}}$ the $L^2$ norm of $f_N$ grows exponentially, and Theorem~\ref{thm:chaos} shows that the truncated expansions still approximate $f_N$ in probability, up to $a_s$. Together with Corollary~\ref{cor:clt}, it establishes Gaussian fluctuations for the model \eqref{eq:H} up to $a_s$, at complex temperatures in $\cD$ and on both spaces, with quantitative error bounds. In the full-tensor model \eqref{eq:H}, entries with repeated indices contribute at leading order: for even $\pe \ge 4$ they change both the variance constants in \eqref{eq:V12} and the fluctuation exponent $\al$ (via the constant energy shift $g_1$), whereas for odd $\po$ both distinct-index and repeated-index entries contribute to $g_2$ at the same order $N^{-(\po - 2)/2}$. Proposition~\ref{prop:distinct} gives the corresponding results for the distinct-indices Ising model \eqref{eq:H_dist} up to $a_s$ and at complex temperatures in $\cD$, recovering the distinct-indices variance $\frac{1}{2}c_{p_{\min}}^2\,p_{\min}!$ at scale $N^{-(p_{\min} - 2)/2}$ for both even and odd $p_{\min} \ge 3$.

\emph{Approximation of $\log Z_N$.} From zero-freeness, Bencs et al.~\cite{BencsHuang2025} deduced a deterministic quasi-polynomial time approximation of $Z_N$ below $\bet_{\mathrm{2nd}}$ and asked for an algorithm up to $a_s$, suggesting that a suitable truncation of the second moment might reach it. For Ising spins at real temperature, polynomial-time algorithms were obtained below $\bet_{\mathrm{2nd}}$ by Harbuzova, Lepsveridze, Majid and Moitra~\cite{HarbuzovaEtAl2026} (combining colour coding with the zero-freeness of~\cite{BencsHuang2025}) and by Wu~\cite{Wu2026} via cluster expansion. Up to $a_s$, Schmidhuber and Zlokapa~\cite{SchmidhuberZlokapa2026} used the cavity method to compute $\log Z_N$ and local thermal expectations in polynomial time for Ising mixtures of minimum degree at least $3$ and for the Sherrington--Kirkpatrick model. For minimum degree at least $3$, they approximate Gibbs averages by Hermite expansions of fixed degree in the couplings. Theorem~\ref{thm:chaos} gives an expansion of this kind for $f_N$ itself, at complex temperatures and on both spaces. Remark~\ref{rem:algo} deduces algorithms for the cases not covered in~\cite{SchmidhuberZlokapa2026}: the sphere, and mixtures that combine a $2$-spin part with higher degrees. They run in polynomial time if $c_2 = 0$ and in quasi-polynomial time $N^{O(\log N)}$ if $c_2 > 0$.

\emph{Density of states.} The statistics of energies near a fixed level were studied by Bovier and Kurkova~\cite{BovierKurkova2006}, who proved Poisson statistics (the local REM picture) at sub-extensive energies. Theorem~\ref{thm:dos} concerns extensive energies at a coarser, yet still exponentially small, resolution. For systems without disorder, the step from the location of zeros to a central limit theorem goes back to Iagolnitzer and Souillard~\cite{IagolnitzerSouillard1979}, and Lebowitz, Pittel, Ruelle and Speer~\cite{LebowitzPittelRuelleSpeer2016} deduced local limit theorems. Theorem~\ref{thm:dos} follows by Fourier inversion from the vertical-line bound of Lemma~\ref{lem:vertical}, which controls $Z_N$ on the part of the line outside $\cT$. For the energy under the Gibbs measure of the Sherrington--Kirkpatrick model, central limit theorems at high temperature were proved by Comets and Neveu~\cite{CometsNeveu1995} without external field, for all $a < 1$, and by Chatterjee and Crawford~\cite{ChatterjeeCrawford2009} with external field, for sufficiently small $a$. Corollary~\ref{cor:gibbs} refines the former to a local limit theorem on windows of exponentially small length, uniformly in $|a| \le a_1$, and extends it to all mixtures and both spaces, up to $a_s$.

\emph{Planting.} On the real axis, total-variation convergence of the planted and unplanted laws (quiet planting or contiguity) up to $a_s$ is closely connected to statistical detection thresholds in spiked tensor models~\cite{PerryWeinBandeira2020}. For pure Ising $p$-spin models ($p \ge 3$, including odd $p$), Chen~\cite{Chen2019} proved $d_{\mathrm{TV}}(\PP_{\mathrm{pl}, a}, \PP_{\mathrm{null}, a}) \to 0$ with a polynomial rate for all $a < a_s$. The proof shows that the overlap of two replicas concentrates at $0$ and that $\log Z_N(a) - \frac{Na^2}{4}$ tends to $0$ in probability at a polynomial rate; by Remark~3 there, these estimates extend to mixtures with $c_2 = 0$. The sharp detection threshold was established for spiked spherical tensors by Jagannath, Lopatto and Miolane~\cite{JagannathLopattoMiolane2020}, and for multiple spikes with bounded i.i.d.\ priors by Chen, Handschy and Lerman~\cite{ChenHandschyLerman2021}. Relative to these real-axis results, our main contribution is complex-plane zero-freeness on $\cD_s$ and the chaos expansion there. In addition, Corollary~\ref{cor:consequences} treats arbitrary finite mixtures on both spaces, including the contiguity regime $c_2 > 0$, and gives the exact asymptotics of the total variation distance and the limit laws of the quenched energy cumulants.

\subsection{Proof strategy}\label{subsec:strategy}

For real $a \in (\bet_{\mathrm{2nd}}, a_s)$, the untruncated second moment of $Z_N(a)$ grows exponentially due to rare disorder realisations that create configurations $\sig$ whose overlap neighbourhoods carry atypical Gibbs mass. We truncate the complex partition function $Z_N(a + ib)$ to the set $T_{a,c}$ of configurations $\sig$ for which the integral of $e^{aH_N(\tau)}$ over $\{\tau : |R(\tau, \sig)| > \delta\}$ is less than $e^{-cN}e^{Na^2/4}$; see \eqref{eq:Ak_T_def} and Lemma~\ref{lem:reduction}. At real temperature, truncated second moments were used by Talagrand~\cite{Talagrand2000} for pure Ising $p$-spin models, and by Huang and Sellke~\cite{HuangSellke2023}, with a truncation of this form, for spherical mixed $p$-spin models up to $a_s$. Evaluating the first two moments of the truncated integral tilts the Gaussian disorder law by $\exp(a\sum_{i=1}^k H_N(\sig^i))$ ($k \le 2$), implementing the \emph{planting} (or quiet planting) change of measure~\cite{AchlioptasCojaOghlan2008,KrzakalaZdeborova2009,CojaOghlanKrzakalaPerkinsZdeborova2018,ElAlaouiMontanariSellke2025}. Under this planted law, the quenched free energy of an overlap slice is the Franz--Parisi potential~\cite{FranzParisi1995,Subag2017,Subag2024}. The two spin spaces require distinct geometric arguments:
\begin{enumerate}
\item \emph{On the sphere $\cS_N$ (Section~\ref{sec:sph_planted}),} projecting onto $\operatorname{span}\{\sig^1, \dots, \sig^k\}$ decomposes the complement into spheres of dimension $N - k$ on which the Hamiltonian is again a spherical mixed $p$-spin model with a random linear field. The replica-symmetric spherical Parisi upper bound at order parameter $u = \frac{q}{1+q}$ bounds every slice uniformly by $\frac{a^2}{4} + \Phi_{\mathrm{sph}}(a, q)$, while the diverging slice entropy $\frac{1}{2}\log(1-q^2)$ controls overlaps $q \to 1$.
\item \emph{On the hypercube $\Sigma_N$ (Section~\ref{sec:is_planted}),} two additional estimates are needed. First, the single-site entropy at $q = 1$ is finite ($\log 2$), so $q = 1$ is a boundary point of finite entropy; the $1$-RSB derivative $\Phi_{\mathrm{Is}}$ satisfies $\Phi_{\mathrm{Is}}(a, 1) > \frac{a^2}{4} - \log 2$ and $\del_q\Phi_{\mathrm{Is}}(a, 1) < 0$, ensuring that one estimate covers all overlaps up to $q = 1$. Second, $k$-replica planting partitions coordinates into $2^k \le 4$ blocks according to $(\sig_r^1, \dots, \sig_r^k) \in \{\pm 1\}^k$ with arbitrary empirical weights $(p_s)$. We cover the possible block magnetisations by small boxes. In each box we tilt every block by the finite Lagrange multiplier of the magnetisation closest to zero, and a replica-symmetric Guerra bound that is uniform in the external field bounds the expected log-partition function by $-\sum_s p_s\Lambda_\gam^*(\hat m_s)$. This Guerra bound holds at finite $N$ for even mixtures, and asymptotically (uniformly over all external fields $h \in \R^N$) for general mixtures via a vanishing generic perturbation and Talagrand's positivity principle. Strict convexity of $x \mapsto \Lambda_\gam^*(\sqrt{x})$ (Lemma~\ref{lem:convex}) and Bessel's inequality in $L^2(\{\pm 1\}^k, p)$ then match $\frac{a^2}{4} + \Phi_{\mathrm{Is}}(a, \hat q)$.
\end{enumerate}
With these bounds both models are treated by one argument. Up to exponentially small errors, the truncated second moment is an integral over pairs with small overlap (Section~\ref{sec:tube}), which gives tightness, the comparison with the $2$-spin component, and Theorem~\ref{thm:tube}\textup{(ii)}. Section~\ref{sec:cone} contains the proof of Theorem~\ref{thm:cone}, which uses a bound on the exponential moments of the log-partition function at fixed overlap, and Section~\ref{sec:sharp} the proof of Theorem~\ref{thm:sharp}. In Section~\ref{sec:chaos} we compare the truncated second moment with the sum of the variances of the first $D$ chaos components. The two differ only by the tail of an exponential series, which yields Theorem~\ref{thm:chaos} and its corollaries. In Section~\ref{sec:dos} the same truncation, applied on whole vertical lines $a + i\R$, gives Theorem~\ref{thm:dos} by Fourier inversion.

To our knowledge, three steps of this argument are new: the planting bound for two replicas on the hypercube, uniform in the block weights $(p_s)$ and valid for even and odd degrees (Lemmas~\ref{lem:box} and~\ref{lem:planted_is}); the bound on the fluctuations of the slice free energies by the variance $\xi(q)$ instead of $\xi(1)$, which determines the opening angle in Theorem~\ref{thm:cone} (Lemmas~\ref{lem:variance_sph} and~\ref{lem:variance_is}); and the second-moment bound for the truncated integral on whole vertical lines (Lemma~\ref{lem:vertical}).

\section{The Spherical Model: Free Energy at Fixed Overlap and Planting}\label{sec:sph_planted}

In this section we work in the spherical model $(\cS_N, \lam_N)$ with an arbitrary finite mixture \eqref{eq:xi}. Set $f_{\mathrm{RS}}(q) := -q - \log(1-q)$ and $h_{\mathrm{sph}}(q) := -\frac{1}{2}\log(1-q^2)$ for $q \in (0,1)$, and define $\Phi_{\mathrm{sph}}(a, q) := \frac{1}{2}(a^2\xi(q) - f_{\mathrm{RS}}(q))$ together with
\begin{equation}\label{eq:thresholds_sph}
a_s := \inf_{q \in (0,1)} \sqrt{\frac{f_{\mathrm{RS}}(q)}{\xi(q)}}, \qquad
\bet_{\mathrm{2nd}} := \inf_{q \in (0,1)} \sqrt{\frac{h_{\mathrm{sph}}(q)}{\xi(q)}}.
\end{equation}
Both quotients are positive and continuous on $(0,1)$, tend to $+\infty$ as $q \uparrow 1$, and tend to $(2c_2)^{-1}$ as $q \downarrow 0$ ($+\infty$ if $c_2 = 0$). Since $f_{\mathrm{RS}}(q) - h_{\mathrm{sph}}(q) = \sum_{k \ge 1}\frac{q^{2k+1}}{2k+1} > 0$, we have $0 < \bet_{\mathrm{2nd}} \le a_s \le (2c_2)^{-1/2}$, with $\bet_{\mathrm{2nd}} < a_s$ whenever $2c_2 a_s^2 < 1$. In the proofs, $a_s$ and $\bet_{\mathrm{2nd}}$ denote the values given by \eqref{eq:thresholds_sph}. Theorem~\ref{thm:sharp} identifies $a_s$ with the free-energy threshold of Section~\ref{sec:intro}, while Lemma~\ref{lem:disc} shows $\sup_N\E[|f_N(\bet)|^2] < \infty$ for $|\bet| < \bet_{\mathrm{2nd}}$. Conversely, for $|\bet| > \bet_{\mathrm{2nd}}$ there exists $q \in (0,1)$ with $|\bet|^2\xi(q) > h_{\mathrm{sph}}(q)$, so $\E[|f_N(\bet)|^2] = \int_{\cS_N^2} e^{N|\bet|^2\xi(R_{12})}\,\lam_N^{\otimes 2}(\dd\sig^1, \dd\sig^2)$ grows exponentially in $N$. Put $\kappa_\theta := (1 + \theta)^{P/2}$ and, for $a \ge 0$ and $0 < \theta \le \delta < \frac{1}{3}$,
\begin{equation}\label{eq:Delta_sph}
\Del_{\mathrm{sph}}(a, \delta, \theta) := \tfrac{1}{2}\bigl(a_s^2 - (2\kappa_\theta - 1)a^2\bigr)\,\xi(\delta).
\end{equation}

\subsection{The free energy at fixed overlap}

For $q \in (0,1)$, the polynomial $\xi_q(t) := \xi(q^2 + (1-q^2)t) - \xi(q^2)$ has nonnegative coefficients and $\xi_q(0) = 0$; it is the mixture of a spherical model with interactions of degrees $1, \dots, P$, the degree-$1$ term being a Gaussian linear field.

\begin{lemma}[Upper bound on the free energy at fixed overlap $q$]\label{lem:slice_sph}
Let $a \ge 0$ and $q \in (0,1)$, and for $d \ge 2$ let $Y_d$ be a centred Gaussian field on $\cS_d$ with covariance $\E[Y_d(\om)Y_d(\om')] = d\,\xi_q(R(\om,\om'))$. Then
\begin{equation}\label{eq:slice_parisi}
\limsup_{d \to \infty}\frac{1}{d}\,\E\Bigl[\log\int_{\cS_d} e^{aY_d(\om)}\,\lam_d(\dd\om)\Bigr] \le \cG_{\mathrm{sph}}(a, q) := \frac{a^2}{4} - \frac{a^2}{2}\,\xi(q) + \frac{q - \log(1+q)}{2}.
\end{equation}
\end{lemma}

\begin{proof}
The field $aY_d$ is the Hamiltonian of a mixed spherical model with mixture $a^2\xi_q$, whose degrees start at $1$. Its limiting free energy is therefore given by the spherical Parisi formula of Chen~\cite[Theorem~1.1]{Chen2013}, which allows a degree-$1$ term. Evaluating the Parisi functional at the replica-symmetric distribution function $\ind_{[u,1]}$ with $u \in (0,1)$ bounds the left-hand side of \eqref{eq:slice_parisi}, for every $D > 0$, by
\begin{equation}
\tfrac{1}{2}\Bigl[D - 1 - \log D + \Bigl(\frac{1}{D} - (1-u)\Bigr)a^2\xi_q'(u) + a^2\bigl(\xi_q(1) - \xi_q(u)\bigr)\Bigr].
\end{equation}
Choosing $u := \frac{q}{1+q}$ and $D := \frac{1}{1-u} = 1 + q$ eliminates the $\xi_q'(u)$ term. Since $q^2 + (1-q^2)u = q$, we have $\xi_q(1) - \xi_q(u) = \xi(1) - \xi(q) = \frac{1}{2} - \xi(q)$, yielding $\cG_{\mathrm{sph}}(a, q)$.
\end{proof}

This bound, with the same order parameter, is contained in the proof of~\cite[Lemma~3.3]{HuangSellke2023}; for pure $p$-spin models, see also~\cite[Proposition~3.9]{ElAlaouiMontanariSellke2025}.

We also record the standard Lipschitz bound for $H_N$ on the ball $\{\|\tau\|_2 \le \sqrt N\}$. Letting $\|J^{(p)}\|$ denote the injective operator norm of $J^{(p)}$ over unit vectors in $\R^N$, a net argument gives $\E[\|J^{(p)}\|] \le C_p\sqrt N$, whence
\begin{equation}\label{eq:lipschitz}
\E\Bigl[\sup_{\|\tau\|_2 \le \sqrt N}\|\nabla H_N(\tau)\|_2\Bigr] \le C\sqrt N, \qquad
\E\Bigl[\sup_{\|\tau\|_2 \le \sqrt N}|H_N(\tau)|\Bigr] \le CN.
\end{equation}
We use Gaussian concentration in the following form~\cite[Theorem~5.6]{BoucheronLugosiMassart2013}: if $X$ is a vector of i.i.d.\ standard Gaussian random variables and $F$ is an $L$-Lipschitz function, then
\begin{equation}\label{eq:gauss_conc}
\PP\bigl(F(X) \ge \E[F(X)] + t\bigr) \le e^{-t^2/(2L^2)} \qquad \text{for all } t > 0.
\end{equation}
Since $\|J^{(p)}\|$ is $1$-Lipschitz in the entries of $J^{(p)}$, this shows that, after increasing $C$, both suprema satisfy these bounds outside an event of probability at most $e^{-N}$.

\subsection{The truncation under planting}

For both models we use the same definitions of typical sets and planted laws: given $0 < \theta \le \delta$, $a \in \R$, and $c > 0$, set for $k \in \{1,2\}$
\begin{align}\label{eq:Ak_T_def}
A_1 &:= \Omega_N, \qquad A_2 := \bigl\{(\sig^1, \sig^2) \in \Omega_N^2 : |R(\sig^1, \sig^2)| \le \theta\bigr\}, \nonumber\\
T_{a,c} &:= \Bigl\{\sig \in \Omega_N : \int_{\{|R(\tau,\sig)| > \delta\}} e^{aH_N(\tau)}\,\nu_N(\dd\tau) < e^{-cN}e^{Na^2/4}\Bigr\},
\end{align}
and let $\PP_{a,\vec\sig}$ be the $k$-replica planted disorder law with density proportional to $\exp(a\sum_{i=1}^k H_N(\sig^i))$ with respect to $\PP$.

\begin{lemma}[The planted configuration lies in $T_{a,c}$ with high probability, spherical case]\label{lem:planted_sph}
In the spherical model, fix $0 < \theta \le \delta < \frac{1}{3}$ and $c > 0$, and let $\Pi \sub [0, a_s) \times [0, \infty)$ be compact such that
\begin{equation}\label{eq:planted_cond_sph}
\Del_{\mathrm{sph}}(a, \delta, \theta) - c > a\sqrt{\wt c} \qquad \text{for all } (a, \wt c) \in \Pi.
\end{equation}
Then there exists $N_0$ such that for all $N \ge N_0$, $(a, \wt c) \in \Pi$, $k \in \{1,2\}$, and $\vec\sig \in A_k$,
\begin{equation}
\PP_{a,\vec\sig}\bigl(\sig^1 \notin T_{a,c}\bigr) \le e^{-\wt c N}.
\end{equation}
\end{lemma}

\begin{proof}
By compactness there is $\om_0 > 0$ with $\Del_{\mathrm{sph}}(a, \delta, \theta) - c \ge a\sqrt{\wt c} + 4\om_0$ on $\Pi$. Constants $C, C_1$ and $o(1)$ terms below are uniform in $(a, \wt c) \in \Pi$ and $\vec\sig \in A_k$.

Under $\PP_{a,\vec\sig}$, completing the square shows that $H_N(\tau)$ has the law of $\wt H_N(\tau) + aN\sum_{i=1}^{k}\xi(R(\tau, \sig^i))$, where $\wt H_N \stackrel{d}{=} H_N$. The Gram matrix $G = (R(\sig^i, \sig^j))_{i,j \le k}$ has eigenvalues in $[1 - \theta, 1 + \theta] \sub (0, \infty)$, so $V := \operatorname{span}\{\sig^1, \dots, \sig^k\}$ has dimension $k$. Choose an orthonormal basis $(e_1, \dots, e_k)$ of $V$ with $e_1 = \sig^1/\sqrt N$ and write
\begin{equation}
\tau = \sqrt N\sum_{l=1}^{k} x_l(\tau)e_l + \sqrt{1 - \wt q(\tau)^2}\;\om(\tau), \qquad \wt q(\tau) := \|x(\tau)\|_2, \qquad \om(\tau) \perp V,\ \|\om(\tau)\|_2 = \sqrt N.
\end{equation}
With $q_i(\tau) := R(\tau, \sig^i)$, we have $q_1 = x_1$ and $\wt q^2 = q^{\mathsf T}G^{-1}q \ge (1 + \theta)^{-1}\sum_i q_i^2$. Since $\sum_i |q_i|^p \le (\sum_i q_i^2)^{p/2}$ for $p \ge 2$,
\begin{equation}\label{eq:bessel_sph}
\sum_{i=1}^{k}\xi\bigl(|q_i(\tau)|\bigr) \le \sum_{p=2}^{P} c_p (1 + \theta)^{p/2}\wt q(\tau)^p \le \kappa_\theta\,\xi\bigl(\wt q(\tau)\bigr).
\end{equation}
For $\eps \in (0, \frac{1-\delta}{4})$, $\{|R(\tau, \sig^1)| > \delta\}$ is covered by $P_\eps := \{\wt q(\tau) > 1 - \eps\}$ and $I_\eps := \{|x_1(\tau)| > \delta,\ \wt q(\tau) \le 1 - \eps\}$.

\emph{Overlaps close to $1$ (the set $P_\eps$).} Under $\lam_N$, $\wt q(\tau)^2 \sim \operatorname{Beta}(\frac{k}{2}, \frac{N-k}{2})$, so $\lam_N(P_\eps) \le CN^{k/2}(2\eps)^{(N-k)/2}$. Since $\sum_i\xi(q_i) \le 1$,
\begin{equation}
\E_{a,\vec\sig}\Bigl[\int_{P_\eps} e^{aH_N(\tau)}\,\lam_N(\dd\tau)\Bigr] \le e^{Na^2/4} e^{a^2 N} C N^{k/2}(2\eps)^{(N-k)/2}.
\end{equation}
Fixing $\eps$ sufficiently small, Markov's inequality yields, for large $N$, $\PP_{a,\vec\sig}(\int_{P_\eps} e^{aH_N(\tau)}\,\lam_N(\dd\tau) \ge \frac{1}{2}e^{-cN}e^{Na^2/4}) \le e^{-(\wt c + 1)N}$.

\emph{Overlaps away from $1$ (the set $I_\eps$).} Let $\eta > 0$. Cover $\{x \in \R^k : |x_1| \ge \delta,\ \|x\|_2 \le 1 - \eps\}$ by $M \le C\eta^{-k}$ cubes $Q_j$ of side length $\eta$, choose points $x^{(j)}$ of this set in $Q_j$, and set $q := \|x^{(j)}\|_2 \in [\delta, 1 - \eps]$. Put $B_j := \{\tau \in I_\eps : x(\tau) \in Q_j\}$ (discarding slices of measure zero) and
\begin{equation}
L_j := \frac{1}{N}\log\int_{B_j} \exp\Bigl(a\wt H_N(\tau) + Na^2\sum_{i=1}^{k}\xi(q_i(\tau))\Bigr)\,\lam_N(\dd\tau).
\end{equation}
In coordinates $(x, \om)$, $\lam_N$ is $c_{N,k}(1 - \|x\|_2^2)^{(N-k-2)/2}\,\dd x \otimes \lam(\dd\om)$ with $c_{N,k} = O(N^{k/2})$. On $B_j$, $|\wt q(\tau) - q| \le C\eta$, so \eqref{eq:bessel_sph} gives $a^2\sum_i \xi(q_i(\tau)) \le a^2\kappa_\theta\xi(q) + C\eta$, while $\tau$ differs from $\tau_j(\om) := \sqrt N\sum_{l=1}^k x_l^{(j)}e_l + \sqrt{1 - q^2}\,\om$ by a vector of norm at most $C\eta\sqrt N$ (with $C$ depending on $\eps$). By \eqref{eq:lipschitz},
\begin{equation}\label{eq:slice_split_sph}
\E[L_j] \le \tfrac{1}{2}\log(1 - q^2) + a^2\kappa_\theta\,\xi(q) + G_N(a, q) + C\eta + o(1), \qquad
G_N(a, q) := \frac{1}{N}\E\Bigl[\log\int e^{a\wt H_N(\tau_j(\om))}\,\lam(\dd\om)\Bigr].
\end{equation}
The covariance of $\om \mapsto \wt H_N(\tau_j(\om))$ is $N\xi(q^2) + N\xi_q(R(\om, \om'))$, so this field has the law of $\sqrt{N\xi(q^2)}\,g_0 + \sqrt{N/d}\,Y_d$, where $d := N - k$, $\om = \sqrt{N/d}\,\wt\om$ identifies the sphere in $V^\perp$ with $\cS_d$, and $g_0 \sim \cN(0,1)$ is independent of $Y_d$ and contributes zero to $G_N$. By \eqref{eq:lipschitz}, $G_N$ is Lipschitz in $(a, q)$ on compact subsets of $[0, \infty) \times (0, 1)$ uniformly in $N$, so Lemma~\ref{lem:slice_sph} and equicontinuity yield $G_N(a, q) \le \cG_{\mathrm{sph}}(a, q) + o(1)$ uniformly for $q \in [\delta, 1 - \eps]$ and bounded $a$. Using $\frac{1}{2}\log(1 - q^2) + \frac{1}{2}(q - \log(1+q)) = -\frac{1}{2}f_{\mathrm{RS}}(q)$ and $f_{\mathrm{RS}}(q) \ge a_s^2\xi(q)$ in \eqref{eq:slice_split_sph} gives
\begin{equation}
\E[L_j] \le \frac{a^2}{4} + \tfrac{1}{2}\bigl[(2\kappa_\theta - 1)a^2\xi(q) - f_{\mathrm{RS}}(q)\bigr] + C_1\eta + o(1) \le \frac{a^2}{4} - \Del_{\mathrm{sph}}(a, \delta, \theta) + C_1\eta + o(1),
\end{equation}
since $\Del_{\mathrm{sph}}(a, \delta, \theta) > 0$ and $\xi(q) \ge \xi(\delta)$.

\emph{Concentration.} As a function of $J$, $L_j$ is $\frac{a}{\sqrt{2N}}$-Lipschitz, so \eqref{eq:gauss_conc} gives $\PP(L_j \ge \E[L_j] + t) \le e^{-Nt^2/a^2}$ for $t > 0$ (and $L_j = \E[L_j]$ if $a = 0$). Choosing $\eta$ with $C_1\eta \le \om_0$, on $\{\sig^1 \notin T_{a,c}\}$ either the integral over $P_\eps$ exceeds $\frac{1}{2}e^{-cN}e^{Na^2/4}$, or some $j$ satisfies
\begin{equation}
L_j \ge \frac{a^2}{4} - c - \frac{\log(2M)}{N} \ge \E[L_j] + \Del_{\mathrm{sph}}(a, \delta, \theta) - c - 2\om_0 \ge \E[L_j] + a\sqrt{\wt c} + 2\om_0
\end{equation}
for large $N$. If $a = 0$ the second case is impossible; if $a > 0$, a union bound over the $M$ slices and $P_\eps$ gives $e^{-(\wt c + 1)N} + M\exp(-N(\sqrt{\wt c} + 2\om_0/a)^2) \le e^{-\wt c N}$ for large $N$.
\end{proof}

\subsection{The overlap of two independent configurations}

The following elementary bounds hold in both models. We write $R_{12} := R(\sig^1, \sig^2)$ and $n!! := \prod_{0 \le j < n/2}(n - 2j)$.

\begin{lemma}[Moments and tails of the overlap under $\nu_N^{\otimes 2}$]\label{lem:density}
Let $(\Omega_N, \nu_N)$ be $(\cS_N, \lam_N)$ or $(\Sigma_N, \mu_N)$, and let $N \ge 3$.
\begin{enumerate}
\item[\textup{(i)}] Let $\delta \in (0,1]$ and $\gam \in (0, \frac{1}{2})$. If $\phi : [-\delta, \delta] \to [0, \infty)$ is measurable with $\phi(t) \le (\frac{1}{2} - \gam)t^2$, then for every integer $m \ge 0$ there is $C = C(m, \gam) < \infty$ such that
\begin{equation}\label{eq:density}
\int_{\{|R_{12}| \le \delta\}} |R_{12}|^m e^{N\phi(R_{12})}\,\nu_N^{\otimes 2}(\dd\sig^1, \dd\sig^2) \le C\,N^{-m/2}.
\end{equation}
\item[\textup{(ii)}] There is a universal $C$ with $\nu_N^{\otimes 2}(|R_{12}| > \delta) \le C\sqrt N\,e^{-\delta^2 N/2}$ for all $\delta \in (0,1]$.
\item[\textup{(iii)}] For every fixed even $n \ge 2$, $\E_{\nu_N^{\otimes 2}}[R_{12}^n] = (n-1)!!\,N^{-n/2}(1 + O(N^{-1}))$, and the odd moments of $R_{12}$ vanish.
\end{enumerate}
\end{lemma}

\begin{proof}
On $\cS_N$, $R_{12}$ has density $C_N(1 - t^2)^{(N-3)/2} \le C_N e^{-(N-3)t^2/2} \le C\sqrt N\,e^{-Nt^2/2}$ on $(-1, 1)$ (absorbing $e^{3/2}$ into $C$). This gives (ii), and (i) follows from $\sqrt N\int_{\R}|t|^m e^{-\gam Nt^2}\,\dd t = C(m,\gam)N^{-m/2}$. For even $n$, $\E[R_{12}^n] = (n-1)!!\prod_{j=0}^{n/2-1}(N + 2j)^{-1}$.

On $\Sigma_N$, $NR_{12}$ is a sum of $N$ independent uniform signs, so (ii) is Hoeffding's inequality and (iii) follows by expanding the $n$-th power. For $\lam_0 \in [0, \frac{1}{2})$ and $g \sim \cN(0,1)$, $\cosh(v) \le e^{v^2/2}$ gives
\begin{equation}
\E_{\mu_N^{\otimes 2}}\bigl[e^{N\lam_0 R_{12}^2}\bigr] = \E_g\bigl[\cosh^N(\sqrt{2\lam_0/N}\,g)\bigr] \le \E_g\bigl[e^{\lam_0 g^2}\bigr] = (1 - 2\lam_0)^{-1/2}.
\end{equation}
Since $(\sqrt N|R_{12}|)^m \le C(m,\gam)e^{\gam NR_{12}^2/2}$, (i) follows with $\lam_0 := \frac{1}{2} - \frac{\gam}{2}$.
\end{proof}

\section{The Ising Model: Free Energy at Fixed Overlap and Planting}\label{sec:is_planted}

In this section we work in the Ising model $(\Sigma_N, \mu_N)$ with an arbitrary finite mixture \eqref{eq:xi} (even and odd degrees $p \ge 2$). For $a \ge 0$ and $q \in [0,1]$, define the $1$-RSB variational derivative
\begin{equation}\label{eq:Phi_is}
\Phi_{\mathrm{Is}}(a, q) := \E_z\Bigl[\log\cosh\bigl(a^2\xi'(q) + a\sqrt{\xi'(q)}\,z\bigr)\Bigr] - \frac{a^2}{2}(1+q)\xi'(q) + \frac{a^2}{2}\xi(q),
\end{equation}
where $z \sim \cN(0,1)$, and set
\begin{equation}\label{eq:thresholds_is}
a_s := \sup\Bigl\{a > 0 : 2c_2 a^2 < 1 \text{ and } \Phi_{\mathrm{Is}}(a, q) < 0 \text{ for all } q \in (0,1]\Bigr\}, \qquad
\bet_{\mathrm{2nd}} := \inf_{r \in (0,1]} \sqrt{\frac{h_{\mathrm{bin}}(r)}{\xi(r)}},
\end{equation}
where $h_{\mathrm{bin}}(r) := \frac{1+r}{2}\log(1+r) + \frac{1-r}{2}\log(1-r)$. In the proofs, $a_s$ and $\bet_{\mathrm{2nd}}$ denote the values given by \eqref{eq:thresholds_is}: Theorem~\ref{thm:sharp} identifies $a_s$ with the free-energy threshold of Section~\ref{sec:intro}, while Lemma~\ref{lem:disc} shows $\sup_N\E[|f_N(\bet)|^2] < \infty$ for $|\bet| < \bet_{\mathrm{2nd}}$, and for $|\bet| > \bet_{\mathrm{2nd}}$ there is $r \in (0,1]$ with $|\bet|^2\xi(r) > h_{\mathrm{bin}}(r)$, so $\E[|f_N(\bet)|^2]$ grows exponentially in $N$. (Note that $h_{\mathrm{bin}}(r) = \sum_{k=1}^{\infty}\frac{r^{2k}}{2k(2k-1)}$, so $\bet_{\mathrm{2nd}} < a_s$ holds whenever $2c_2 a_s^2 < 1$, as well as for mixtures with $2c_2 a_s^2 = 1$ where $h_{\mathrm{bin}}(r)/\xi(r)$ drops below $(2c_2)^{-1}$, while any even mixture with $c_{2k} \le \frac{c_2}{k(2k-1)}$ for $k \ge 2$ has $\bet_{\mathrm{2nd}} = (2c_2)^{-1/2} = a_s$.) For $a \in (0, a_s)$ and $0 < \theta \le \delta < \frac{1}{3}$, put
\begin{equation}\label{eq:Delta_is}
\Del_0(a, \delta) := -\sup_{q \in [\delta/2, 1]} \Phi_{\mathrm{Is}}(a, q), \qquad
\Del_{\mathrm{Is}}(a, \delta, \theta) := \Del_0(a, \delta) - (\kappa_\theta - 1)\frac{a^2}{2}.
\end{equation}

\subsection{Upper bounds on the free energy and the static threshold}

\begin{lemma}[Replica-symmetric and $1$-RSB upper bounds on the free energy]\label{lem:guerra}
Let $\xi$ be any finite mixture \eqref{eq:xi}, and let $z \sim \cN(0, 1)$.
\begin{enumerate}
\item[\textup{(i)}] \textup{(Replica-symmetric bound, uniform in the external field $h$)} For every $A > 0$,
\begin{align}\label{eq:guerra_rs}
\limsup_{N \to \infty}\sup_{\substack{a \in [0, A],\, q \in [0, 1] \\ h \in \R^N}} \Biggl[
&\frac{1}{N}\E\Bigl[\log\Bigl(2^{-N}\sum_{\sig \in \Sigma_N} e^{aH_N(\sig) + \sum_{r=1}^{N} h_r \sig_r}\Bigr)\Bigr] \nonumber\\
&- \frac{1}{N}\sum_{r=1}^{N} \E_z\Bigl[\log\cosh\bigl(h_r + a\sqrt{\xi'(q)}\,z\bigr)\Bigr] \nonumber\\
&- \frac{a^2}{2}\bigl(\xi(1) - \xi(q) - (1-q)\xi'(q)\bigr)\Biggr] \le 0.
\end{align}
\item[\textup{(ii)}] \textup{($1$-RSB bound without external field)} For every $a \ge 0$, $q \in [0,1]$, and $m \in (0, 1]$,
\begin{multline}\label{eq:guerra_1rsb}
\limsup_{N \to \infty}\frac{1}{N}\E[\log Z_N(a)] \le \cP_a^{\mathrm{Is}}(q, m) \\
:= \frac{1}{m}\log\E_z\Bigl[\cosh^m\bigl(a\sqrt{\xi'(q)}\,z\bigr)\Bigr]
+ \frac{a^2}{2}\Bigl[\xi(1) - (1-m)\xi(q) - \bigl(1 - (1-m)q\bigr)\xi'(q)\Bigr].
\end{multline}
\end{enumerate}
When $\xi$ is an even mixture, both bounds hold without the $\limsup$ at every finite $N \ge 1$.
\end{lemma}

\begin{proof}
Part~\textup{(ii)} is the upper bound of the Parisi formula~\cite[Theorem~1]{Panchenko2014} evaluated at the $1$-RSB order parameter $m\ind_{[0, q)} + \ind_{[q, 1]}$ (corresponding to the overlap distribution $m\delta_0 + (1 - m)\delta_q$). When $\xi$ is even, $\xi \ge 0$ and $\xi'' \ge 0$ on $[-1, 1]$, so Guerra's interpolation~\cite{Guerra2003} gives both \eqref{eq:guerra_1rsb} and \eqref{eq:guerra_rs} at every finite $N \ge 1$.

For \textup{(i)} with a general mixture \eqref{eq:xi}, suppose for contradiction that the $\limsup$ exceeds $2\eps > 0$. Then there exist a subsequence $N_j \to \infty$ and $(a_j, q_j, h^{(j)}) \in [0, A] \times [0, 1] \times \R^{N_j}$ for which the expression in brackets in \eqref{eq:guerra_rs} is at least $\eps$; passing to a further subsequence, assume $a_j \to a \in [0, A]$ and $q_j \to q \in [0, 1]$. For $N = N_j$, let $z_1, \dots, z_N$ be i.i.d.\ $\cN(0, 1)$ and let $(H_{N, p}^{\mathrm{pert}})_{p \ge 1}$ be independent centred Gaussian fields on $\Sigma_N$ with covariance $\E[H_{N, p}^{\mathrm{pert}}(\sig)H_{N, p}^{\mathrm{pert}}(\tau)] = NR(\sig, \tau)^p$, all independent of $H_N$. Set $s_N := N^{-1/8}$ and, for $t \in [0, 1]$ and $x = (x_p)_{p \ge 1} \in [1, 2]^{\mathbb{N}}$, define
\begin{equation}
\begin{aligned}
g_{N, x}(\sig) &:= s_N\sum_{p=1}^{\infty} 2^{-p} x_p H_{N, p}^{\mathrm{pert}}(\sig), \\
H_{t, x}(\sig) &:= \sqrt{t}\,a_j H_N(\sig) + \sqrt{1-t}\,a_j\sqrt{\xi'(q_j)}\sum_{r=1}^{N} z_r\sig_r + \sum_{r=1}^{N} h_r^{(j)}\sig_r + g_{N, x}(\sig),
\end{aligned}
\end{equation}
$F_t(x) := \frac{1}{N}\log(2^{-N}\sum_{\sig \in \Sigma_N} e^{H_{t, x}(\sig)})$, and $\phi_{j, x}(t) := \E[F_t(x)]$. Let $\langle\cdot\rangle_{t, x}$ denote the Gibbs expectation associated with $H_{t, x}$. Interpolating $\sqrt{u}\,g_{N, x}$ over $u \in [0, 1]$ and using $1 - R_{12}^p \in [0, 2]$ gives $\del_u\phi \in [0, \frac{1}{2}s_N^2\sum_{p \ge 1} 4^{-p} x_p^2 \cdot 2] \sub [0, \frac{4}{3}s_N^2]$, so
\begin{equation}\label{eq:pert_fe}
\phi_{j, 0}(1) - \phi_{j, 0}(0) \le \phi_{j, x}(1) - \phi_{j, x}(0) + \frac{4}{3}N_j^{-1/4} \qquad \text{for every } x \in [1, 2]^{\mathbb{N}}.
\end{equation}
Notice that $\phi_{j, 0}(1)$ and $\phi_{j, 0}(0)$ are precisely the first two terms of the expression in brackets in \eqref{eq:guerra_rs} at $(a_j, q_j, h^{(j)})$.

Fix $t \in [0, 1]$ and $p \ge 1$, and view $f(u) := F_t(x_1, \dots, x_{p-1}, u, x_{p+1}, \dots)$ as a convex function of $u \in [\frac{1}{2}, \frac{5}{2}]$ with all other coordinates in $[1, 2]$. Because $h^{(j)}$ is deterministic, the Gaussian Poincar\'e inequality gives $\Var(f(u)) \le \frac{1}{N}(t a_j^2\xi(1) + (1 - t)a_j^2\xi'(q_j) + \frac{25}{12}s_N^2) \le C_0/N$ with $C_0 = C_0(A, \xi)$ independent of $(t, x, u, h^{(j)})$. By differentiation and Gaussian integration by parts,
\begin{equation}
f'(u) = \frac{s_N}{2^p}\Bigl\langle\frac{H_{N, p}^{\mathrm{pert}}}{N}\Bigr\rangle_{t, x}, \qquad
\E[f'(u)] = \frac{s_N^2 u}{4^p}\bigl(1 - \E[\langle R_{12}^p\rangle_{t, x}]\bigr) \in \Bigl[0, \frac{2s_N^2 u}{4^p}\Bigr],
\end{equation}
and $f''(u) = \frac{N s_N^2}{4^p}\langle(\frac{1}{N}H_{N, p}^{\mathrm{pert}} - \langle\frac{1}{N}H_{N, p}^{\mathrm{pert}}\rangle_{t, x})^2\rangle_{t, x}$. Following the convexity argument in the proof of~\cite[Theorem~3.2]{Panchenko2013}, integrating $f''$ over $u \in [1, 2]$ gives $\int_1^2 \E\bigl[\langle(\frac{1}{N}H_{N, p}^{\mathrm{pert}} - \langle\frac{1}{N}H_{N, p}^{\mathrm{pert}}\rangle)^2\rangle\bigr]\,\dd u = \frac{4^p}{N s_N^2}(\E[f'(2)] - \E[f'(1)]) \le \frac{4}{N}$. Moreover, convexity of $f$ and $\E[f]$ at step $y := N^{-1/8}$ (for $N \ge 256$) gives
\begin{equation}
\int_1^2 \E\bigl[\bigl|f'(u) - \E[f'(u)]\bigr|\bigr]\,\dd u \le \frac{4\sqrt{C_0}}{y\sqrt{N}} + \int_{2-y}^{2+y}\E[f'(u)]\,\dd u \le \frac{4\sqrt{C_0}}{N^{3/8}} + \frac{10 y s_N^2}{4^p}.
\end{equation}
Setting $\Del_{p, t}(x) := s_N^{-1}\E\bigl[\langle|\frac{1}{N}H_{N, p}^{\mathrm{pert}} - \E\bigl[\langle\frac{1}{N}H_{N, p}^{\mathrm{pert}}\rangle_{t, x}\bigr]|\rangle_{t, x}\bigr]$ and combining both bounds via Cauchy--Schwarz and $s_N = N^{-1/8}$ yields $\int_1^2 \Del_{p, t}(x)\,\dd x_p \le C_1\,2^p N^{-1/8}$ uniformly in $(t, h^{(j)})$ and the remaining coordinates of $x$. Integrating over $(t, x) \in [0, 1] \times [1, 2]^{\mathbb{N}}$ with respect to the product uniform probability measure $\dd t\,\dd x$ gives
\begin{equation}
\int_{[1, 2]^{\mathbb{N}}}\Bigl(\int_0^1 \sum_{p=1}^{\infty} 4^{-p}\Del_{p, t}(x)\,\dd t\Bigr)\dd x \le C_1\,N_j^{-1/8}.
\end{equation}
Consequently, for each $j$ there exists a deterministic $x^{(j)} \in [1, 2]^{\mathbb{N}}$ (independent of $t$) such that $\int_0^1 \sum_{p=1}^{\infty} 4^{-p}\Del_{p, t}(x^{(j)})\,\dd t \le C_1 N_j^{-1/8}$. Passing to a further subsequence, $\Del_{p, t}(x^{(j)}) \to 0$ for every $p \ge 1$ and Lebesgue-a.e.\ $t \in (0, 1)$.

For every $t \in (0, 1)$ in this full-measure set, Gaussian integration by parts in $H_{N, p}^{\mathrm{pert}}$ implies that every weak subsequential limit of the exchangeable positive-semidefinite overlap array $(R_{l, l'})_{l, l' \ge 1}$ under $\E[\langle\cdot\rangle_{t, x^{(j)}}]$ satisfies the extended Ghirlanda--Guerra identities (since $x_p^{(j)} \ge 1$). Because these limiting identities and Talagrand's positivity principle~\cite[Theorem~2.16]{Panchenko2013} are properties solely of the limiting overlap array, the deterministic external field $h^{(j)}$ plays no role in this step. Every such subsequential limit therefore obeys $R_{1, 2} \ge 0$ almost surely, whence $\lim_{j \to \infty}\E[\langle\ind_{\{R_{12} < -\eta\}}\rangle_{t, x^{(j)}}] = 0$ for every $\eta > 0$. Now Gaussian integration by parts in $H_N$ and $z$ gives
\begin{equation}
\phi_{j, x^{(j)}}'(t) = \frac{a_j^2}{2}\Bigl[\xi(1) - \xi'(q_j) - \E\bigl[\bigl\langle\xi(R_{12}) - \xi'(q_j)R_{12}\bigr\rangle_{t, x^{(j)}}\bigr]\Bigr].
\end{equation}
Because $\xi''(r) \ge 0$ on $[0, 1]$, we have $\xi(r) - \xi'(q_j)r \ge \xi(q_j) - q_j\xi'(q_j)$ on $[0, 1]$, hence $\ge \xi(q_j) - q_j\xi'(q_j) - C\eta$ on $[-\eta, 1]$. Splitting on $\{R_{12} \ge -\eta\}$ and $\{R_{12} < -\eta\}$, letting $j \to \infty$, and then sending $\eta \downarrow 0$ yields
\begin{equation}
\limsup_{j \to \infty}\phi_{j, x^{(j)}}'(t) \le \frac{a^2}{2}\bigl(\xi(1) - \xi(q) - (1-q)\xi'(q)\bigr) \qquad \text{for a.e.\ } t \in (0, 1).
\end{equation}
Since $|\phi_{j, x^{(j)}}'(t)| \le A^2(\xi(1) + \xi'(1))$, Fatou's lemma and \eqref{eq:pert_fe} give
\begin{equation}
\limsup_{j \to \infty}\bigl(\phi_{j, 0}(1) - \phi_{j, 0}(0)\bigr) \le \int_0^1 \limsup_{j \to \infty}\phi_{j, x^{(j)}}'(t)\,\dd t \le \frac{a^2}{2}\bigl(\xi(1) - \xi(q) - (1-q)\xi'(q)\bigr),
\end{equation}
contradicting the assumption that the expression in brackets in \eqref{eq:guerra_rs} is at least $\eps$.
\end{proof}

Put $\mu(a, q) := \E_z[\tanh(a^2\xi'(q) + a\sqrt{\xi'(q)}\,z)]$. We collect the properties of the $1$-RSB variational derivative $\Phi_{\mathrm{Is}}$ and the static threshold $a_s$ (cf.~\cite{AuffingerChen2015ptrf,JagannathTobasco2017,Chen2019}).

\begin{proposition}[Properties of $\Phi_{\mathrm{Is}}$ and the static threshold $a_s$]\label{prop:Phi}
Let $\xi$ be any finite mixture \eqref{eq:xi}. Then $\cP_a^{\mathrm{Is}}(q, 1) = \frac{a^2}{4}$, $\del_m \cP_a^{\mathrm{Is}}(q, m)\big|_{m=1} = \Phi_{\mathrm{Is}}(a, q)$ with $\Phi_{\mathrm{Is}}$ from \eqref{eq:Phi_is}, and:
\begin{enumerate}
\item[\textup{(i)}] \textup{(Derivatives)} For all $a > 0$ and $q \in (0,1]$, $\mu(a, q) = \E_z[\tanh^2(a^2\xi'(q) + a\sqrt{\xi'(q)}\,z)] \in (0,1)$, and
\begin{equation}\label{eq:Phi_derivs}
\del_q \Phi_{\mathrm{Is}}(a, q) = \frac{a^2}{2}\xi''(q)\bigl(\mu(a, q) - q\bigr), \qquad
\del_a \Phi_{\mathrm{Is}}(a, q) = a\Bigl[\xi'(q)\bigl(\mu(a, q) - q\bigr) + \xi(q)\Bigr].
\end{equation}
In particular, $\del_q \Phi_{\mathrm{Is}}(a, 1) < 0$ strictly, so $q = 1$ is never a local maximiser of $\Phi_{\mathrm{Is}}(a, \cdot)$ on $[0,1]$.
\item[\textup{(ii)}] \textup{(Value at $q = 1$)} For every $a > 0$,
\begin{equation}\label{eq:Phi_at_1}
\Phi_{\mathrm{Is}}(a, 1) = \frac{a^2}{4} - \log 2 + \E_z\Bigl[\log\bigl(1 + e^{-2a^2\xi'(1) - 2a\sqrt{\xi'(1)}\,z}\bigr)\Bigr] > \frac{a^2}{4} - \log 2.
\end{equation}
\item[\textup{(iii)}] \textup{(Small-$q$ expansion)} As $q \downarrow 0$, $\Phi_{\mathrm{Is}}(a, q) = \frac{a^2 c_2}{2}(2c_2 a^2 - 1)q^2 + O(q^3)$ if $c_2 > 0$, and $\Phi_{\mathrm{Is}}(a, q) = -\frac{a^2}{2}(p_{\min} - 1)c_{p_{\min}} q^{p_{\min}} + O(q^{p_{\min} + 1})$ if $c_2 = 0$, where $p_{\min} := \min\{p \ge 3 : c_p > 0\}$.
\item[\textup{(iv)}] \textup{(Threshold ordering and upper bound above $a_s$)} The threshold $a_s$ in \eqref{eq:thresholds_is} satisfies $1 \le \bet_{\mathrm{2nd}} \le a_s \le (2c_2)^{-1/2}$ and $a_s < 2\sqrt{\log 2}$. The set $\{a > 0 : 2c_2 a^2 < 1 \text{ and } \Phi_{\mathrm{Is}}(a, q) < 0\ \forall q \in (0,1]\}$ is the open interval $(0, a_s)$. For every $a > a_s$, there exist $q \in (0,1)$ and $m \in (0,1)$ with $\cP_a^{\mathrm{Is}}(q, m) < \frac{a^2}{4}$. If $2c_2 a_s^2 < 1$, then $\bet_{\mathrm{2nd}} < a_s$ strictly and $\cQ_* := \{q \in (0,1) : \Phi_{\mathrm{Is}}(a_s, q) = 0\}$ is nonempty and compact in $(0,1)$.
\end{enumerate}
\end{proposition}

\begin{proof}
Set $\gam := a\sqrt{\xi'(q)}$. Since $\E[\cosh(\gam z)] = e^{\gam^2/2}$ and $\log\cosh$ is even, tilting by $\cosh(\gam z)e^{-\gam^2/2}$ gives
\begin{equation}
\frac{\dd}{\dd m}\Bigl(\frac{1}{m}\log\E[\cosh^m(\gam z)]\Bigr)\Big|_{m=1} = -\frac{\gam^2}{2} + e^{-\gam^2/2}\E\bigl[\cosh(\gam z)\log\cosh(\gam z)\bigr] = -\frac{\gam^2}{2} + \E\bigl[\log\cosh(\gam^2 + \gam z)\bigr],
\end{equation}
yielding $\cP_a^{\mathrm{Is}}(q, 1) = \frac{a^2}{4}$ and $\del_m \cP_a^{\mathrm{Is}}(q, 1) = \Phi_{\mathrm{Is}}(a, q)$.

\emph{(i)} Since $\tanh$ is odd, $\mu(a, q) = e^{-\gam^2/2}\E[\sinh(\gam z)\tanh(\gam z)] = e^{-\gam^2/2}\E[\cosh(\gam z)\tanh^2(\gam z)] = \E[\tanh^2(\gam^2 + \gam z)] \in (0,1)$ for $a, q > 0$. Differentiating \eqref{eq:Phi_is} in $q$ and $a$ and applying Gaussian integration by parts $\E[z\tanh(\gam^2 + \gam z)] = \gam(1 - \mu(a, q))$ gives \eqref{eq:Phi_derivs}. At $q = 1$, $\xi''(1) > 0$ and $\mu(a, 1) < 1$ give $\del_q\Phi_{\mathrm{Is}}(a, 1) < 0$.

\emph{(ii)} Substituting $\log\cosh(x) = x - \log 2 + \log(1 + e^{-2x})$ at $x = a^2\xi'(1) + a\sqrt{\xi'(1)}\,z$ and $\xi(1) = \frac{1}{2}$ into \eqref{eq:Phi_is} gives \eqref{eq:Phi_at_1}.

\emph{(iii)} From $\log\cosh(x) = \frac{x^2}{2} - \frac{x^4}{12} + O(x^6)$ we get $\E[\log\cosh(\gam^2 + \gam z)] = \frac{1}{2}\gam^2 + \frac{1}{4}\gam^4 + O(\gam^6)$, hence $\Phi_{\mathrm{Is}}(a, q) = \frac{a^4}{4}\xi'(q)^2 - \frac{a^2}{2}(q\xi'(q) - \xi(q)) + O(a^6\xi'(q)^3)$, giving both expansions.

\emph{(iv)} Let $M(a) := \sup_{q \in [0,1]}\Phi_{\mathrm{Is}}(a, q) \ge \Phi_{\mathrm{Is}}(a, 0) = 0$. By compactness of $[0,1]$ and continuity of $\Phi_{\mathrm{Is}}$, $M$ is continuous on $[0,\infty)$. Whenever $M(a) > 0$, every maximiser $q_*$ lies in $(0,1)$, so \eqref{eq:Phi_derivs} gives $\mu(a, q_*) = q_*$ and $\del_a\Phi_{\mathrm{Is}}(a, q_*) = a\xi(q_*) > 0$, whence $M(a + h) \ge \Phi_{\mathrm{Is}}(a + h, q_*) = M(a) + a\xi(q_*)h + o(h) > M(a)$ for all sufficiently small $h > 0$. Consequently, for any $0 \le a_1 < a_2$ with $M(a_1) > 0$, the maximum of $M$ on $[a_1, a_2]$ cannot be attained in $[a_1, a_2)$, so $M(a_2) > M(a_1)$; since $M \ge 0$, it follows that $M$ is nondecreasing on $[0,\infty)$ and strictly increasing on $\{M > 0\}$. By \eqref{eq:Phi_at_1}, $M(2\sqrt{\log 2}) > 0$, so $a_s < 2\sqrt{\log 2}$.

From $\log\cosh(x) \le \frac{1}{2}x^2$ we obtain $\Phi_{\mathrm{Is}}(a, q) \le \frac{a^2}{2}[a^2\xi'(q)^2 - (q\xi'(q) - \xi(q))]$. By Cauchy--Schwarz, for every $q \in (0,1]$,
\begin{equation}
\xi'(q)^2 = \Bigl(\sum_{p=2}^{P}(p\sqrt{c_p}\,q^{p/2-1})(\sqrt{c_p}\,q^{p/2})\Bigr)^2
\le \Bigl(\sum_{p=2}^{P} p^2 c_p\,q^{p-2}\Bigr)\xi(q) \le \frac{P^2}{2}\xi(q) \le \frac{P^2}{2}\bigl(q\xi'(q) - \xi(q)\bigr),
\end{equation}
so $\Phi_{\mathrm{Is}}(a, q) < 0$ on $(0,1]$ for $0 < a < \frac{\sqrt 2}{P}$. Thus $S_{\mathrm{good}} := \{a > 0 : 2c_2 a^2 < 1 \text{ and } \Phi_{\mathrm{Is}}(a, q) < 0\ \forall q \in (0,1]\}$ is nonempty and $a_s > 0$. If $0 < a_1 < a_2$ with $a_2 \in S_{\mathrm{good}}$ and $\Phi_{\mathrm{Is}}(a_1, q_0) \ge 0$ for some $q_0 \in (0,1]$, then by \textup{(iii)} and \textup{(i)} $M(a_1)$ is attained at some $q_* \in (0,1)$ where $\del_a\Phi_{\mathrm{Is}}(a_1, q_*) = a_1\xi(q_*) > 0$, forcing $M(a_2) > 0$, a contradiction. Since $S_{\mathrm{good}}$ is open in $(0, \infty)$ by \textup{(iii)} and continuity of $\Phi_{\mathrm{Is}}$, $S_{\mathrm{good}} = (0, a_s)$.

For $a > a_s$, if $2c_2 a_s^2 = 1$ then $2c_2 a^2 > 1$ and \textup{(iii)} gives $M(a) > 0$. If $2c_2 a_s^2 < 1$, then \textup{(iii)} yields $\delta_0 > 0$ with $\Phi_{\mathrm{Is}}(a_s, q) < 0$ on $(0, \delta_0]$; continuity and maximality force $\cQ_* = \{q \in [\delta_0, 1] : \Phi_{\mathrm{Is}}(a_s, q) = 0\}$ to be nonempty, and $\del_q\Phi_{\mathrm{Is}}(a_s, 1) < 0$ excludes $1$, so $\cQ_* \sub (0,1)$ is compact. At any $q_* \in \cQ_*$, $\del_a\Phi_{\mathrm{Is}}(a_s, q_*) = a_s\xi(q_*) > 0$, so $M(a) > 0$ for all $a > a_s$. Whenever $M(a) > 0$, picking $q \in (0,1)$ with $\del_m \cP_a^{\mathrm{Is}}(q, 1) = \Phi_{\mathrm{Is}}(a, q) > 0$ gives $\cP_a^{\mathrm{Is}}(q, m) < \frac{a^2}{4}$ for $m < 1$ close to $1$.

On $[0, 1]$, $\xi(r) \le \frac{1}{2}r^2 \le h_{\mathrm{bin}}(r) = \sum_{j=1}^{\infty}\frac{r^{2j}}{2j(2j-1)}$, so $\bet_{\mathrm{2nd}} \ge 1$. For any $a \in (0, \bet_{\mathrm{2nd}})$, $\E[f_N(a)^2] = \E_{\mu_N^{\otimes 2}}[e^{Na^2\xi(R_{12})}] \le \E_{\mu_N^{\otimes 2}}[e^{Na^2\xi(|R_{12}|)}]$ is bounded in $N$: since $2c_2a^2 < 1$, Lemma~\ref{lem:density}\textup{(i)} bounds the contribution of $\{|R_{12}| \le \delta\}$ for small $\delta > 0$, and on $\{|R_{12}| > \delta\}$ we use $a^2\xi(r) \le \frac{a^2}{\bet_{\mathrm{2nd}}^2}h_{\mathrm{bin}}(r)$ and $\mu_N^{\otimes 2}(R_{12} = r) \le e^{-Nh_{\mathrm{bin}}(|r|)}$. Hence Paley--Zygmund and Gaussian concentration yield $\lim_N\frac{1}{N}\E[\log Z_N(a)] = \frac{a^2}{4}$; Lemma~\ref{lem:guerra}\textup{(ii)} and the preceding paragraph force $a \le a_s$, so $1 \le \bet_{\mathrm{2nd}} \le a_s$. Finally, assume $2c_2 a_s^2 < 1$ and pick $q_* \in \cQ_*$. Set $u_0 := a_s^2\xi'(q_*) > 0$, and for $u \ge 0$ put $X_u := u + \sqrt{u}\,z$, $q(u) := \E_z[\tanh(X_u)] = \E_z[\tanh^2(X_u)]$, and
\begin{equation}
J(u) := \bigl(1 + q(u)\bigr)u - 2\E_z[\log\cosh(X_u)] - h_{\mathrm{bin}}\bigl(q(u)\bigr).
\end{equation}
Then $J(0) = 0$, $q(u_0) = \mu(a_s, q_*) = q_*$, and $\Phi_{\mathrm{Is}}(a_s, q_*) = 0$ gives $J(u_0) = a_s^2\xi(q_*) - h_{\mathrm{bin}}(q_*)$. By the Nishimori tilt as in \textup{(i)}, $\frac{\dd}{\dd u}\E_z[\log\cosh(X_u)] = \frac{1 + q(u)}{2}$ and $\E[\tanh(X_u)\operatorname{sech}^2(X_u)] = \E[\tanh^2(X_u)\operatorname{sech}^2(X_u)]$, so Gaussian integration by parts yields $q'(u) = \E_z[\operatorname{sech}^4(X_u)] > 0$ and $J'(u) = (u - \operatorname{artanh}(q(u)))q'(u)$. For every $u > 0$ and $y \neq 0$,
\begin{equation}
\frac{\tanh(u + y) + \tanh(u - y)}{2} = \frac{\sinh(2u)}{\cosh(2u) + \cosh(2y)} < \frac{\sinh(2u)}{\cosh(2u) + 1} = \tanh(u).
\end{equation}
Averaging over $y = \sqrt{u}\,z$ gives $q(u) < \tanh(u)$, hence $J'(u) > 0$ for all $u > 0$. Thus $a_s^2\xi(q_*) - h_{\mathrm{bin}}(q_*) = J(u_0) > 0$, giving $\bet_{\mathrm{2nd}} \le \sqrt{h_{\mathrm{bin}}(q_*)/\xi(q_*)} < a_s$.
\end{proof}

\subsection{The free energy at fixed overlap, and planting}

For $\gam \ge 0$, define the single-site tilted log-partition function and its Legendre transform
\begin{equation}
\Lambda_\gam(\mu) := \E_z\bigl[\log\cosh(\mu + \gam z)\bigr] \quad (\mu \in \R), \qquad
\Lambda_\gam^*(m) := \sup_{\mu \in \R}\bigl\{\mu m - \Lambda_\gam(\mu)\bigr\} \quad (m \in [-1,1]),
\end{equation}
which is even and continuous on $[-1,1]$ with $\Lambda_\gam^*(\pm 1) = \log 2$ (from $\log\cosh(x) = x - \log 2 + \log(1 + e^{-2x})$ and monotone convergence as $\mu \to +\infty$).

\begin{lemma}[$\Lambda_\gam^*(m)$ is a convex function of $m^2$]\label{lem:convex}
For every $\gam \ge 0$, the function $x \mapsto \Lambda_\gam^*(\sqrt{x})$ is strictly convex on $[0,1]$.
\end{lemma}

\begin{proof}
Put $h_\gam(\mu) := \Lambda_\gam'(\mu) = \E_z[\tanh(\mu + \gam z)]$. Then $h_\gam(0) = 0$, $h_\gam'(\mu) = \E_z[\operatorname{sech}^2(\mu + \gam z)] > 0$, and $h_\gam''(\mu) = -2\E_z[\phi(\mu + \gam z)]$, where $\phi(t) := \tanh(t)\operatorname{sech}^2(t)$ is odd and strictly positive on $(0,\infty)$. If $\gam = 0$, then $h_0''(\mu) = -2\phi(\mu) < 0$ for $\mu > 0$. If $\gam > 0$, let $p_\gam(y) := (2\pi\gam^2)^{-1/2}e^{-y^2/(2\gam^2)}$. For $t, \mu > 0$ we have $(t - \mu)^2 < (t + \mu)^2$, so $p_\gam(t - \mu) > p_\gam(-t - \mu)$ and
\begin{equation}
\E_z\bigl[\phi(\mu + \gam z)\bigr] = \int_{0}^{\infty} \phi(t)\bigl[p_\gam(t - \mu) - p_\gam(-t - \mu)\bigr]\,\dd t > 0.
\end{equation}
Hence $h_\gam$ is strictly concave on $[0,\infty)$ with $h_\gam(0) = 0$, so $h_\gam(\mu) > \mu h_\gam'(\mu)$ for every $\mu > 0$. Writing $m = \sqrt{x} \in (0,1)$ and $\mu(m) := h_\gam^{-1}(m) > 0$, we have $(\Lambda_\gam^*)'(m) = \mu(m)$, $(\Lambda_\gam^*)''(m) = 1/h_\gam'(\mu(m))$, and
\begin{equation}
\frac{\dd^2}{\dd x^2}\Lambda_\gam^*(\sqrt{x}) = \frac{m\mu'(m) - \mu(m)}{4m^3} = \frac{h_\gam(\mu) - \mu h_\gam'(\mu)}{4m^3 h_\gam'(\mu)} > 0 \qquad \text{for all } x \in (0,1).
\end{equation}
Since $x \mapsto \Lambda_\gam^*(\sqrt{x})$ is continuous on $[0,1]$, it is strictly convex on $[0,1]$.
\end{proof}

Fix $0 < \theta \le \delta < \frac{1}{3}$ and $k \in \{1,2\}$. For $\vec\sig \in \Sigma_N^k$ and $s \in \{-1, +1\}^k$, define the coordinate block $\cI_s := \{r \in \{1, \dots, N\} : (\sig^1_r, \dots, \sig^k_r) = s\}$ and its empirical weight $p_s := |\cI_s|/N$ ($\sum_s p_s = 1$). For $\tau \in \Sigma_N$, let
\begin{equation}
m_s(\tau) := \frac{1}{N p_s}\sum_{r \in \cI_s} \tau_r \in [-1,1] \quad (m_s(\tau) := 0 \text{ if } p_s = 0), \qquad
\wt q(\tau) := \Bigl(\sum_{s \in \{\pm 1\}^k} p_s\,m_s(\tau)^2\Bigr)^{1/2} \in [0,1].
\end{equation}
Put $q_i(\tau) := R(\tau, \sig^i) = \sum_s p_s s_i m_s(\tau)$. In $L^2(\{\pm 1\}^k, p)$ with inner product $\langle f, g\rangle_p := \sum_s p_s f(s)g(s)$, the unit vectors $v^{(i)}(s) := s_i$ ($i = 1, \dots, k$) have Gram matrix $G_{ij} = R(\sig^i, \sig^j)$, while $\langle m(\tau), v^{(i)}\rangle_p = q_i(\tau)$ and $\|m(\tau)\|_p = \wt q(\tau)$. For $\vec\sig \in A_k$, the eigenvalues of $G$ lie in $[1 - \theta, 1 + \theta] \sub (0, \infty)$, so Bessel's inequality yields
\begin{equation}\label{eq:bessel_is}
\begin{gathered}
\wt q(\tau)^2 \ge q(\tau)^{\mathsf T} G^{-1} q(\tau) \ge (1 + \theta)^{-1}\sum_{i=1}^{k} q_i(\tau)^2, \qquad
\wt q(\tau) \ge |q_1(\tau)|, \\
\sum_{i=1}^{k}\xi\bigl(q_i(\tau)\bigr) \le \sum_{i=1}^{k}\xi\bigl(|q_i(\tau)|\bigr) \le \kappa_\theta\,\xi\bigl(\wt q(\tau)\bigr),
\end{gathered}
\end{equation}
uniformly over all block weight distributions $(p_s)$ (using $\xi(t) \le \xi(|t|)$ on $[-1, 1]$ and $\sum_i |q_i|^p \le (\sum_i q_i^2)^{p/2}$ for all $p \ge 2$).

Given a box $Q = \prod_{s \in \{\pm 1\}^k} [l_s, u_s] \sub [-1,1]^{2^k}$, define its minimum-magnitude corner $\hat m_s := \operatorname{argmin}_{m \in [l_s, u_s]} |m|$ and set $\hat q := (\sum_s p_s \hat m_s^2)^{1/2} \in [0,1]$. Define
\begin{equation}\label{eq:G_is}
\cG_{\mathrm{Is}}(a, q) := \frac{a^2}{4} - a^2\xi(q) + \Phi_{\mathrm{Is}}(a, q) \qquad (a \ge 0,\ q \in [0,1]).
\end{equation}

\begin{lemma}[Upper bound on the free energy at prescribed block magnetisations]\label{lem:box}
For every $A > 0$, there exists a sequence $\eps_N = \eps_N(A, \xi) \to 0$ (with $\eps_N \equiv 0$ when $\xi$ is an even mixture) such that for every $N \ge 1$, every $k \in \{1,2\}$, every $\vec\sig \in \Sigma_N^k$, every $a \in [0, A]$, and every box $Q = \prod_s [l_s, u_s] \sub [-1,1]^{2^k}$ of side length $\eta \in (0, 1)$ with $\Sigma_N(Q) := \{\tau \in \Sigma_N : m(\tau) \in Q\} \neq \emptyset$, setting $F_a(Q) := \log(2^{-N}\sum_{\tau \in \Sigma_N(Q)} e^{a\wt H_N(\tau)})$ where $\wt H_N \stackrel{d}{=} H_N$, we have
\begin{equation}\label{eq:box_bound}
\frac{1}{N}\E[F_a(Q)] \le \cG_{\mathrm{Is}}(a, \hat q) + \eps_N.
\end{equation}
\end{lemma}

\begin{proof}
Since each interval $[l_s, u_s] \sub [-1,1]$ has length $\eta > 0$, we have $|\hat m_s| \le 1 - \eta < 1$. Put $\gam := a\sqrt{\xi'(\hat q)}$. For each $s \in \{\pm 1\}^k$, let $\lam_s := (\Lambda_\gam')^{-1}(\hat m_s) \in \R$ (with $\lam_s = 0$ if $\hat m_s = 0$); every $\lam_s$ is finite and has the same sign as $\hat m_s$. For every $\tau \in \Sigma_N(Q)$ and every $s$ with $p_s > 0$, $m_s(\tau) \in [l_s, u_s]$ implies $\lam_s(m_s(\tau) - \hat m_s) \ge 0$, whence
\begin{equation}
2^{-N}\sum_{\tau \in \Sigma_N(Q)} e^{a\wt H_N(\tau)}
\le \exp\Bigl(-N\sum_s p_s\lam_s\hat m_s\Bigr) \cdot 2^{-N}\sum_{\tau \in \Sigma_N} \exp\Bigl(a\wt H_N(\tau) + \sum_{s}\lam_s\sum_{r \in \cI_s}\tau_r\Bigr).
\end{equation}
Applying Lemma~\ref{lem:guerra}\textup{(i)} with deterministic external field $h_r := \lam_s$ for $r \in \cI_s$ and overlap parameter $q = \hat q$ yields, with $\eps_N \to 0$ depending only on $(A, \xi)$,
\begin{equation}
\begin{aligned}
\frac{1}{N}\E[F_a(Q)] &\le -\sum_s p_s\bigl(\lam_s\hat m_s - \Lambda_\gam(\lam_s)\bigr) + \frac{a^2}{2}\bigl[\xi(1) - \xi(\hat q) - (1-\hat q)\xi'(\hat q)\bigr] + \eps_N \\
&= -\sum_s p_s\Lambda_\gam^*(\hat m_s) + \frac{a^2}{2}\bigl[\xi(1) - \xi(\hat q) - (1-\hat q)\xi'(\hat q)\bigr] + \eps_N.
\end{aligned}
\end{equation}
Since $\Lambda_\gam^*$ is even, $\Lambda_\gam^*(\hat m_s) = \Lambda_\gam^*(\sqrt{\hat m_s^2})$; Lemma~\ref{lem:convex} and Jensen's inequality therefore give $\sum_s p_s\Lambda_\gam^*(\hat m_s) \ge \Lambda_\gam^*(\hat q)$. Testing the supremum defining $\Lambda_\gam^*(\hat q)$ at $\mu = a^2\xi'(\hat q) = \gam^2$ yields $-\Lambda_\gam^*(\hat q) \le \Lambda_\gam(\gam^2) - \gam^2\hat q$, and substituting this into the display above with \eqref{eq:Phi_is} and \eqref{eq:G_is} gives \eqref{eq:box_bound}.
\end{proof}

\begin{lemma}[The planted configuration lies in $T_{a,c}$ with high probability, Ising case]\label{lem:planted_is}
In the Ising model, fix $0 < \theta \le \delta < \frac{1}{3}$ and $c > 0$, and let $\Pi \sub (0, a_s) \times [0, \infty)$ be compact such that
\begin{equation}\label{eq:planted_cond_is}
\Del_{\mathrm{Is}}(a, \delta, \theta) - c > a\sqrt{\wt c} \qquad \text{for all } (a, \wt c) \in \Pi.
\end{equation}
Then there exists $N_0$ such that for all $N \ge N_0$, $(a, \wt c) \in \Pi$, $k \in \{1,2\}$, and $\vec\sig \in A_k$,
\begin{equation}
\PP_{a,\vec\sig}\bigl(\sig^1 \notin T_{a,c}\bigr) \le e^{-\wt c N}.
\end{equation}
\end{lemma}

\begin{proof}
By compactness there is $\om_0 > 0$ such that $\Del_{\mathrm{Is}}(a, \delta, \theta) - c \ge a\sqrt{\wt c} + 4\om_0$ on $\Pi$. Constants $C, C_1$ below depend only on $\xi$ and $\Pi$. Under $\PP_{a,\vec\sig}$, completing the square shows that $H_N(\tau)$ has the law of $\wt H_N(\tau) + aN\sum_{i=1}^{k}\xi(q_i(\tau))$, where $\wt H_N \stackrel{d}{=} H_N$.

Let $\eta \in (0, \delta/2)$ and partition $[-1,1]$ into $m_0 := \lceil 2/\eta\rceil$ equal intervals of length $\eta' := 2/m_0 \le \eta$, covering $[-1,1]^{2^k}$ by $M = m_0^{2^k} \le (2/\eta + 1)^{4}$ boxes $Q_j = \prod_s [l_{j,s}, u_{j,s}]$. Retain only boxes $Q_j$ for which $B_j := \Sigma_N(Q_j) \cap \{|q_1(\tau)| > \delta\}$ is nonempty, and put
\begin{equation}
L_j := \frac{1}{N}\log\Bigl(2^{-N}\sum_{\tau \in B_j} \exp\Bigl(a\wt H_N(\tau) + Na^2\sum_{i=1}^{k}\xi(q_i(\tau))\Bigr)\Bigr).
\end{equation}
For every $\tau \in B_j$, $|m_s(\tau) - \hat m_{j,s}| \le \eta' \le \eta$ for all $s$, so $|\wt q(\tau) - \hat q_j| \le \eta$ by the triangle inequality in $L^2(\{\pm 1\}^k, p)$. Since $\wt q(\tau) \ge |q_1(\tau)| > \delta$ on $B_j$, we have $\hat q_j \in [\delta/2, 1]$. By \eqref{eq:bessel_is} and Lipschitz continuity of $\xi$ on $[0,1]$, $\sum_{i=1}^{k}\xi(q_i(\tau)) \le \kappa_\theta\xi(\hat q_j) + C\eta$ on $B_j$, whence
\begin{equation}
L_j \le a^2\kappa_\theta\xi(\hat q_j) + C_1\eta + \frac{1}{N}F_a(Q_j).
\end{equation}
Taking expectations and applying Lemma~\ref{lem:box} (with $A = a_s$), \eqref{eq:G_is}, and \eqref{eq:Delta_is} yields
\begin{equation}
\E[L_j] \le \frac{a^2}{4} + \Phi_{\mathrm{Is}}(a, \hat q_j) + (\kappa_\theta - 1)a^2\xi(\hat q_j) + C_1\eta + o(1) \le \frac{a^2}{4} - \Del_{\mathrm{Is}}(a, \delta, \theta) + C_1\eta + o(1).
\end{equation}
As a function of the i.i.d.\ standard Gaussian couplings $J$, $L_j$ is differentiable with $\|\nabla_J L_j\|_2^2 = \frac{a^2}{N}\langle\xi(R(\tau, \tau'))\rangle_{B_j} \le \frac{a^2}{2N}$, so \eqref{eq:gauss_conc} gives $\PP(L_j \ge \E[L_j] + t) \le e^{-Nt^2/a^2}$ for all $t > 0$. Fix $\eta \in (0, \delta/2)$ so that $C_1\eta \le \om_0$. On $\{\sig^1 \notin T_{a,c}\}$, some retained box $Q_j$ satisfies
\begin{equation}
L_j \ge \frac{a^2}{4} - c - \frac{\log M}{N} \ge \E[L_j] + \Del_{\mathrm{Is}}(a, \delta, \theta) - c - 2\om_0 \ge \E[L_j] + a\sqrt{\wt c} + 2\om_0
\end{equation}
for all large $N$. Since $a \in (0, a_s)$ on $\Pi$, a union bound over the at most $M$ boxes yields $\PP_{a,\vec\sig}(\sig^1 \notin T_{a,c}) \le M\exp(-N(\sqrt{\wt c} + 2\om_0/a)^2) \le e^{-\wt c N}$ for all sufficiently large $N$.
\end{proof}

\section{The Truncated Second Moment and the Zero-Free Neighbourhood}\label{sec:tube}

From here on we treat both models simultaneously, writing $(\Omega_N, \nu_N)$ for $(\cS_N, \lam_N)$ or $(\Sigma_N, \mu_N)$ and $\Del$ for $\Del_{\mathrm{sph}}$ or $\Del_{\mathrm{Is}}$. This section provides the second-moment estimate behind all later results and proves Theorem~\ref{thm:tube}\textup{(ii)}; Theorem~\ref{thm:tube}\textup{(i)} is proved in Section~\ref{sec:chaos}.

\subsection{The truncated second moment}\label{subsec:reduction}

From here on, $z = a + ib$ with $a, b \in \R$ denotes a complex inverse temperature. For such $z$ and a random set $T \sub \Omega_N$, decompose $f_N(z) = f_{\mathrm{typ}}(z) + f_{\mathrm{bad}}(z)$, where
\begin{equation}
f_{\mathrm{typ}}(z) := e^{-Nz^2/4}\int_{T} e^{zH_N(\sig)}\,\nu_N(\dd\sig), \qquad
f_{\mathrm{bad}}(z) := e^{-Nz^2/4}\int_{T^c} e^{zH_N(\sig)}\,\nu_N(\dd\sig),
\end{equation}
and, for $\delta \in (0,1)$, put
\begin{equation}\label{eq:I2}
I_2(z) := \int_{\{|R_{12}| \le \delta\}} e^{N|z|^2\xi(R_{12})}\,\nu_N^{\otimes 2}(\dd\sig^1, \dd\sig^2).
\end{equation}

\begin{lemma}[Only pairs with small overlap contribute to the truncated second moment]\label{lem:reduction}
Let $N \ge 3$, $z = a + ib$, $0 < \theta \le \delta < \frac{1}{3}$, $c_0 > 0$, $\gam \in (0, \frac{1}{2})$ and $c \ge \frac{b^2}{2} + c_0$, and let $T := T_{a,c}$ be the set \eqref{eq:Ak_T_def}. Assume that
\begin{equation}\label{eq:pl_hyp}
\PP_{a,\vec\sig}\bigl(\sig^1 \notin T\bigr) \le e^{-(b^2/2 + c_0)N} \qquad \text{for } k \in \{1,2\} \text{ and } \vec\sig \in A_k,
\end{equation}
and that
\begin{equation}\label{eq:phi_pair}
\max\Bigl\{|z|^2\xi(|t|),\ a^2\xi(|t|) + \Bigl(\frac{b^2}{2} + c_0\Bigr)\frac{t^2}{\theta^2}\Bigr\} \le \Bigl(\frac{1}{2} - \gam\Bigr)t^2 \qquad (|t| \le \delta).
\end{equation}
Then $\E[|f_{\mathrm{bad}}(z)|] \le e^{-c_0 N}$ and $\bigl|\E[|f_{\mathrm{typ}}(z)|^2] - I_2(z)\bigr| \le C e^{-c_0 N}$ with $C = C(\gam)$.
\end{lemma}

\begin{proof}
Since $|e^{zH_N(\sig) - Nz^2/4}| = e^{Nb^2/4}e^{aH_N(\sig) - Na^2/4}$, \eqref{eq:pl_hyp} with $k = 1$ gives $\E[|f_{\mathrm{bad}}(z)|] \le e^{Nb^2/4}\sup_\sig\PP_{a,\sig}(\sig \notin T) \le e^{-c_0 N}$. Next, write
\begin{equation}
\E[|f_{\mathrm{typ}}(z)|^2] = \int_{\Omega_N^2}\E\Bigl[\ind_{T}(\sig^1)\ind_{T}(\sig^2)\,e^{zH_N(\sig^1) + \ol z H_N(\sig^2) - N(z^2 + \ol z^2)/4}\Bigr]\nu_N^{\otimes 2}(\dd\sig^1, \dd\sig^2).
\end{equation}
Without the indicators the expectation equals $e^{N|z|^2\xi(R_{12})}$, and the expected modulus of the random variable inside it is $e^{Nb^2/2 + Na^2\xi(R_{12})}$. We split according to $|R_{12}|$.

\emph{1. Pairs with $|R_{12}| > \delta$.} For $\sig^1 \in T$, \eqref{eq:Ak_T_def} bounds the integral of $e^{aH_N(\sig^2)}$ over $\{|R_{12}| > \delta\}$ by $e^{-cN}e^{Na^2/4}$, so these pairs contribute at most
\begin{equation}
e^{-N(a^2 - b^2)/2}\,e^{-cN}e^{Na^2/4}\,\E[Z_N(a)] = e^{N(b^2/2 - c)} \le e^{-c_0 N}.
\end{equation}

\emph{2. Pairs with $|R_{12}| \le \theta$.} By \eqref{eq:pl_hyp} with $k = 2$ and symmetry, replacing $\ind_{T}(\sig^1)\ind_{T}(\sig^2)$ by $1$ produces an error of at most
\begin{equation}
2\,e^{Nb^2/2}\,e^{-(b^2/2 + c_0)N}\int_{\{|R_{12}| \le \delta\}} e^{Na^2\xi(|R_{12}|)}\,\nu_N^{\otimes 2}(\dd\sig^1, \dd\sig^2) \le C e^{-c_0 N}
\end{equation}
by \eqref{eq:phi_pair} and Lemma~\ref{lem:density}\textup{(i)}.

\emph{3. Pairs with $\theta < |R_{12}| \le \delta$.} Replacing the indicators by $1$ changes the expectation by at most the expected modulus $e^{Nb^2/2 + Na^2\xi(R_{12})}$. Since $1 \le e^{N(b^2/2 + c_0)(R_{12}^2/\theta^2 - 1)}$ for these pairs, the total error is at most
\begin{equation}
e^{Nb^2/2}\,e^{-(b^2/2 + c_0)N}\int_{\{|R_{12}| \le \delta\}} \exp\Bigl(N\Bigl[a^2\xi(|R_{12}|) + \Bigl(\frac{b^2}{2} + c_0\Bigr)\frac{R_{12}^2}{\theta^2}\Bigr]\Bigr)\,\nu_N^{\otimes 2}(\dd\sig^1, \dd\sig^2) \le C e^{-c_0 N},
\end{equation}
again by \eqref{eq:phi_pair} and Lemma~\ref{lem:density}\textup{(i)}.
\end{proof}

\subsection{Definition of \texorpdfstring{$\cT$}{T} and discs with bounded truncated second moment}\label{subsec:good}

We now define the explicit open zero-free neighbourhoods $\cT_{\mathrm{sph}}$ and $\cT_{\mathrm{Is}}$ of Theorem~\ref{thm:tube}, using $\Del_{\mathrm{sph}}$ and $\Del_{\mathrm{Is}}$ from \eqref{eq:Delta_sph} and \eqref{eq:Delta_is}:
\begin{equation}\label{eq:tube_sph}
\begin{split}
\cT_{\mathrm{sph}} := \Bigl\{a + ib \in \C :\ &|b|\bigl(\sqrt 2\,|a| + |b|\bigr) < 2\Del_{\mathrm{sph}}(|a|, \delta, \theta) \text{ and } \frac{a^2\xi(\delta)}{\delta^2} + \frac{b^2}{2\theta^2} < \frac{1}{2} \\
&\text{for some } 0 < \theta \le \delta < \tfrac{1}{3}\Bigr\},
\end{split}
\end{equation}
and, with $D_0 := \{\bet \in \C : |\bet| < \frac{1}{4}\}$, $\cT_{\mathrm{Is}} := D_0 \cup \cT_{\mathrm{Is},+}$, where
\begin{equation}\label{eq:tube_is}
\begin{split}
\cT_{\mathrm{Is},+} := \Bigl\{a + ib \in \C :\ &0 < |a| < a_s,\ |b|\bigl(\sqrt 2\,|a| + |b|\bigr) < 2\Del_{\mathrm{Is}}(|a|, \delta, \theta) \\
&\text{and } \frac{a^2\xi(\delta)}{\delta^2} + \frac{b^2}{2\theta^2} < \frac{1}{2} \text{ for some } 0 < \theta \le \delta < \tfrac{1}{3}\Bigr\}.
\end{split}
\end{equation}
Write $\cT$ for $\cT_{\mathrm{sph}}$ or $\cT_{\mathrm{Is}}$ and $\Phi$ for $\Phi_{\mathrm{sph}}$ or $\Phi_{\mathrm{Is}}$ according to the model. Since $\kappa_\theta \to 1$ as $\theta \downarrow 0$, $\xi(\delta)/\delta^2 \to c_2$ as $\delta \downarrow 0$, and $2c_2 a^2 < 1$ for $|a| < a_s$, in both settings $\cT$ is open, connected, symmetric about both axes, and contains $(-a_s, a_s)$. (In the spherical case $\Del_{\mathrm{sph}}(0, \delta, \theta) = \frac{1}{2}a_s^2\xi(\delta) > 0$ already covers a disc around $0$; in the Ising case $\Phi_{\mathrm{Is}}(0, q) \equiv 0$, so $D_0$ connects the two halves of $\cT_{\mathrm{Is},+}$ across $0$, using $a_s \ge 1$.) Because $c_2 \le \xi(\delta)/\delta^2 \le \frac{1}{2} \le (2\theta^2)^{-1}$ (and $2c_2|\bet|^2 \le |\bet|^2 < 1$ on $D_0$), we always have $\cT \sub D_* := \{2c_2|\bet|^2 < 1\}$.

We call a closed disc $D_2 = \ol{D(z_0, 2r)}$, $r > 0$, \emph{good} if there are $\delta \in (0, \frac{1}{3})$, $\gam \in (0, \frac{1}{2})$, $c_0 > 0$, $C < \infty$ and $N_0$ such that for every $N \ge N_0$ and $z = a + ib \in D_2$ there is a random set $T(z) \sub \Omega_N$, with $\ind_{T(z)}(\sig)$ jointly measurable in $z$, $\sig$ and the couplings, for which, with $f_{\mathrm{typ}}$, $f_{\mathrm{bad}}$, $I_2$ formed with $T(z)$ and $\delta$,
\begin{align}
&|z|^2\xi(|t|) \le (\tfrac{1}{2} - \gam)t^2 \quad (|t| \le \delta), \label{eq:good1}\\
&\sup_{\sig \in \Omega_N}\PP_{a,\sig}\bigl(\sig \notin T(z)\bigr) \le e^{-(b^2/2 + c_0)N}, \label{eq:good2}\\
&\bigl|\E[|f_{\mathrm{typ}}(z)|^2] - I_2(z)\bigr| \le Ce^{-c_0 N}. \label{eq:good3}
\end{align}
On a good disc, \eqref{eq:good2} gives $\sup_{D_2}\E[|f_{\mathrm{bad}}|] \le e^{-c_0 N}$ as in the proof of Lemma~\ref{lem:reduction}, and \eqref{eq:good1}, \eqref{eq:good3} and Lemma~\ref{lem:density}\textup{(i)} give $\sup_{D_2}\E[|f_{\mathrm{typ}}|^2] = O(1)$.

\begin{lemma}[Discs on which the truncated second moment is bounded]\label{lem:disc}
Every closed disc contained in $\{|\bet| < \bet_{\mathrm{2nd}}\}$ is good, and every $z_0 \in \cT$ is the centre of a good disc contained in $\{|\bet| < \bet_{\mathrm{2nd}}\} \cup \cT$.
\end{lemma}

\begin{proof}
\emph{Discs $D_2 \sub \{|\bet| < \bet_{\mathrm{2nd}}\}$.} Take $T(z) := \Omega_N$, so that $f_{\mathrm{typ}} = f_N$, $f_{\mathrm{bad}} = 0$ and \eqref{eq:good2} is trivial. Put $c_{\max} := \sup_{D_2}|z|^2$ and $u := c_{\max}/\bet_{\mathrm{2nd}}^2 < 1$. Since $c_2 c_{\max} < \frac{1}{2}$ (as $\bet_{\mathrm{2nd}} \le (2c_2)^{-1/2}$) and $\xi(\delta)/\delta^2$ decreases to $c_2$ as $\delta \downarrow 0$, \eqref{eq:good1} holds for some $\delta \in (0, \frac{1}{3})$ and $\gam > 0$. As $\E[|f_N(z)|^2] = \int_{\Omega_N^2} e^{N|z|^2\xi(R_{12})}\,\nu_N^{\otimes 2}(\dd\sig^1, \dd\sig^2)$, it remains to bound the contribution of $\{|R_{12}| > \delta\}$. On $\cS_N$, $c_{\max}\xi(|t|) \le uh_{\mathrm{sph}}(|t|)$ gives $(1 - t^2)^{(N-3)/2}e^{Nc_{\max}\xi(|t|)} \le (1 - t^2)^{((1-u)N - 3)/2}$, so this contribution is exponentially small. On $\Sigma_N$, $c_{\max}\xi(|r|) \le uh_{\mathrm{bin}}(|r|)$ and the binomial bound $\mu_N^{\otimes 2}(R_{12} = r) \le e^{-Nh_{\mathrm{bin}}(|r|)}$, summed over the at most $N + 1$ values of $R_{12}$, bound it by $(N+1)e^{-(1-u)Nh_{\mathrm{bin}}(\delta)}$.

\emph{Discs in $\cT$.} In the Ising model $D_0 \sub \{|\bet| < \bet_{\mathrm{2nd}}\}$, because $\bet_{\mathrm{2nd}} \ge 1$. We may therefore assume that $z_0 = a_0 + ib_0$ lies in $\cT_{\mathrm{sph}}$ or in $\cT_{\mathrm{Is},+}$, and we let $\delta, \theta$ be as in \eqref{eq:tube_sph} or \eqref{eq:tube_is} for $z_0$. Since $\frac{1}{\sqrt 2}|a_0||b_0| + \frac{1}{2}b_0^2 < \Del(|a_0|, \delta, \theta)$, there is $c > \frac{b_0^2}{2}$ with $|a_0|\sqrt c < \Del(|a_0|, \delta, \theta) - c$. By continuity there exist $r, c_0, \gam > 0$ such that every $z = a + ib \in D_2 := \ol{D(z_0, 2r)}$ lies in $\cT$, satisfies $a \neq 0$ in the Ising case, and
\begin{equation}\label{eq:choice}
\frac{b^2}{2} + c_0 \le c, \qquad |a|\sqrt{\frac{b^2}{2} + c_0} < \Del(|a|, \delta, \theta) - c, \qquad \frac{a^2\xi(\delta)}{\delta^2} + \frac{1}{\theta^2}\Bigl(\frac{b^2}{2} + c_0\Bigr) \le \frac{1}{2} - \gam.
\end{equation}
Let $T(z) := T_{a,c}$. We apply Lemma~\ref{lem:reduction}. The planted bound \eqref{eq:pl_hyp} is Lemma~\ref{lem:planted_sph} or Lemma~\ref{lem:planted_is} with $\wt c := \frac{b^2}{2} + c_0$, applied to $-H_N \stackrel{d}{=} H_N$ if $a < 0$. Since $\xi(|t|)/t^2$ is nondecreasing in $|t|$ and $\xi(\delta)/\delta^2 \le \frac{1}{2} \le \frac{1}{2\theta^2}$, the third inequality in \eqref{eq:choice} implies \eqref{eq:phi_pair}. Hence $D_2$ is good.
\end{proof}

\subsection{Comparison with the \texorpdfstring{$2$}{2}-spin component}\label{subsec:two}

\begin{proposition}[Tightness, comparison with $f_N^{(2)}$, and absence of zeros]\label{prop:limit}
Let $U \sub D_* = \{2c_2|\bet|^2 < 1\}$ be open and connected with $0 \in U$, and suppose that every point of $U$ is the centre of a good disc. Then $(f_N)$ is tight in the space of holomorphic functions on $U$ with the topology of locally uniform convergence, $f_N - f_N^{(2)} \to 0$ in probability in this space, every subsequential limit in law of $(f_N)$ is almost surely zero-free on $U$, and $\PP(Z_N \text{ has no zeros in } K) \to 1$ for every compact $K \sub U$.
\end{proposition}

\begin{proof}
Let $D_2 = \ol{D(z_0, 2r)}$ be good and $D := D(z_0, r)$. For $\bet \in D$, applying the submean inequality to the entire function $f_N$ on $D(\bet, r) \sub D_2$, splitting $|f_N| \le |f_{\mathrm{typ}}| + |f_{\mathrm{bad}}|$, applying Cauchy--Schwarz on $D(\bet, r)$, and enlarging the domain of integration to $D_2$ gives (after taking $\sup_D$, $\E$, and Jensen's inequality)
\begin{equation}\label{eq:tight}
\E\Bigl[\sup_{\bet \in D}|f_N(\bet)|\Bigr] \le \Bigl(\frac{1}{\pi r^2}\int_{D_2}\E[|f_{\mathrm{typ}}|^2]\,\dd A\Bigr)^{1/2} + \frac{1}{\pi r^2}\int_{D_2}\E[|f_{\mathrm{bad}}|]\,\dd A = O(1).
\end{equation}
Every compact subset of $U$ is covered by finitely many such discs $D$, so $(f_N)$ is tight by Montel's theorem. For the $2$-spin component \eqref{eq:f2}, $\E[|f_N^{(2)}(\bet)|^2] = \int_{\Omega_N^2} e^{Nc_2|\bet|^2 R_{12}^2}\,\nu_N^{\otimes 2}(\dd\sig^1, \dd\sig^2)$ is bounded on compact subsets of $D_*$ by Lemma~\ref{lem:density}\textup{(i)} with $\delta = 1$, so $(f_N^{(2)})$ is tight on $D_*$.

For $|\bet|^2 \le \frac{1}{2}$, independence of $H_N^{(2)}$ and $H_N - H_N^{(2)}$ gives $\E[f_N(\bet) \mid H_N^{(2)}] = f_N^{(2)}(\bet)$ and
\begin{equation}
\E\bigl[\bigl|f_N(\bet) - f_N^{(2)}(\bet)\bigr|^2\bigr] = \int_{\Omega_N^2}\bigl(e^{N|\bet|^2\xi(R_{12})} - e^{N|\bet|^2 c_2 R_{12}^2}\bigr)\,\nu_N^{\otimes 2}(\dd\sig^1, \dd\sig^2).
\end{equation}
Both exponents are at most $\frac{1}{4}NR_{12}^2$ in modulus and differ by at most $\frac{1}{4}N|R_{12}|^3$. By $|e^x - e^y| \le |x - y|e^{\max(x,y)}$ and Lemma~\ref{lem:density}\textup{(i)} with $\delta = 1$, $m = 3$ and $\phi(t) = \frac{1}{4}t^2$, the right-hand side is $O(N^{-1/2})$. Since $U$ is connected and contains $0$, the identity theorem shows that every subsequential limit in law of $f_N - f_N^{(2)}$ vanishes on $U$, which proves the second claim.

It remains to discuss zeros. If $c_2 = 0$, then $f_N^{(2)} \equiv 1$ and $f_N \to 1$ in probability, so both remaining claims are immediate. Let $c_2 > 0$. For the pure $2$-spin model with covariance $Nc_2R^2$, we have $h_{\mathrm{sph}}(r) > \frac{1}{2}r^2$ and $h_{\mathrm{bin}}(r) > \frac{1}{2}r^2$ for $r \in (0,1)$, so its second-moment threshold is $(2c_2)^{-1/2}$ in both spaces. By~\cite[Theorem~1.2]{BencsHuang2025} (and also~\cite[Proposition~1.2]{KlimovskyNguyen} on $\cS_N$), for every $R < (2c_2)^{-1/2}$ the function $f_N^{(2)}$ has no zeros in $\{|\bet| \le R\}$ with probability tending to one. Let $f_\infty$ be a subsequential limit in law of $f_N^{(2)}$ on $D_*$. By Hurwitz's theorem, for every open disc $V$ with $\ol V \sub D_*$, having a zero in $V$ without vanishing identically is an open condition. By the Portmanteau theorem and $f_\infty(0) = 1$, $f_\infty$ has no zeros in $V$ almost surely, and a countable exhaustion of $D_*$ by such discs shows that $f_\infty$ is almost surely zero-free on $D_*$. Given a compact $K \sub U$, choose a subsequence along which $\PP(Z_N \text{ has a zero in } K)$ converges to its limit superior and, along a further subsequence, $f_N^{(2)} \Rightarrow f_\infty$ on $D_*$. Then $f_N \Rightarrow f_\infty$ on $U$ along this subsequence. Since having a zero in $K$ is a closed condition, the Portmanteau theorem gives $\limsup\PP(Z_N \text{ has a zero in } K) \le \PP(f_\infty \text{ has a zero in } K) = 0$.
\end{proof}

\begin{proof}[Proof of Theorem~\ref{thm:tube}\textup{(ii)}]
By Lemma~\ref{lem:disc}, Proposition~\ref{prop:limit} applies to $U := \{|\bet| < \bet_{\mathrm{2nd}}\} \cup \cT$, which is contained in $D_*$ since $\bet_{\mathrm{2nd}} \le (2c_2)^{-1/2}$.
\end{proof}

For both models and every $a \in [0, a_s)$, we deduce that
\begin{equation}\label{eq:fe_real}
\frac{1}{N}\log Z_N(a) \longrightarrow \frac{a^2}{4} \qquad \text{almost surely.}
\end{equation}
Indeed, $f_N(a) > 0$, and by Proposition~\ref{prop:limit} every subsequential limit in law of $f_N(a)$ is almost surely strictly positive and finite, so $(\log f_N(a))$ is tight and $\frac{1}{N}\log f_N(a) \to 0$ in probability. Since $\frac{1}{N}\log Z_N(a)$ is $\frac{a}{\sqrt{2N}}$-Lipschitz in $J$, Gaussian concentration implies $\frac{1}{N}\E[\log Z_N(a)] \to \frac{a^2}{4}$, and Gaussian concentration with Borel--Cantelli yields \eqref{eq:fe_real}.

\section{The Zero-Free Cones at \texorpdfstring{$\pm a_s$}{the Static Threshold}}\label{sec:cone}

In this section we prove the convergence and zero-freeness in probability of Theorem~\ref{thm:cone}; the sharper statement for $c_2 = 0$ is proved in Section~\ref{sec:chaos}. Assume $2c_2 a_s^2 < 1$, which excludes the pure $2$-spin model and ensures $c_p > 0$ for some $p \ge 3$. Fix $\delta \in (0, \min\{\frac{1}{3}, q_*\})$ so that
\begin{equation}
\gam_0 := \tfrac{1}{2} - a_s^2\,\xi(\delta)/\delta^2 > 0.
\end{equation}
Constants $C, C_1, C_2, C_3$ below depend only on $\xi$ and $\delta$ unless stated otherwise.

Under planting at $\sig^1, \sig^2$, the Hamiltonian acquires the drift $Na(\xi(R(\tau,\sig^1)) + \xi(R(\tau,\sig^2)))$. The next lemma bounds this drift by that of a single planted replica at overlap $\wt q$, up to an additive error $O(N\rho^2)$, $\rho = R(\sig^1,\sig^2)$, which improves on the factor $\kappa_\theta$ in \eqref{eq:bessel_sph} and \eqref{eq:bessel_is}.

\begin{lemma}[Comparing two planted configurations with one]\label{lem:drift}
Assume $c_p > 0$ for some $p \ge 3$. Let $\sig^1, \sig^2 \in \Omega_N$ with $\rho := R(\sig^1, \sig^2)$ satisfying $|\rho| \le \delta$. For $\tau \in \Omega_N$, put $q_i := R(\tau, \sig^i)$, and let $\wt q$ be the norm of the orthogonal projection of $\tau/\sqrt N$ onto $\operatorname{span}\{\sig^1, \sig^2\}$ (spherical case) or $\wt q := (\sum_s p_s m_s(\tau)^2)^{1/2}$ (Ising case). If $\wt q \ge \delta$, then $\xi(|q_1|) + \xi(|q_2|) \le \xi(\wt q) + C\rho^2$.
\end{lemma}

\begin{proof}
Let $m \le M$ be the ordered values of $|q_1|, |q_2|$. In both settings (in $\R^N$ for $\cS_N$, and in $L^2(\{\pm 1\}^2, p)$ for $\Sigma_N$ by \eqref{eq:bessel_is}), we have $M \le \wt q \le 1$ and $(1 - \rho^2)\wt q^2 \ge q_1^2 + q_2^2 - 2\rho q_1 q_2$, whence
\begin{equation}
q_1^2 + q_2^2 \le \wt q^2 + 2|\rho|\wt q m.
\end{equation}
If $m \ge 4|\rho|\wt q$, then $M^2 = q_1^2 + q_2^2 - m^2 \le \wt q^2 - \frac{1}{2}m^2$, so $M \le \wt q(1 - \frac{m^2}{4\wt q^2})$. If $m < 4|\rho|\wt q$, then $\frac{m^2}{4\wt q^2} \le 4\rho^2$. For every $p \ge 3$, since $(1 - u)^{p-2} \le 1 - u$ for $u \in [0,1]$ and $\wt q^{p-4} \ge \wt q^{p-2}$, both cases yield $M^{p-2} \le \wt q^{p-2}(1 - \frac{1}{4}m^2) + 4\rho^2$, whose right-hand side is nonnegative since $m \le \wt q \le 1$. Multiplying this nonnegative bound by $q_1^2 + q_2^2 \le \wt q^2 + 2|\rho|\wt q m \le 3$ (and dropping the nonpositive term $-\frac{1}{2}|\rho|\wt q^{p-1}m^3$) gives
\begin{equation}
|q_1|^p + |q_2|^p \le M^{p-2}(q_1^2 + q_2^2) \le \wt q^p - \tfrac{1}{4}\wt q^p m^2 + 2|\rho|m + 12\rho^2 \qquad (p \ge 3),
\end{equation}
while $q_1^2 + q_2^2 \le \wt q^2 + 2|\rho|m$. Multiplying by $c_p$ and summing, with $\sum c_p = \frac{1}{2}$ and $B := \frac{1}{4}\sum_{p \ge 3} c_p\delta^p > 0$, the coercive term $-Bm^2$ from the $p \ge 3$ degrees absorbs the linear perturbation $|\rho|m$ upon completing the square:
\begin{equation}
\xi(|q_1|) + \xi(|q_2|) \le \xi(\wt q) + |\rho|m + 6\rho^2 - Bm^2 \le \xi(\wt q) + \Bigl(6 + \frac{1}{4B}\Bigr)\rho^2. \qedhere
\end{equation}
\end{proof}

For $z = a + ib \in \cC_s$ with $a > 0$, set
\begin{equation}\label{eq:cone_params}
\zeta := a_s - a, \qquad c := \zeta^2, \qquad \theta := 2\gam_0^{-1/2}\zeta,
\end{equation}
and let $T(z) := T_{a,c}$ be defined by \eqref{eq:Ak_T_def} with this $c$ and the fixed $\delta$. We take $\eps_0$ so small that $\theta \le \delta$.

\subsection{Planting close to \texorpdfstring{$a_s$}{a\_s}, spherical case}

In the spherical model, for $q \in [\delta, 1)$ and $k \in \{1,2\}$, let $X_q(\om) := \wt H_N(\sqrt N\,q e_1 + \sqrt{1 - q^2}\,\om)$ on $\{\om \in \R^{N-k} : \|\om\|_2 = \sqrt N\}$ (having the same law as $\wt H_N(\tau_j(\om))$ in Lemma~\ref{lem:planted_sph} for any $x^{(j)}$ of norm $q$), a centred Gaussian field with covariance $N\xi(q^2 + (1-q^2)R(\om, \om'))$. Set $F_a := \log\int e^{aX_q(\om)}\,\lam(\dd\om)$ and $G_N^{(k)}(a, q) := \frac{1}{N}\E[F_a]$, which satisfies $G_N^{(k)}(a, q) \le \cG_{\mathrm{sph}}(a, q) + o(1)$ uniformly in $k \in \{1,2\}$ and on compact subsets of $[0, \infty) \times [\delta, 1)$.

\begin{lemma}[Exponential moments of the log-partition function at fixed overlap, spherical case]\label{lem:variance_sph}
Let $I_0 \sub [\delta, 1)$ be compact and $\nu > 0$. There exist $\eta_0, l_0 > 0$ such that for all sufficiently large $N$, all $k \in \{1,2\}$, all $a \in [a_s - l_0, a_s]$ and $q \in I_0$ with $G_N^{(k)}(a, q) \ge \cG_{\mathrm{sph}}(a, q) - \eta_0$, and all $l \in (0, l_0]$,
\begin{equation}
\frac{1}{N}\log\E[e^{lF_a}] \le l\,G_N^{(k)}(a, q) + \tfrac{1}{2}l^2 a^2\bigl(\xi(q) + \nu\bigr).
\end{equation}
\end{lemma}

\begin{proof}
For $l \in (0,1)$, set $g_l(a) := \frac{1}{Nl}\log\E[e^{lF_a}]$ and $r_l(a) := \E[\langle\xi(q^2 + (1-q^2)R(\om,\om'))\rangle e^{lF_a}]/\E[e^{lF_a}]$, where $\langle\cdot\rangle$ averages two replicas from the Gibbs measure of $aX_q$. Gaussian integration by parts yields $g_l'(a) = a(\frac{1}{2} - (1-l)r_l(a))$, while $\del_a\cG_{\mathrm{sph}}(a, q) = a(\frac{1}{2} - \xi(q))$. Since $F_a$ has squared gradient norm $Na^2\langle\xi(q^2 + (1-q^2)R(\om,\om'))\rangle \le \frac{1}{2}Na^2$ in the disorder $J$, the Gaussian logarithmic Sobolev inequality gives
\begin{equation}\label{eq:lsi_sph}
\del_l g_l(a) = \frac{1}{Nl^2}\,\frac{\E[lF_a e^{lF_a}] - \E[e^{lF_a}]\log\E[e^{lF_a}]}{\E[e^{lF_a}]} \le \tfrac{1}{2}a^2 r_l(a) \le \tfrac{1}{4}a^2.
\end{equation}
Hence $G_N^{(k)}(a, q) \le g_l(a) \le G_N^{(k)}(a, q) + \frac{la^2}{4}$. Since $g_l$ is convex in $a$, requiring $l_0 \le \frac{a_s}{2}$ gives, for $h \in (0, \frac{a_s}{2})$,
\begin{equation}
g_l'(a) \ge \frac{g_l(a) - g_l(a - h)}{h} \ge \del_a\cG_{\mathrm{sph}}(a, q) - Ch - \frac{\eta_0 + Cl + o(1)}{h}.
\end{equation}
Choosing first $h$, then $\eta_0$ and $l_0$ small, yields $r_l(a) \le \xi(q) + \nu$ for all $l \in (0, l_0]$ and large $N$ (uniformly in $k \in \{1,2\}$). Inserting this into \eqref{eq:lsi_sph} and integrating over $l$ completes the proof.
\end{proof}

\begin{lemma}[The planted configuration for $a$ close to $a_s$, spherical case]\label{lem:planted_sharp_sph}
In the spherical model, if $\eps_0$ is small enough, then for every compact $K' \sub \cC_s \cap \{\re z > 0\}$ there exist $\gam > 0$ and $N_0$ such that for all $N \ge N_0$, $z = a + ib \in K'$, $k \in \{1,2\}$, and $\vec\sig \in \cS_N^k$ with $|R(\sig^1, \sig^2)| \le \theta$ if $k = 2$,
\begin{equation}
\PP_{a,\vec\sig}\bigl(\sig^1 \notin T(z)\bigr) \le e^{-(b^2/2 + \gam)N}.
\end{equation}
\end{lemma}

\begin{proof}
In the notation of Lemma~\ref{lem:planted_sph}, fix $\eps > 0$ so small that the region $\{\wt q > 1 - \eps\}$ contributes probability at most $e^{-N}$, and note that outside an event of probability at most $e^{-N}$ we have $\sup_{\|\tau\|_2 \le \sqrt N}\|\nabla\wt H_N(\tau)\|_2 \le C\sqrt N$ by \eqref{eq:lipschitz}. Covering $I_\eps$ by slices $B_j \sub I_\eps$ (on which $\wt q(\tau) \ge |x_1(\tau)| > \delta$, so Lemma~\ref{lem:drift} applies) with $q \in I_0 := [\delta, 1 - \eps]$, with $w(q) := \frac{1}{2}(f_{\mathrm{RS}}(q) - a^2\xi(q))$ the event $\sig^1 \notin T(z)$ implies (outside probability $2e^{-N}$) that for some $j$,
\begin{equation}\label{eq:excess_sph}
\tfrac{1}{N}F_a \ge \cG_{\mathrm{sph}}(a, q) + w(q) - C_1 \zeta^2 - C\eta - o(1),
\end{equation}
where $C_1$ is independent of $K'$ and $\eta$ (and $C$ depends on $\eps$, which is already fixed). Choose $\eta$ depending on $K'$ so small that $C\eta \le \zeta^2$ on $K'$. Set $v := \xi(q_*)$ and fix $\nu \in (0, \frac{v}{2})$ with $v - 2\nu > s^2$, and let $\eta_0, l_0 > 0$ be as in Lemma~\ref{lem:variance_sph} for $I_0$ and $\nu$ (independent of $\eps_0$ and $K'$). We bound \eqref{eq:excess_sph} for one slice in three cases (recall $b^2 < s^2 \zeta^2$ and $\zeta < \eps_0$):
\begin{itemize}
\item \emph{$\xi(q) \le v - \nu$.} Then $q$ lies in a compact subset of $[\delta, q_*)$ (since $\xi$ is strictly increasing and $q_* = \min\cQ_*$), where $f_{\mathrm{RS}} - a_s^2\xi \ge c_0 > 0$, so Gaussian concentration gives probability at most $e^{-c'N}$ for small $\eps_0$.
\item \emph{$\xi(q) > v - \nu$ and $G_N^{(k)}(a, q) < \cG_{\mathrm{sph}}(a, q) - \eta_0$.} Here $w(q) \ge 0$, so for $\eps_0$ chosen small enough that $(C_1 + 1)\eps_0^2 \le \frac{\eta_0}{2}$, Gaussian concentration again gives probability at most $e^{-c'N}$.
\item \emph{$\xi(q) > v - \nu$ and $G_N^{(k)}(a, q) \ge \cG_{\mathrm{sph}}(a, q) - \eta_0$.} By \eqref{eq:thresholds_sph}, $w(q) \ge \frac{1}{2}(a_s^2 - a^2)\xi(q) \ge a_s \zeta\,\xi(q) - \frac{1}{2}\zeta^2$, so \eqref{eq:excess_sph} implies $\frac{1}{N}F_a \ge \cG_{\mathrm{sph}}(a, q) + x - o(1)$ with $x := a_s \zeta\,\xi(q) - C_2 \zeta^2 > 0$. Applying Markov's inequality to $e^{lF_a}$ with $l := \frac{x}{a^2(\xi(q) + \nu)} \le l_0$ (for small $\eps_0$) and using Lemma~\ref{lem:variance_sph} yields probability at most $\exp(-N\frac{x^2}{2a^2(\xi(q)+\nu)} + o(N))$, where
\begin{equation}
\frac{x^2}{2a^2(\xi(q) + \nu)} \ge \frac{\zeta^2}{2}\,\frac{\xi(q)^2}{\xi(q) + \nu} - C_3 \zeta^3 \ge \frac{\zeta^2}{2}\bigl(v - 2\nu - 2C_3 \zeta\bigr).
\end{equation}
\end{itemize}
Fixing $\eps_0$ (independent of $K'$) so small that $v - 2\nu - 2C_3\eps_0 > s^2$, $(C_1 + 1)\eps_0^2 \le \frac{\eta_0}{2}$, $\eps_0 \le l_0$, $x > 0$ and $l \le l_0$ in the third case, and $s^2\eps_0^2 < \min\{c', 1\}$ (so that $\frac{b^2}{2} + \gam < \frac{1}{2} + \gam < 1$ for sufficiently small $\gam > 0$, making the two $e^{-N}$ exceptional events negligible), and summing over the finitely many slices yields the claim.
\end{proof}

\subsection{Planting close to \texorpdfstring{$a_s$}{a\_s}, Ising case}

In the Ising model, fix $\nu \in (0, \frac{1}{8})$. Since $\mu(a_s, q) = q$ for every $q \in \cQ_*$ by \eqref{eq:Phi_derivs}, continuity gives $\delta' > 0$ such that on $U_{\delta'} := \{q \in [\delta/2, 1] : \operatorname{dist}(q, \cQ_*) \le \delta'\}$,
\begin{equation}\label{eq:Udelta_props}
\xi(q) \ge (1 - \nu)\,\xi(q_*) \qquad\text{and}\qquad \bigl|\xi'(q)\bigl(\mu(a_s, q) - q\bigr)\bigr| \le \nu\,\xi(q).
\end{equation}
For a box $Q \sub [-1,1]^{2^k}$ ($k \in \{1,2\}$) of side length $\eta \in (0,1)$ with $\Sigma_N(Q) \neq \emptyset$, recall $F_a(Q)$ from Lemma~\ref{lem:box} and put $G_N(a; Q) := \frac{1}{N}\E[F_a(Q)]$.

\begin{lemma}[Exponential moments of the log-partition function at fixed overlap, Ising case]\label{lem:variance_is}
There exist $\eta_0, l_0 > 0$ (depending only on $\xi, \delta, \nu, \delta'$) such that for all sufficiently large $N$, all $k \in \{1,2\}$, all $\vec\sig \in \Sigma_N^k$, all $a \in [a_s - l_0, a_s]$, all boxes $Q \sub [-1,1]^{2^k}$ of side length $\eta \in (0,1)$ with $\Sigma_N(Q) \neq \emptyset$, $\hat q \in U_{\delta'}$, and $G_N(a; Q) \ge \cG_{\mathrm{Is}}(a, \hat q) - \eta_0$, and all $l \in (0, l_0]$,
\begin{equation}
\frac{1}{N}\log\E[e^{lF_a(Q)}] \le l\,G_N(a; Q) + \tfrac{1}{2}l^2 a^2(1 + 3\nu)\,\xi(\hat q).
\end{equation}
\end{lemma}

\begin{proof}
For $l \in (0,1)$, put $g_l(a) := \frac{1}{Nl}\log\E[e^{lF_a(Q)}]$ and $r_l(a) := \E[\langle\xi(R(\tau,\tau'))\rangle_Q e^{lF_a(Q)}]/\E[e^{lF_a(Q)}]$. Note that $a^2\langle\xi(R(\tau,\tau'))\rangle_Q = \frac{1}{N}\|\nabla_J F_a(Q)\|_2^2 \in [0, \frac{a^2}{2}]$ holds for every mixture \eqref{eq:xi} by positive semidefiniteness of the covariance kernel. As in Lemma~\ref{lem:variance_sph}, Gaussian integration by parts gives $g_l'(a) = a(\frac{1}{2} - (1-l)r_l(a))$ and the Gaussian logarithmic Sobolev inequality gives $\del_l g_l(a) \le \frac{1}{2}a^2 r_l(a) \le \frac{1}{4}a^2$, whence $G_N(a; Q) \le g_l(a) \le G_N(a; Q) + \frac{la^2}{4}$. By \eqref{eq:G_is} and \eqref{eq:Phi_derivs}, $\del_a\cG_{\mathrm{Is}}(a, q) = a[\frac{1}{2} - \xi(q) + \xi'(q)(\mu(a, q) - q)]$. By \eqref{eq:Udelta_props} and uniform continuity of $\mu$, taking $l_0 \le \frac{a_s}{2}$ small ensures $\del_a\cG_{\mathrm{Is}}(a, \hat q) \ge a(\frac{1}{2} - (1 + \frac{3}{2}\nu)\xi(\hat q))$ for $a \in [a_s - l_0, a_s]$ and $\hat q \in U_{\delta'}$. Since $g_l$ is convex in $a$ and Lemma~\ref{lem:box} gives $G_N(a - h; Q) \le \cG_{\mathrm{Is}}(a - h, \hat q) + o(1)$ uniformly as $N \to \infty$, for $h \in (0, \frac{a_s}{2})$,
\begin{equation}
g_l'(a) \ge \frac{g_l(a) - g_l(a - h)}{h} \ge \del_a\cG_{\mathrm{Is}}(a, \hat q) - Ch - \frac{\eta_0 + Cl + o(1)}{h}.
\end{equation}
Choosing first $h$, then $\eta_0$ and $l_0$ small, gives $r_l(a) \le (1 + 3\nu)\xi(\hat q)$ for all $l \in (0, l_0]$ and sufficiently large $N$. Integrating $\del_l g_l(a) \le \frac{1}{2}a^2(1 + 3\nu)\xi(\hat q)$ over $l$ finishes the proof.
\end{proof}

\begin{lemma}[The planted configuration for $a$ close to $a_s$, Ising case]\label{lem:planted_sharp_is}
In the Ising model, if $\eps_0$ is small enough, then for every compact $K' \sub \cC_s \cap \{\re z > 0\}$ there exist $\gam > 0$ and $N_0$ such that for all $N \ge N_0$, $z = a + ib \in K'$, $k \in \{1,2\}$, and $\vec\sig \in \Sigma_N^k$ with $|R(\sig^1, \sig^2)| \le \theta$ if $k = 2$,
\begin{equation}
\PP_{a,\vec\sig}\bigl(\sig^1 \notin T(z)\bigr) \le e^{-(b^2/2 + \gam)N}.
\end{equation}
\end{lemma}

\begin{proof}
Fix $\nu \in (0, \frac{1}{8})$ with $\frac{(1 - \nu)^3}{1 + 3\nu}\xi(q_*) > s^2$, and let $\delta', U_{\delta'}, \eta_0, l_0$ be as in \eqref{eq:Udelta_props} and Lemma~\ref{lem:variance_is} (independent of $\eps_0$ and $K'$). Cover $[-1,1]^{2^k}$ by $M \le (2/\eta + 1)^4$ boxes $Q_j$ of equal side length $\eta' := 2/\lceil 2/\eta\rceil \le \eta \in (0, \delta/2)$ as in Lemma~\ref{lem:planted_is}, choosing $\eta$ (depending on $K'$) so small that $C\eta \le \zeta^2$ on $K'$. By Lemma~\ref{lem:drift}, with $w(a, q) := -\Phi_{\mathrm{Is}}(a, q)$ and $\frac{a^2}{4} = a^2\xi(\hat q_j) + \cG_{\mathrm{Is}}(a, \hat q_j) + w(a, \hat q_j)$, the event $\sig^1 \notin T(z)$ implies (for large $N$ with $\frac{\log M}{N} \le \zeta^2$) that for some retained box $Q_j$,
\begin{equation}\label{eq:excess_is}
\frac{1}{N}F_a(Q_j) \ge \cG_{\mathrm{Is}}(a, \hat q_j) + w(a, \hat q_j) - C_1 \zeta^2,
\end{equation}
where $C_1$ is independent of $K'$ and $\eta$. We bound \eqref{eq:excess_is} in three cases:
\begin{itemize}
\item \emph{$\hat q_j \notin U_{\delta'}$.} On $[\delta/2, 1] \setminus U_{\delta'}$, $w(a_s, q) \ge c_0 > 0$, so $w(a, \hat q_j) \ge \frac{c_0}{2}$ for small $\eps_0$. Lemma~\ref{lem:box} and Gaussian concentration give probability at most $e^{-c'N}$.
\item \emph{$\hat q_j \in U_{\delta'}$ and $G_N(a; Q_j) < \cG_{\mathrm{Is}}(a, \hat q_j) - \eta_0$.} Since $w(a, \hat q_j) \ge 0$, for $\eps_0$ chosen small enough that $C_1\eps_0^2 \le \frac{\eta_0}{2}$, Gaussian concentration again gives probability at most $e^{-c'N}$.
\item \emph{$\hat q_j \in U_{\delta'}$ and $G_N(a; Q_j) \ge \cG_{\mathrm{Is}}(a, \hat q_j) - \eta_0$.} By \eqref{eq:Phi_derivs} and \eqref{eq:Udelta_props}, $\del_a\Phi_{\mathrm{Is}}(a_s, \hat q_j) \ge (1 - \nu)a_s\xi(\hat q_j)$, so Taylor expansion at $a_s$ gives $w(a, \hat q_j) \ge (1 - \nu)a_s \zeta\,\xi(\hat q_j) - C\zeta^2$. Thus \eqref{eq:excess_is} implies $\frac{1}{N}F_a(Q_j) \ge \cG_{\mathrm{Is}}(a, \hat q_j) + x$ with $x := (1 - \nu)a_s \zeta\,\xi(\hat q_j) - C_2 \zeta^2 > 0$. Applying Markov's inequality to $e^{lF_a(Q_j)}$ with $l := \frac{x}{a^2(1 + 3\nu)\xi(\hat q_j)} \le l_0$ (for small $\eps_0$) and using Lemmas~\ref{lem:variance_is} and~\ref{lem:box} gives probability at most $\exp(-N\frac{x^2}{2a^2(1 + 3\nu)\xi(\hat q_j)} + o(N))$, where
\begin{equation}
\frac{x^2}{2a^2(1 + 3\nu)\xi(\hat q_j)} \ge \frac{\zeta^2}{2}\,\frac{(1 - \nu)^2}{1 + 3\nu}\,\xi(\hat q_j) - C_3 \zeta^3 \ge \frac{\zeta^2}{2}\Bigl(\frac{(1 - \nu)^3}{1 + 3\nu}\xi(q_*) - 2C_3\eps_0\Bigr).
\end{equation}
\end{itemize}
Taking $\eps_0$ (independent of $K'$) small enough that the parenthetical factor above exceeds $s^2$, $C_1\eps_0^2 \le \frac{\eta_0}{2}$, $\eps_0 \le l_0$, $x > 0$ and $l \le l_0$ in the third case, and $s^2\eps_0^2 < c'$, and summing over the at most $M$ boxes, completes the proof.
\end{proof}

\subsection{Proof of Theorem~\ref{thm:cone}}\label{subsec:proof_cone}

\begin{proof}[Proof of Theorem~\ref{thm:cone}, convergence and zero-freeness in probability]
Every $z = a + ib \in \cC_s$ satisfies $|z| \le |a| + |b| < a_s$ (as $s < \sqrt{\xi(q_*)} < \frac{1}{\sqrt 2} < 1$), so $\cD_s \sub D_*$; moreover, $\cD_s$ is open and connected and contains $0$. By Proposition~\ref{prop:limit} and Lemma~\ref{lem:disc}, it remains to show that every closed disc $D_2 \sub \cC_s$ is good. By the symmetry $-H_N \stackrel{d}{=} H_N$ we may assume $\re z > 0$ on $D_2$, so $\zeta = a_s - a \ge \zeta_{\min} > 0$ on $D_2$. Let $\gam' > 0$ be the constant $\gam$ of Lemmas~\ref{lem:planted_sharp_sph} and~\ref{lem:planted_sharp_is} for $K' := D_2$, and put $c_0 := \min\{\gam', \frac{1}{4}\zeta_{\min}^2\}$. We verify the hypotheses of Lemma~\ref{lem:reduction} with the parameters \eqref{eq:cone_params}. The planted bound \eqref{eq:pl_hyp} is Lemma~\ref{lem:planted_sharp_sph} or~\ref{lem:planted_sharp_is}. Since $b^2 < s^2\zeta^2 < \frac{1}{2}\zeta^2$, we have $\frac{b^2}{2} + c_0 \le \frac{1}{2}\zeta^2 \le c$. Finally, $\xi(|t|)/t^2$ is nondecreasing in $|t|$ and $\theta^2 = 4\zeta^2/\gam_0$, so for $|t| \le \delta$
\begin{equation}
|z|^2\xi(|t|) \le \bigl(\tfrac{1}{2} - \gam_0\bigr)t^2, \qquad
a^2\xi(|t|) + \bigl(\tfrac{b^2}{2} + c_0\bigr)\frac{t^2}{\theta^2} \le \bigl(\tfrac{1}{2} - \gam_0 + \tfrac{\gam_0}{8}\bigr)t^2,
\end{equation}
which is \eqref{eq:phi_pair} with $\gam := \frac{\gam_0}{2}$. Hence $D_2$ is good.
\end{proof}

\section{Accumulation of Zeros at \texorpdfstring{$\pm a_s$}{the Static Threshold}}\label{sec:sharp}

\begin{proof}[Proof of Theorem~\ref{thm:sharp}]
Define the $1$-RSB upper bound $\cP_a(q, m)$ for $q \in (0,1)$ and $m \in (0,1]$:
\begin{itemize}
\item In the spherical model, let $\cP_a(q, m) := \frac{1}{2}[a^2(\xi(1) - (1-m)\xi(q)) + \frac{1}{m}\log(1 - q + mq) + (1 - \frac{1}{m})\log(1-q)]$ be the Crisanti--Sommers functional at a one-step order parameter~\cite{CrisantiSommers1992,Talagrand2006sph,Chen2013}; then $\cP_a(q, 1) = \frac{a^2}{4}$ and $\del_m\cP_a(q, 1) = \frac{1}{2}(a^2\xi(q) - f_{\mathrm{RS}}(q)) = \Phi_{\mathrm{sph}}(a, q)$, so for every $a > a_s$ there exist $q \in (0,1)$ and $m \in (0,1)$ with $\cP_a(q, m) < \frac{a^2}{4}$.
\item In the Ising model, let $\cP_a(q, m) := \cP_a^{\mathrm{Is}}(q, m)$ be the $1$-RSB upper bound of Lemma~\ref{lem:guerra}\textup{(ii)}; by Proposition~\ref{prop:Phi}\textup{(iv)}, for every $a > a_s$ there exist $q \in (0,1)$ and $m \in (0,1)$ with $\cP_a(q, m) < \frac{a^2}{4}$.
\end{itemize}
By Gaussian concentration for the $\frac{a}{\sqrt{2N}}$-Lipschitz function $F_N(a) := \frac{1}{N}\log Z_N(a)$ and \eqref{eq:fe_real}, almost surely $g(a) := \limsup_N F_N(a)$ satisfies $g(a) \le \cP_a(q, m)$ for all rational $a \ge 0$, $q \in (0,1)$, $m \in (0,1]$, while $F_N(a) \to \frac{a^2}{4}$ for every rational $a \in [0, a_s)$. Because each $F_N$ is convex with $F_N(0) = 0$, $F_N(a) \to \frac{a^2}{4}$ on $\mathbb{Q} \cap [0, a_s)$, and $\limsup_N F_N(a) \le \frac{a^2}{4}$ on $\mathbb{Q} \cap (0, \infty)$, the sequence $(F_N)$ is eventually equi-Lipschitz on every compact subinterval of $(0, \infty)$ (hence $g$ is finite and continuous on $(0, \infty)$). By equi-Lipschitzness and continuity of $\cP_a(q, m)$ in $(a, q, m)$, on this almost sure event we have $\frac{1}{N}\log Z_N(a) \to \frac{a^2}{4}$ for all $a \in [0, a_s]$ and $g(a) \le \cP_a(q, m)$ for all $a > 0$, $q \in (0,1)$, $m \in (0,1]$, whence $g(a) < \frac{a^2}{4}$ for every $a > a_s$.

Intersecting this almost sure event with its counterpart for $-H_N \stackrel{d}{=} H_N$ proves the first claim for all real $a$. On this event, the following argument for the accumulation of zeros at $a_s$ is deterministic for every $0 < r < a_s$ (and symmetrically at $-a_s$). Suppose $Z_N$ has no zeros in $D := \{|\bet - a_s| < r\}$ along an infinite subsequence. Then $u_N := \frac{1}{N}\log|Z_N|$ is harmonic on $D$, uniformly bounded above by some constant $M$ on $D$ (since $|Z_N(\bet)| \le Z_N(\re\bet)$ and $a \mapsto \frac{1}{N}\log Z_N(a)$ is convex on $[0, a_2]$ for a rational $a_2 > a_s + r$), and satisfies $u_N(a_s - \frac{r}{2}) \to \frac{(a_s - r/2)^2}{4}$. Applying Harnack's inequality to the nonnegative harmonic functions $M - u_N \ge 0$ anchored at $a_s - \frac{r}{2}$ shows that $(u_N)$ is uniformly bounded on every compact subset of $D$, hence normal. A further subsequence therefore converges locally uniformly on $D$ to a harmonic function $u$. Its real-axis restriction $x \mapsto u(x, 0)$ is real-analytic on $(a_s - r, a_s + r)$ and equals $\frac{x^2}{4}$ on $(a_s - r, a_s)$, hence on all of $(a_s - r, a_s + r)$, contradicting $u(a, 0) \le g(a) < \frac{a^2}{4}$ for $a \in (a_s, a_s + r)$.
\end{proof}

\section{The Chaos Expansion}\label{sec:chaos}

In this section we prove Theorem~\ref{thm:chaos} and its corollaries, together with Theorem~\ref{thm:tube}\textup{(i)} and the last statement of Theorem~\ref{thm:cone}. The domain $\cD$ is as in Theorem~\ref{thm:chaos}, $R$ is the overlap of two independent samples from $\nu_N$, and $C, c > 0$ are constants that may change from line to line.

\subsection{Proof of Theorem~\ref{thm:chaos}}

Since $\E[{:}H_N(\sig)^k{:}\;{:}H_N(\tau)^l{:}] = \ind_{\{k = l\}}\,k!\,(N\xi(R(\sig,\tau)))^k$, the coefficients \eqref{eq:gk} are orthogonal in $L^2(\PP)$, and for all $z \in \C$
\begin{equation}\label{eq:vk}
v_k := \E[g_k^2] = \frac{N^k}{k!}\,\E\bigl[\xi(R)^k\bigr], \qquad
\E[|P_Df_N(z)|^2] = \sum_{k=0}^{D}|z|^{2k}v_k = \E\bigl[f_N(z)\,\ol{P_Df_N(z)}\bigr].
\end{equation}

\begin{proof}[Proof of Theorem~\ref{thm:chaos}]
By Lemma~\ref{lem:disc} and Subsection~\ref{subsec:proof_cone}, $K$ is covered by finitely many discs $D(z_0, r)$ for which $D_2 := \ol{D(z_0, 2r)}$ is good in the sense of Subsection~\ref{subsec:good}. We fix one of them, with $T(z)$, $\delta$, $\gam$, $c_0$ as in \eqref{eq:good1}--\eqref{eq:good3}, and write $P := P_Df_N(z)$ for $z = a + ib \in D_2$. All constants are uniform in $z \in D_2$.

\emph{Step 1 (algebra).} As $f_{\mathrm{typ}} = f_N - f_{\mathrm{bad}}$, \eqref{eq:vk} gives
\begin{equation}\label{eq:typ_minus_P}
\E[|f_{\mathrm{typ}}(z) - P|^2] = \E[|f_{\mathrm{typ}}(z)|^2] - \E[|P|^2] + 2\re\E\bigl[f_{\mathrm{bad}}(z)\,\ol P\bigr].
\end{equation}

\emph{Step 2 (cross term).} Since $|e^{zH_N(\sig) - Nz^2/4}| = e^{Nb^2/4}\,\dd\PP_{a,\sig}/\dd\PP$, the Cauchy--Schwarz inequality under $\PP_{a,\sig}$ and \eqref{eq:good2} give
\begin{equation}
\bigl|\E[f_{\mathrm{bad}}(z)\,\ol P]\bigr| \le e^{Nb^2/4}\sup_{\sig}\PP_{a,\sig}\bigl(\sig \notin T(z)\bigr)^{1/2}\bigl(\E_{a,\sig}[|P|^2]\bigr)^{1/2} \le e^{-c_0N/2}\sup_\sig\bigl(\E_{a,\sig}[|P|^2]\bigr)^{1/2}.
\end{equation}
By \eqref{eq:hermite} and $\sum_{m \le D}u^m/m! \le (1+u)^D$ for $u \ge 0$,
\begin{equation}
\sum_{k=0}^{D}\frac{|z|^k}{k!}\bigl|{:}x^k{:}\bigr| \le \Bigl(1 + \frac{|z|^2N}{4}\Bigr)^D\bigl(1 + |z||x|\bigr)^D .
\end{equation}
Under $\PP_{a,\sig}$, $H_N(\tau)$ is Gaussian with variance $\frac{N}{2}$ and mean at most $\frac{|a|N}{2}$ in modulus, so its $L^{2D}$ norm is at most $CN$ for $1 \le D \le N$. By Minkowski's inequality in $\tau$, $(\E_{a,\sig}[|P|^2])^{1/2} \le (CN)^{2D}$ (which also holds trivially for $D = 0$, where $P \equiv 1$). Hence the cross term is at most $e^{-c_0N/4}$ if $D \le c_*N/\log N$ with $c_*$ small and $N$ is large.

\emph{Step 3 (main term).} Put $w := N|z|^2\xi(R)$ with $R = R(\sig^1, \sig^2)$, so that $|w| \le N|z|^2\xi(|R|)$. By \eqref{eq:good3} and \eqref{eq:vk},
\begin{equation}
\E[|f_{\mathrm{typ}}(z)|^2] - \E[|P|^2] = \int_{\{|R| \le \delta\}}\Bigl(e^w - \sum_{k=0}^{D}\frac{w^k}{k!}\Bigr)\nu_N^{\otimes 2}(\dd\sig^1, \dd\sig^2) - \int_{\{|R| > \delta\}}\sum_{k=0}^{D}\frac{w^k}{k!}\,\nu_N^{\otimes 2}(\dd\sig^1, \dd\sig^2) + O(e^{-c_0N}).
\end{equation}
By Lemma~\ref{lem:density}\textup{(ii)}, the second integral is at most $(1 + CN)^D\,C\sqrt N\,e^{-\delta^2N/2} \le e^{-\delta^2N/4}$ for $c_*$ small and $N$ large. We bound the first integral in two ways.
\begin{itemize}
\item \emph{General $c_2$.} Let $\varrho := 1 + \gam$. Then $\sum_{k > D}|w|^k/k! \le \varrho^{-(D+1)}e^{\varrho|w|}$, and $\varrho|z|^2\xi(|t|) \le (\frac{1}{2} - \frac{\gam}{2})t^2$ for $|t| \le \delta$ by \eqref{eq:good1}. By Lemma~\ref{lem:density}\textup{(i)}, the first integral is at most $C\varrho^{-(D+1)}$ with $C$ independent of $D$ and $N$.
\item \emph{$c_2 = 0$ and $D$ fixed.} Here $\sum_{k > D}|w|^k/k! \le \frac{|w|^{D+1}}{(D+1)!}e^{|w|}$ and $|w| \le \frac{1}{2}N|z|^2|R|^{p_{\min}}$. By Lemma~\ref{lem:density}\textup{(i)} with $m = p_{\min}(D+1)$, the first integral is at most $C_D N^{(D+1)(1 - p_{\min}/2)} = C_DN^{-(D+1)\kappa}$.
\end{itemize}
Altogether, $\sup_{D_2}\E[|f_{\mathrm{typ}} - P_Df_N|^2] \le \eps_D + Ce^{-cN}$ with $\eps_D := C\varrho^{-(D+1)}$ in general, and $\eps_D := C_DN^{-(D+1)\kappa}$ if $c_2 = 0$ and $D$ is fixed.

\emph{Step 4 (uniformity in $z$).} The function $F := f_N - P_Df_N$ is entire, so for $\bet \in D(z_0, r)$ the submean inequality applied to $F$ on $D(\bet, r) \sub D_2$, followed by $|F| \le |f_{\mathrm{typ}} - P_Df_N| + |f_{\mathrm{bad}}|$, Cauchy--Schwarz on $D(\bet, r)$, and enlarging $D(\bet, r)$ to $D_2$, gives
\begin{equation}\label{eq:submean}
|F(\bet)| \le \frac{1}{\pi r^2}\int_{D(\bet, r)}|F|\,\dd A \le \Bigl(\frac{1}{\pi r^2}\int_{D_2}|f_{\mathrm{typ}} - P_Df_N|^2\,\dd A\Bigr)^{1/2} + \frac{1}{\pi r^2}\int_{D_2}|f_{\mathrm{bad}}|\,\dd A .
\end{equation}
Markov's inequality, applied to the square of the first term and to the second term, gives
\begin{equation}
\PP\Bigl(\sup_{D(z_0,r)}|F| > t\Bigr) \le 16\,t^{-2}\sup_{D_2}\E[|f_{\mathrm{typ}} - P_Df_N|^2] + 8\,t^{-1}\sup_{D_2}\E[|f_{\mathrm{bad}}|] .
\end{equation}
Summing over the cover, with the smallest of the finitely many $\varrho$ and $c$, proves \eqref{eq:A1} and \eqref{eq:A2}.
\end{proof}

\subsection{The case \texorpdfstring{$c_2 = 0$}{c2 = 0}: rates and central limit theorem}

Recall $V_1$ and $V_2$ from \eqref{eq:V12}.

\begin{lemma}[Variances of the chaos coefficients $g_k$]\label{lem:coeff}
Let $c_2 = 0$. Then $N^{\al/2}v_1 \to V_1$, $N^{\al/2}v_2 \to V_2$, and $N^{\al/2}v_k \to 0$ for every fixed $k \ge 3$.
\end{lemma}

\begin{proof}
From $|\xi(R)| \le \frac{1}{2}|R|^{p_{\min}}$ and Lemma~\ref{lem:density}\textup{(i)} we get $v_k = O(N^{-k\kappa})$. By Lemma~\ref{lem:density}\textup{(iii)}, $v_1 = N\E[\xi(R)] = c_{\pe}(\pe - 1)!!\,N^{-(\pe - 2)/2}(1 + o(1))$, and $v_1 = 0$ if $\pe = \infty$. This proves the first claim, since $\al \le \pe - 2$.

If $p_{\min} = \pe$, then $2\po - 4 \ge 2\pe - 2 > \pe - 2$, so $\al = \pe - 2 = 2\kappa$ and $V_2 = 0$, while $v_k = O(N^{-k\al/2}) = o(N^{-\al/2})$ for $k \ge 2$. If $p_{\min} = \po$, then $\al \le 2\po - 4 = 4\kappa$, so $v_k = O(N^{-3\kappa}) = o(N^{-\al/2})$ for $k \ge 3$, and $v_2 = \frac{N^2}{2}\E[\xi(R)^2] = \frac{1}{2}c_{\po}^2(2\po - 1)!!\,N^{-(\po - 2)}(1 + o(1))$, which gives the second claim.
\end{proof}

\begin{proof}[Proof of Corollary~\ref{cor:clt}\textup{(i)}, of Theorem~\ref{thm:tube}\textup{(i)}, and of the last statement of Theorem~\ref{thm:cone}]
Choose $D$ with $(D+1)\kappa \ge A + \frac{\al}{2}$ and apply \eqref{eq:A2} with $t = \frac{1}{2}N^{-\al/4 + \eta}$; this shows that $\sup_K|f_N - P_Df_N| \le t$ with probability $1 - O(N^{-A})$. By Lemma~\ref{lem:coeff}, $\E[g_k^2] = O(N^{-\al/2})$ for $1 \le k \le D$, and Gaussian hypercontractivity~\cite[Theorem~5.10]{Janson1997} gives $\|g_k\|_{L^q} \le (q-1)^{k/2}\|g_k\|_{L^2}$ for $q \ge 2$. Hence $\PP(|g_k| > c_DN^{-\al/4 + \eta}) = O(N^{-q\eta})$ for every $c_D > 0$. Taking $q \ge \max\{2, A/\eta\}$ and summing over $1 \le k \le D$ proves \eqref{eq:rate}. The bounds in Theorems~\ref{thm:tube}\textup{(i)} and~\ref{thm:cone} follow with $\eta < \frac{\al}{4}$, and the almost sure statements follow from the case $A = 2$ and the Borel--Cantelli lemma.
\end{proof}

\begin{proof}[Proof of Corollary~\ref{cor:clt}\textup{(ii)}]
Choose $D \ge 2$ with $(D+1)\kappa > \frac{\al}{2}$. By \eqref{eq:A2} and Lemma~\ref{lem:coeff}, $N^{\al/4}(f_N(z) - 1) = N^{\al/4}(zg_1 + z^2g_2) + o_\PP(1)$ uniformly on $K$, so it suffices to show that $N^{\al/4}(g_1, g_2) \Rightarrow (X_1, X_2)$.

Write $H_N(\sig) = \sum_i J_ih_i(\sig)$ with i.i.d.\ standard normal $J_i$. Then $g_1 = \sum_iJ_i\int_{\Omega_N} h_i(\sig)\,\nu_N(\dd\sig)$ and $g_2 = \frac{1}{2}\sum_{i,j}A_{ij}(J_iJ_j - \ind_{\{i=j\}})$ with $A_{ij} := \int_{\Omega_N} h_i(\sig)h_j(\sig)\,\nu_N(\dd\sig)$. In an orthonormal eigenbasis of $A$, $g_1 = \sum_ju_jG_j$ and $g_2 = \frac{1}{2}\sum_j\lam_j(G_j^2 - 1)$ with i.i.d.\ standard normal $G_j$, $\lam_j \ge 0$, $\sum_ju_j^2 = v_1$ and $\frac{1}{2}\sum_j\lam_j^2 = v_2$. If $V_2 = 0$, then $N^{\al/4}g_2 \to 0$ in $L^2$ and $g_1$ is centred Gaussian with variance $v_1$, so the claim follows from Lemma~\ref{lem:coeff}.

Let $V_2 > 0$, so $p_{\min} = \po$ and $\al = 2\po - 4$. The nonzero $\lam_j$ are the nonzero eigenvalues of the integral operator with kernel $\sum_ih_i(\sig)h_i(\tau) = N\xi(R(\sig,\tau))$ on $L^2(\nu_N)$. By invariance, this operator acts as a scalar on the spherical harmonics of each degree $l$ (on $\cS_N$), respectively on the span of the characters $\sig \mapsto \prod_{r \in S}\sig_r$ with $|S| = l$ (on $\Sigma_N$), and it vanishes for $l > P$. For $1 \le l \le P < N$ and $N \ge 3$, these spaces have dimension at least $N$, so the corresponding eigenvalue $\lam$ satisfies $N\lam^2 \le \sum_j\lam_j^2 = 2v_2$. The eigenvalue for $l = 0$ is $N\E[\xi(R)] = v_1 = O(N^{1 - \pe/2}) = o(N^{1 - \po/2})$, as $\pe \ge 2\po - 2 > \po$. Hence $\max_j\wt\lam_j \to 0$ for $\wt\lam_j := N^{\al/4}\lam_j$. With $\wt u_j := N^{\al/4}u_j$, we have for real $x, y$
\begin{equation}
\E[e^{iN^{\al/4}(xg_1 + yg_2)}] = \prod_j(1 - iy\wt\lam_j)^{-1/2}e^{-iy\wt\lam_j/2}\exp\Bigl(-\frac{x^2\wt u_j^2}{2(1 - iy\wt\lam_j)}\Bigr) \longrightarrow \exp\Bigl(-\frac{x^2V_1 + y^2V_2}{2}\Bigr),
\end{equation}
because the logarithm of the first two factors is $-\frac{1}{4}y^2\wt\lam_j^2(1 + o(1))$ uniformly in $j$. This proves the joint convergence.

For $\log f_N$, use $|\log f_N - (f_N - 1)| \le 2|f_N - 1|^2$ on the event $\{\sup_K|f_N - 1| \le \frac{1}{2}\}$ and \eqref{eq:rate}.
\end{proof}

\subsection{Planting and cumulants}

\begin{proof}[Proof of Corollary~\ref{cor:consequences}]
\emph{(i)} Under $\PP_{\mathrm{pl}, a}$ the marginal density of $H_N$ with respect to the unplanted law is $\int_{\Omega_N}e^{aH_N(\sig^*) - Na^2/4}\,\nu_N(\dd\sig^*) = f_N(a)$, and the conditional law of $\sig^*$ given $H_N$ is $\mu_{H_N,a}$, as under $\PP_{\mathrm{null},a}$. Since $\E[f_N(a)] = 1$,
\begin{equation}
d_{\mathrm{TV}}(\PP_{\mathrm{pl},a}, \PP_{\mathrm{null},a}) = \tfrac{1}{2}\E[|f_N(a) - 1|] = \E[(1 - f_N(a))_+] .
\end{equation}

Let $c_2 = 0$, and cover $[0, a_1]$ by finitely many good discs. For real $a$ we have $f_N(a) \ge f_{\mathrm{typ}}(a)$, so $(1 - f_N(a))_+ \le |1 - f_{\mathrm{typ}}(a)|$. By Step~3 of the proof of Theorem~\ref{thm:chaos} with $D$ fixed and $(D+1)\kappa \ge \frac{\al}{2}$, and by Lemma~\ref{lem:coeff},
\begin{equation}
\|f_{\mathrm{typ}}(a) - 1\|_{L^2} \le \|f_{\mathrm{typ}}(a) - P_Df_N(a)\|_{L^2} + \|P_Df_N(a) - 1\|_{L^2} = O(N^{-\al/4})
\end{equation}
uniformly on $[0, a_1]$. Thus the variables $N^{\al/4}(1 - f_N(a))_+$ are uniformly integrable, uniformly in $a \in [0, a_1]$. If $a_N \to a$ in $[0, a_1]$, then $N^{\al/4}(1 - f_N(a_N)) \Rightarrow -G(a)$ by Corollary~\ref{cor:clt}\textup{(ii)}, so
\begin{equation}
N^{\al/4}\,\E[(1 - f_N(a_N))_+] \longrightarrow \E[(-G(a))_+] = \sqrt{\frac{\Var[G(a)]}{2\pi}} = \sqrt{\frac{a^2V_1 + a^4V_2}{2\pi}} .
\end{equation}
As the limit is continuous in $a$, the convergence is uniform on $[0, a_1]$.

Let $c_2 > 0$. Since $2c_2a_1^2 < 1$, $M := \sup_{N}\sup_{a \in [0,a_1]}\E[f_N^{(2)}(a)^2] < \infty$ by Lemma~\ref{lem:density}\textup{(i)}. As $f_N(a), f_N^{(2)}(a) \ge 0$ have mean one and $f_N(a) - f_N^{(2)}(a) \to 0$ in probability by Theorem~\ref{thm:tube}\textup{(ii)}, the variables $(f_N^{(2)}(a) - f_N(a))_+ \le f_N^{(2)}(a)$ are uniformly integrable and tend to $0$ in probability, so $\E[|f_N(a) - f_N^{(2)}(a)|] = 2\E[(f_N^{(2)}(a) - f_N(a))_+] \to 0$, which gives the claimed total-variation identity. In particular, $(f_N(a))$ is uniformly integrable with mean one, and by Proposition~\ref{prop:limit} every subsequential limit in law of $f_N(a)$ is almost surely strictly positive; by Le Cam's first lemma, $\PP_{\mathrm{pl}, a}$ and $\PP_{\mathrm{null}, a}$ are mutually contiguous. Finally, for $Y \ge 0$ with $\E[Y] = 1$ and $\E[Y^2] \le M$, the Paley--Zygmund inequality gives $\PP(Y \ge \frac{1}{3}) \ge \frac{4}{9M}$, so $1 - \frac{1}{2}\E[|Y - 1|] = \E[\min\{Y, 1\}] \ge \frac{4}{27M}$.

\emph{(ii)} Let $K_0 \sub \cT$ be a compact rectangle whose interior contains $[-a_1, a_1]$. Whenever $f_N$ is zero-free on a neighbourhood of $K_0$, $\chi_k^{\mathrm{Gibbs}}(H_N; a) - m_k(a) = \del_\bet^k\log f_N(a)$ for $a \in [-a_1, a_1]$. Let $c_2 = 0$. As $h \mapsto h^{(k)}$ is continuous for locally uniform convergence of holomorphic functions, Corollary~\ref{cor:clt}\textup{(ii)} gives the limits, because $G'(a) = X_1 + 2aX_2$, $G''(a) = 2X_2$ and $G^{(k)} = 0$ for $k \ge 3$. On $\{\sup_{K_0}|f_N - 1| \le \frac{1}{2}\}$ we have $|\log f_N| \le 2|f_N - 1|$, so Cauchy's estimate and \eqref{eq:rate} give \eqref{eq:cumulant_dev}. If $c_2 > 0$, then $(f_N)$ is tight on $\cT$ with almost surely zero-free limits by Proposition~\ref{prop:limit}, so $(\log f_N)$ is tight near $[-a_1, a_1]$, and Cauchy's estimate gives the bound $O_\PP(1)$.
\end{proof}

\section{The Density of States}\label{sec:dos}

In this section $c_2 \ge 0$ is arbitrary. We prove Theorem~\ref{thm:dos} by Fourier inversion along vertical lines $a + i\R$. The central part of the line lies in $\cT$; on the rest, which leaves $\cT$, the next lemma bounds $Z_N$.

\subsection{The second moment on vertical lines}

\begin{lemma}[Bounds on $Z_N$ along vertical lines]\label{lem:vertical}
Let $a_1 \in (0, a_s)$. There are $C, c_1 > 0$, $N_0$ and random sets $T_a \sub \Omega_N$, $|a| \le a_1$, such that, with $Z_{\mathrm{typ}}(z) := \int_{T_a}e^{zH_N(\sig)}\,\nu_N(\dd\sig)$ and $Z_{\mathrm{bad}}(z) := \int_{T_a^c}e^{zH_N(\sig)}\,\nu_N(\dd\sig)$ for $z = a + ib$, for all $N \ge N_0$, $|a| \le a_1$ and $b \in \R$,
\begin{equation}
\E\Bigl[\sup_{b' \in \R}|Z_{\mathrm{bad}}(a + ib')|\Bigr] \le e^{Na^2/4 - c_1N}, \qquad
\E[|Z_{\mathrm{typ}}(a + ib)|^2] \le Ce^{Na^2/2}\bigl(e^{-c_1Nb^2} + e^{-c_1N}\bigr).
\end{equation}
\end{lemma}

\begin{proof}
By $-H_N \stackrel{d}{=} H_N$ we may assume $a \ge 0$. Recall that, with $R = R(\sig,\tau)$,
\begin{equation}\label{eq:pair_exact}
\E[e^{zH_N(\sig) + \ol zH_N(\tau)}] = \exp\Bigl(N\Bigl[\frac{a^2 - b^2}{2} + (a^2 + b^2)\,\xi(R)\Bigr]\Bigr), \qquad \E[e^{aH_N(\sig) + aH_N(\tau)}] = e^{Na^2/2 + Na^2\xi(R)} .
\end{equation}
If $|R| \le \delta$ with $\delta < \frac{1}{3}$, then $\xi(|R|) \le \frac{1}{2}\delta^2 \le \frac{1}{4}$, so the first expression is at most $e^{Na^2/2}e^{-Nb^2/4}e^{Na^2\xi(|R|)}$.

\emph{Small $a$.} Let $\delta := \frac{1}{4}$, $0 \le a \le \frac{\delta}{2}$ and $T_a := \Omega_N$, so $Z_{\mathrm{bad}} = 0$. By Lemma~\ref{lem:density}\textup{(ii)}, pairs with $|R| > \delta$ contribute at most $e^{Na^2/2}e^{Na^2/2}C\sqrt N\,e^{-\delta^2N/2} \le Ce^{Na^2/2}e^{-\delta^2N/4}$ in modulus, for every $b$. Pairs with $|R| \le \delta$ contribute at most $Ce^{Na^2/2}e^{-Nb^2/4}$ by Lemma~\ref{lem:density}\textup{(i)}, since $a^2\xi(|t|) \le \frac{1}{2}a^2t^2$.

\emph{The range $\frac{1}{8} \le a \le a_1$.} By \eqref{eq:choice} at $b = 0$ and compactness, this range is covered by finitely many intervals of $a$, on each of which there are fixed $0 < \theta \le \delta < \frac{1}{3}$ and $c, c_0, \gam > 0$ with
\begin{equation}
c_0 \le c, \qquad a\sqrt{c_0} < \Del(a, \delta, \theta) - c, \qquad \frac{a^2\xi(\delta)}{\delta^2} + \frac{c_0}{\theta^2} \le \frac{1}{2} - \gam .
\end{equation}
Let $T_a := T_{a,c}$ from \eqref{eq:Ak_T_def}. By Lemmas~\ref{lem:planted_sph} and~\ref{lem:planted_is} with $\wt c = c_0$, $\PP_{a,\vec\sig}(\sig^1 \notin T_a) \le e^{-c_0N}$ for $k \in \{1,2\}$ and $\vec\sig \in A_k$. The case $k = 1$ gives
\begin{equation}
\E\Bigl[\sup_{b \in \R}|Z_{\mathrm{bad}}(a + ib)|\Bigr] \le \E\Bigl[\int_{T_a^c}e^{aH_N(\sig)}\,\nu_N(\dd\sig)\Bigr] \le e^{Na^2/4 - c_0N} .
\end{equation}
For the typical part we split according to $|R|$.
\begin{enumerate}
\item Pairs with $|R| > \delta$ contribute in modulus at most $e^{-cN + Na^2/4}\,\E[Z_N(a)] = e^{Na^2/2 - cN}$, by the definition of $T_a$.
\item On $\{|R| \le \delta\}$ we replace $\ind_{T_a}(\sig)\ind_{T_a}(\tau)$ by $1$. On $\{|R| \le \theta\}$ the error is at most
\begin{equation}
2e^{Na^2/2 - c_0N}\int_{\{|R| \le \delta\}}e^{Na^2\xi(|R|)}\,\nu_N^{\otimes 2}(\dd\sig, \dd\tau) \le Ce^{Na^2/2 - c_0N}.
\end{equation}
On $\{\theta < |R| \le \delta\}$ we use $1 \le e^{c_0N(R^2/\theta^2 - 1)}$, and the error is at most
\begin{equation}
e^{Na^2/2 - c_0N}\int_{\{|R| \le \delta\}}\exp\Bigl(N\Bigl[a^2\xi(|R|) + \frac{c_0R^2}{\theta^2}\Bigr]\Bigr)\,\nu_N^{\otimes 2}(\dd\sig, \dd\tau) \le Ce^{Na^2/2 - c_0N},
\end{equation}
by Lemma~\ref{lem:density}\textup{(i)}, because $\xi(|t|)/t^2$ is nondecreasing in $|t|$.
\item Without the indicators, the pairs with $|R| \le \delta$ contribute at most $Ce^{Na^2/2}e^{-Nb^2/4}$, by the bound after \eqref{eq:pair_exact} and Lemma~\ref{lem:density}\textup{(i)}. \qedhere
\end{enumerate}
\end{proof}

\subsection{Proof of Theorem~\ref{thm:dos}}

\begin{proof}[Proof of Theorem~\ref{thm:dos}]
Fix $a_1 < a_1' < a_s$ and $b_1 \in (0,1)$ with $K := [-a_1', a_1'] \times [-b_1, b_1] \sub \cT$, and let $C, c_1$ be the constants of Lemma~\ref{lem:vertical} for $a_1'$, where we may assume $c_1 \le \frac{1}{4}$.

\emph{Step 1 (inversion).} Let $J$ be an interval of length $w \le 1$ with centre $E$, $|E| \le \frac{a_1'N}{2}$, and put $a := \frac{2E}{N}$. For $\eps \in (0, \frac{1}{4})$ let $\chi \in C_c^2(\R)$ take values in $[0,1]$, with $|\chi^{(j)}| \le C(\eps w)^{-j}$ for $j \le 2$, and either
\begin{itemize}
\item (upper) equal $1$ on $J$ and vanish outside the $\eps w$-neighbourhood of $J$, or
\item (lower) vanish outside $J$ and equal $1$ at all points of $J$ of distance at least $\eps w$ from $\del J$.
\end{itemize}
Let $\varphi(x) := \chi(x)e^{-ax}$ and $\wh\varphi(b) := \int_\R\varphi(x)e^{-ibx}\,\dd x$. Since $|x - E| \le 1$ on the support of $\chi$, two integrations by parts give
\begin{equation}\label{eq:phihat}
|\wh\varphi(b)| \le Ce^{-aE}\,w\min\bigl\{1, (\eps w|b|)^{-2}\bigr\}.
\end{equation}
Fourier inversion for $\varphi$ and Fubini's theorem, applied to $\nu_N$ and to $\mathfrak g_N$, for which $\int e^{zx}\,\mathfrak g_N(\dd x) = e^{Nz^2/4}$, give
\begin{equation}\label{eq:inversion}
\int_{\Omega_N}\chi\bigl(H_N(\sig)\bigr)\,\nu_N(\dd\sig) - f_N(a)\int_\R\chi(x)\,\mathfrak g_N(\dd x) = \frac{1}{2\pi}\int_\R\wh\varphi(b)\Bigl(Z_N(a + ib) - f_N(a)e^{N(a + ib)^2/4}\Bigr)\dd b .
\end{equation}
Note that $e^{-aE + Na^2/4} = e^{-E^2/N}$, and that
\begin{equation}\label{eq:gauss_window}
C^{-1}wN^{-1/2}e^{-E^2/N} \le \mathfrak g_N(J) \le CwN^{-1/2}e^{-E^2/N} .
\end{equation}

\emph{Step 2 ($|b| \le b_1$).} With $z = a + ib$, the bracket in \eqref{eq:inversion} equals $e^{Nz^2/4}(f_N(z) - f_N(a))$, whose modulus is at most $e^{N(a^2 - b^2)/4}|b|\sup_K|f_N'|$. As $\int_\R|b|e^{-Nb^2/4}\,\dd b = \frac{4}{N}$, this part of \eqref{eq:inversion} is at most $CwN^{-1}e^{-E^2/N}\sup_K|f_N'| \le CN^{-1/2}\sup_K|f_N'|\,\mathfrak g_N(J)$.

\emph{Step 3 ($|b| > b_1$).} The part of \eqref{eq:inversion} with $f_N(a)e^{Nz^2/4}$ is at most $C|f_N(a)|\,we^{-E^2/N}e^{-Nb_1^2/8} \le Ce^{-cN}|f_N(a)|\,\mathfrak g_N(J)$. For the part with $Z_N$, let
\begin{equation}
X_J := \int_{\{|b| > b_1\}}|\wh\varphi(b)|\,|Z_N(a + ib)|\,\dd b .
\end{equation}
By Lemma~\ref{lem:vertical}, $\E[|Z_N(a + ib)|] \le Ce^{Na^2/4 - 2\rho N}$ for $|b| > b_1$, with $2\rho := \frac{1}{2}c_1b_1^2$. By \eqref{eq:phihat}, \eqref{eq:gauss_window} and $\int_\R\min\{1, (\eps w|b|)^{-2}\}\,\dd b = \frac{4}{\eps w}$,
\begin{equation}\label{eq:EX}
\E[X_J] \le C\eps^{-1}e^{-E^2/N}e^{-2\rho N} \le C\sqrt N\,\eps^{-1}w^{-1}e^{-2\rho N}\,\mathfrak g_N(J) .
\end{equation}

\emph{Step 4 (all windows of a grid).} Put $\rho_1 := \frac{\rho}{4}$ and $w_N := \eps := e^{-\rho_1N}$, and consider the windows $J_m := [mw_N, (m+1)w_N)$, $m \in \mathbb Z$, that meet $[-\frac{a_1N}{2}, \frac{a_1N}{2}]$, with both choices of $\chi$. For large $N$ their centres satisfy $|E| \le \frac{a_1'N}{2}$, and their number is at most $CNe^{\rho_1N}$. By \eqref{eq:EX} and Markov's inequality, $\PP(X_{J_m} > e^{-\rho_1N}\mathfrak g_N(J_m)) \le C\sqrt N\,e^{3\rho_1N - 2\rho N}$. By a union bound, there is an event $\cA_N$ with $\PP(\cA_N^c) \le CN^{3/2}e^{4\rho_1N - 2\rho N} \le Ce^{-\rho N/2}$, on which $X_{J_m} \le e^{-\rho_1N}\mathfrak g_N(J_m)$ for all these $m$.

For both choices of $\chi$ we have $\int_\R\chi(x)\,\mathfrak g_N(\dd x) = (1 + O(\eps))\,\mathfrak g_N(J_m)$, the quantity $\nu_N(H_N \in J_m)$ lies between the two values of $\int_{\Omega_N}\chi(H_N(\sig))\,\nu_N(\dd\sig)$, and $|f_N(\frac{2x}{N}) - f_N(a)| \le \frac{2w_N}{N}\sup_K|f_N'|$ for $x \in J_m$. Hence \eqref{eq:dos} holds on $\cA_N$ for $I = J_m$, with $e^{-c'N}$ replaced by $e^{-\rho_1N}$.

\emph{Step 5 (all intervals).} Let $c' := \frac{\rho_1}{2}$ and let $I \sub [-\frac{a_1N}{2}, \frac{a_1N}{2}]$ satisfy $|I| \ge e^{-c'N}$. We sum the bounds of Step~4 over all grid windows $J_m \sub I$. There are at most two boundary windows $J_m$ that intersect $I$ without lying inside it. For each such $J_m$, let $I_1 \sub I$ be the subinterval of length $\min\{1, |I|\}$ at the same endpoint of $I$. Since $I_1 \cup J_m$ has length at most $1 + w_N$, the density of $\mathfrak g_N$ varies by at most a constant factor $C$ on $I_1 \cup J_m$, whence
\begin{equation}
\mathfrak g_N(J_m) \le C\,\frac{w_N}{\min\{1, |I|\}}\,\mathfrak g_N(I_1) \le C\,e^{-(\rho_1 - c')N}\,\mathfrak g_N(I) = C\,e^{-c'N}\,\mathfrak g_N(I) .
\end{equation}
By Step~4 applied to $J_m$, both $\nu_N(H_N \in J_m)$ and $\int_{J_m}|f_N(\frac{2x}{N})|\,\mathfrak g_N(\dd x)$ are bounded by $C(\sup_K|f_N| + N^{-1/2}\sup_K|f_N'| + e^{-\rho_1N}(1 + \sup_K|f_N|))\,\mathfrak g_N(J_m)$. Combining this with the preceding display yields \eqref{eq:dos} for all sufficiently large $N$; setting $\cA_N := \emptyset$ for smaller $N$ and increasing $C$ covers all $N \ge 1$.
\end{proof}

\begin{proof}[Proof of Corollary~\ref{cor:dos}]
Let $K' \sub \cT$ be a compact neighbourhood of the set $K$ of Theorem~\ref{thm:dos}. Since $f_N(\frac{2x}{N})$ varies by at most $\frac{2}{N}\sup_K|f_N'|$ on $I_N$, \eqref{eq:dos} gives on $\cA_N$
\begin{equation}\label{eq:dos_window}
\frac{\nu_N(H_N \in I_N)}{\mathfrak g_N(I_N)} = f_N\Bigl(\frac{2E_N}{N}\Bigr) + O\Bigl(N^{-1/2}\sup_K|f_N'| + e^{-c'N}\bigl(1 + \sup_K|f_N|\bigr)\Bigr) .
\end{equation}

\emph{(i)} Cauchy's estimate gives $\sup_K|f_N'| \le C\sup_{K'}|f_N - 1|$. Inserting this in \eqref{eq:dos} and using \eqref{eq:rate} on $K'$ gives \eqref{eq:dos_rate}. By Corollary~\ref{cor:clt}\textup{(ii)}, $\sup_{K'}|f_N - 1| = O_\PP(N^{-\al/4})$, so the error in \eqref{eq:dos_window} is $o_\PP(N^{-\al/4})$, and the central limit theorem follows from Corollary~\ref{cor:clt}\textup{(ii)}.

\emph{(ii)} By Proposition~\ref{prop:limit}, $(f_N)$ is tight on $\cT$, so $\sup_K|f_N|$ and $\sup_K|f_N'|$ are $O_\PP(1)$. The claims follow from \eqref{eq:dos_window} and Theorem~\ref{thm:tube}\textup{(ii)}.
\end{proof}

\begin{proof}[Proof of Corollary~\ref{cor:gibbs}]
\emph{(i)} We divide an admissible $I$ into disjoint intervals $I_j$ of equal length in $[e^{-c'N}, 2e^{-c'N})$ and fix $x_j \in I_j$. For $|a| \le a_1$ and $x \in I_j$ we have $e^{ax} = e^{ax_j}(1 + O(e^{-c'N}))$, where the constants here and below depend only on $a_1$ and on the constant in Theorem~\ref{thm:dos}. Since $f_N > 0$ on $\R$ and $[-a_1, a_1] \sub K$, \eqref{eq:dos} for $I_j$ gives on $\cA_N$
\begin{align*}
\int_{\{H_N \in I_j\}}e^{aH_N(\sig)}\,\nu_N(\dd\sig)
&= \bigl(1 + O(e^{-c'N})\bigr)\,e^{ax_j}\Bigl(\int_{I_j}f_N\Bigl(\frac{2x}{N}\Bigr)\,\mathfrak g_N(\dd x) + O(\Del_N)\,\mathfrak g_N(I_j)\Bigr) \\
&= \int_{I_j}e^{ax}f_N\Bigl(\frac{2x}{N}\Bigr)\,\mathfrak g_N(\dd x) + O(\Del_N)\int_{I_j}e^{ax}\,\mathfrak g_N(\dd x) .
\end{align*}
Summing over $j$, using $e^{ax}\,\mathfrak g_N(\dd x) = e^{Na^2/4}\,\mathfrak g_{N,a}(\dd x)$ and dividing by $Z_N(a) = e^{Na^2/4}f_N(a)$ proves \eqref{eq:gibbs_dos}.

\emph{(ii)} For $a, a' \in [-a_1, a_1]$ we have $|f_N(a') - f_N(a)| \le |a' - a|\sup_K|f_N'|$, and $|\frac{2x}{N} - a| \le \frac{2\ell_N}{N}$ on the intervals in question. Hence \eqref{eq:gibbs_dos} bounds the double supremum on $\cA_N$ by $\sup_{|a| \le a_1}f_N(a)^{-1}\bigl(\frac{2\ell_N}{N}\sup_K|f_N'| + C\Del_N\bigr)$. By Proposition~\ref{prop:limit}, $\sup_K|f_N|$ and $\sup_K|f_N'|$ are $O_\PP(1)$, and so is $\sup_{|a| \le a_1}f_N(a)^{-1}$, because all subsequential limits in law of $(f_N)$ are almost surely zero-free on $\cT$.

\emph{(iii)} Let $K' \sub \cT$ be a compact neighbourhood of $K$. By \eqref{eq:rate} on $K'$ and Cauchy's estimate, with probability $1 - O(N^{-A})$ we have $\sup_K|f_N - 1| + \sup_K|f_N'| \le N^{-\al/4 + \eta/2}$. Inserting this in \eqref{eq:gibbs_dos} proves the claim for large $N$, and the finitely many remaining $N$ are absorbed in $O(N^{-A})$.
\end{proof}

\subsection{Ising models with distinct indices}\label{subsec:distinct}

\begin{proof}[Proof of Proposition~\ref{prop:distinct}]
For $N \ge P$ and $\sig, \tau \in \Sigma_N$, put $x_i := \sig_i\tau_i \in \{\pm 1\}$ and $R := R(\sig, \tau) = \frac{1}{N}\sum_{i=1}^{N}x_i$. Then $\E[H_N^{\mathrm{dist}}(\sig)^2] = N\sum_{p=2}^{P}c_p = \frac{N}{2}$, so $\E[Z_N^{\mathrm{dist}}(\bet)] = e^{N\bet^2/4}$ and $\mathfrak g_N = \cN(0, \frac{N}{2})$ are unchanged, and $\E[H_N^{\mathrm{dist}}(\sig)H_N^{\mathrm{dist}}(\tau)] = N\xi_N^{\mathrm{dist}}(R)$, where
\begin{equation}
\xi_N^{\mathrm{dist}}(R) := \sum_{p=2}^{P} c_p\,\frac{e_p(x)}{\binom{N}{p}}, \qquad
e_p(x) := \sum_{1 \le i_1 < \dots < i_p \le N} x_{i_1}\cdots x_{i_p}.
\end{equation}
Two elementary bounds relate $\xi_N^{\mathrm{dist}}$ to $\xi$. First, $|p!\,e_p(x) - (NR)^p| \le N^p - N(N-1)\cdots(N-p+1) \le C_p N^{p-1}$ and $p!\binom{N}{p} = N^p(1 + O(N^{-1}))$, whence
\begin{equation}\label{eq:xi_dist_unif}
\sup_{R \in [-1, 1]}\bigl|\xi_N^{\mathrm{dist}}(R) - \xi(R)\bigr| \le \frac{C}{N}.
\end{equation}
Second, the power sums $p_j(x) := \sum_{i=1}^{N}x_i^j$ equal $N$ for even $j$ and $NR$ for odd $j$. By Newton's identities $k\,e_k(x) = \sum_{j=1}^{k}(-1)^{j-1}e_{k-j}(x)p_j(x)$, induction on $k$ shows that $e_k(x)$ is a linear combination (with coefficients depending only on $k$) of monomials $(NR)^a N^b$ with $a, b \ge 0$ and $a + 2b \le k$. Dividing by $\binom{N}{k} \asymp N^k$ and applying Young's inequality yields $N^{-k}|NR|^a N^b = |R|^a N^{-(k-a-b)} \le |R|^a(N^{-1/2})^{k-a} \le |R|^k + N^{-k/2}$, so
\begin{equation}\label{eq:xi_dist_small}
\Bigl|\frac{e_p(x)}{\binom{N}{p}}\Bigr| \le C_p\bigl(|R|^p + N^{-p/2}\bigr) \qquad (2 \le p \le P).
\end{equation}
In particular, $|\xi_N^{\mathrm{dist}}(R)| \le C(|R|^{p_{\min}} + N^{-p_{\min}/2})$ and $|\xi_N^{\mathrm{dist}}(R) - c_2 e_2(x)/\binom{N}{2}| \le C(|R|^3 + N^{-3/2})$.

\emph{Free energy bounds and planting.} Taking independent copies of $H_N^{\mathrm{dist}}$ and $H_N$, the interpolation $\sqrt{t}\,aH_N^{\mathrm{dist}}(\sig) + \sqrt{1-t}\,aH_N(\sig) + \sum_{r=1}^{N}h_r\sig_r$ over $t \in [0, 1]$ has expected log-partition derivative $-\frac{a^2}{2}\E[\langle\xi_N^{\mathrm{dist}}(R_{12}) - \xi(R_{12})\rangle_t] = O(a^2/N)$ uniformly in $h \in \R^N$ (and likewise on any box $\Sigma_N(Q)$), because $\xi_N^{\mathrm{dist}}(1) = \xi(1) = \frac{1}{2}$ and \eqref{eq:xi_dist_unif} holds. Thus Lemmas~\ref{lem:guerra} and~\ref{lem:box} hold for $H_N^{\mathrm{dist}}$ with an additional $O(N^{-1})$ error. Under the $k$-replica planted law $\PP_{a,\vec\sig}^{\mathrm{dist}}$, the drift $aN\sum_{i=1}^{k}\xi_N^{\mathrm{dist}}(q_i(\tau))$ differs from $aN\sum_{i=1}^{k}\xi(q_i(\tau))$ by $O(a)$, adding $O(N^{-1})$ to $L_j$ (negligible in Lemma~\ref{lem:planted_is}, and at most $\zeta^2$ on compact $K' \sub \cC_s$ for large $N$ in Lemma~\ref{lem:planted_sharp_is}). In Lemma~\ref{lem:variance_is}, $\frac{1}{N}\|\nabla_J F_a^{\mathrm{dist}}(Q)\|_2^2 = a^2\langle\xi_N^{\mathrm{dist}}(R(\tau,\tau'))\rangle_Q \in [0, \frac{a^2}{2}]$ by positive semidefiniteness of the covariance kernel, so Lemmas~\ref{lem:variance_is} and~\ref{lem:planted_sharp_is} carry over.

\emph{Zeros and density of states.} By \eqref{eq:xi_dist_unif}, $N\xi_N^{\mathrm{dist}}(R) \le N\xi(|R|) + C$, so Lemmas~\ref{lem:reduction} and~\ref{lem:disc} (with $I_2^{\mathrm{dist}}(z) := \int_{\{|R_{12}| \le \delta\}} e^{N|z|^2\xi_N^{\mathrm{dist}}(R_{12})}\,\mu_N^{\otimes 2}(\dd\sig^1, \dd\sig^2)$) and the proofs in Subsection~\ref{subsec:proof_cone} carry over, with changes of order $O(1)$ in the exponents that only affect the constants. In Proposition~\ref{prop:limit}, when $c_2 > 0$, $e_2(x)/\binom{N}{2} = \frac{NR^2 - 1}{N - 1}$ ensures $\sup_{N \ge N_0}\sup_K\E[|f_N^{(2),\mathrm{dist}}|^2] < \infty$ on compact $K \sub D_*$ by Lemma~\ref{lem:density}\textup{(i)}. Moreover, separating diagonal and off-diagonal terms in \eqref{eq:H} gives $H_N^{(2)}(\sig) \stackrel{d}{=} \frac{\sqrt{c_2}}{\sqrt{N}}\sum_{i=1}^{N}J^{(2)}_{ii} + \sqrt{\frac{N-1}{N}}\,H_N^{(2),\mathrm{dist}}(\sig)$, so $f_N^{(2),\mathrm{dist}}(\bet)$ and $f_N^{(2)}(\bet\sqrt{N/(N-1)})$ have the same zeros. Hence $f_N^{(2),\mathrm{dist}}$ is zero-free on $\{|\bet| \le R\}$ with probability tending to one for every $R < (2c_2)^{-1/2}$. Comparing $f_N^{\mathrm{dist}}$ with $f_N^{(2),\mathrm{dist}}$ for $|\bet|^2 \le \frac{1}{2}$ via \eqref{eq:xi_dist_small} and Lemma~\ref{lem:density}\textup{(i)} gives Theorems~\ref{thm:tube}\textup{(ii)}, \ref{thm:cone} and~\ref{thm:sharp}. In Lemma~\ref{lem:vertical}, $\xi_N^{\mathrm{dist}}(R) \le \frac{1}{2}$ everywhere and $\xi_N^{\mathrm{dist}}(R) \le \frac{1}{2}\delta^2 + \frac{C}{N} \le \frac{1}{4}$ on $\{|R| \le \delta\}$ for large $N$, yielding Theorem~\ref{thm:dos} and Corollaries~\ref{cor:dos}\textup{(ii)} and~\ref{cor:gibbs}\textup{(i)},~\textup{(ii)}.

\emph{Chaos expansion and fluctuations.} In Step~3 of Theorem~\ref{thm:chaos} with $w := N|z|^2\xi_N^{\mathrm{dist}}(R)$, \eqref{eq:xi_dist_unif} gives $|w| \le N|z|^2\xi(|R|) + C|z|^2$ in general and \eqref{eq:xi_dist_small} gives $|w| \le CN(|R|^{p_{\min}} + N^{-p_{\min}/2})$ when $c_2 = 0$, so both \eqref{eq:A1} and \eqref{eq:A2} follow from Lemma~\ref{lem:density}\textup{(i)}. When $c_2 = 0$, orthogonality of the characters $\sig \mapsto \prod_{i \in A}\sig_i$ in $L^2(\mu_N)$ yields
\begin{equation}
g_1^{\mathrm{dist}} = 0, \qquad
g_2^{\mathrm{dist}} = \frac{1}{2}\sum_{p=p_{\min}}^{P}\frac{Nc_p}{\binom{N}{p}}\sum_{|A| = p}\bigl((J^{(p)}_A)^2 - 1\bigr),
\end{equation}
with variance $v_2^{\mathrm{dist}} = \frac{1}{2}\sum_{p=p_{\min}}^{P}\frac{N^2c_p^2}{\binom{N}{p}} = V_2^{\mathrm{dist}}N^{-\al_{\mathrm{dist}}/2}(1 + O(N^{-1}))$, where $\al_{\mathrm{dist}} = 2p_{\min} - 4 = 4\kappa \ge 2$ and $V_2^{\mathrm{dist}} = \frac{1}{2}c_{p_{\min}}^2\,p_{\min}!$. For every fixed $k \ge 3$, \eqref{eq:xi_dist_small} and Lemma~\ref{lem:density}\textup{(i)} give $v_k^{\mathrm{dist}} = \frac{N^k}{k!}\E[\xi_N^{\mathrm{dist}}(R)^k] = O(N^{-k\kappa}) = o(N^{-\al_{\mathrm{dist}}/2})$. Since $g_2^{\mathrm{dist}}$ is a sum of independent centred variables whose fourth-moment sum is $O(N^{4 - 3p_{\min}}) = o((v_2^{\mathrm{dist}})^2)$, Lyapunov's central limit theorem gives $N^{\al_{\mathrm{dist}}/4}g_2^{\mathrm{dist}} \Rightarrow \cN(0, V_2^{\mathrm{dist}})$. The remaining arguments of Section~\ref{sec:chaos} and Corollary~\ref{cor:dos} then give Corollaries~\ref{cor:clt}, \ref{cor:dos}\textup{(i)}, \ref{cor:gibbs}\textup{(iii)}, \ref{cor:consequences} and the $c_2 = 0$ statements of Theorems~\ref{thm:tube} and~\ref{thm:cone}.
\end{proof}

\section*{Use of AI tools}

During the preparation of this paper the author used large language models to assist with proof exploration, language editing, computational checks, literature searches, and internal critical review. The author independently verified the mathematical arguments, computations, references, and conclusions and takes full responsibility for the accuracy and content of the paper.

\newcommand{\etalchar}[1]{$^{#1}$}

\end{document}